\documentclass[a4paper,12pt]{amsart}
\usepackage{latexsym,amsmath,amsthm,amssymb,amsfonts}
\usepackage[dvipsnames]{xcolor}
\usepackage{tikz}
\usepackage{geometry}
\usepackage{esint}
\usepackage{comment}
\usepackage[hidelinks]{hyperref}

\numberwithin{equation}{section}
\usepackage{geometry}

\allowdisplaybreaks

\def\s{\,\,\,\,}
\def\R{\mathbb{R}}

\newcounter{Cnumber}

\numberwithin{equation}{section}
\newtheorem{theorem}{Theorem}[section]
\newtheorem{lem}[theorem]{Lemma}
\newtheorem{thm}[theorem]{Theorem}
\newtheorem{pro}[theorem]{Proposition}
\newtheorem{cor}[theorem]{Corollary}
\newtheorem{defi}[theorem]{Definition}
\newtheorem{rem}[theorem]{Remark}

\makeatletter

\newcommand{\Rmnum}[1]{\expandafter\@slowromancap\romannumeral #1@}
\makeatother

\begin{document}
\title[Compactification and blow-down limits]
{Finite-Point Compactification and Blow-Down Limits of Conformal Four-Manifolds}

\author{Leqi Tang}

\thanks{Department of Mathematical Sciences,
Tsinghua University, Beijing, China.
Corresponding author.
\textit{E-mail address:}
\href{mailto:tlq23@mails.tsinghua.edu.cn}
     {\texttt{tlq23@mails.tsinghua.edu.cn}}.}

\date{}

\subjclass[2020]{Primary 53C21; Secondary 53C18, 53C23.}
\keywords{Finite-point compactification, blow-down limits,
$Q$-curvature, asymptotic volume ratio,
distance convergence, smooth approximation}

\begin{abstract}
We study finite-point compactification and blow-down limits of complete conformal metrics in dimension four.
Let $M$ be a noncompact domain in a connected closed four-manifold. Suppose that $g$ is a smooth complete conformal metric on $M$ with finite total $Q$-curvature variation.
We prove that finite-point compactification with a uniform local rescaling bound holds if and only if $g$ admits a proper blow-down and has at most Euclidean volume growth.
Equivalently, $g$ admits a singular conformal extension with
measure-valued $Q$-curvature.

In this case, the whole family of rescaled spaces converges to a finite wedge of round cones and rays. The mass of the curvature atom at each omitted point determines the corresponding cone parameter $\beta_i$, where $\beta_i=0$ for a ray. Moreover, the normalized intrinsic volume ratio tends to $\sum_i\beta_i^3$.

The analysis of the ends relies on local estimates for intrinsic distances. We also prove a Reshetnyak-type distance convergence theorem on closed four-manifolds and establish smooth approximation within a fixed conformal class.
\end{abstract}

\maketitle

\section{Introduction}

Huber’s theorem \cite{Huber1957} connects integral curvature bounds with the conformal structure of complete surfaces. It states that a complete orientable surface whose Gauss curvature has an integrable negative part is conformally equivalent to a closed surface with finitely many points removed.

In dimension four, $Q$-curvature is a natural analogue of Gauss curvature. It appears in the Chern-Gauss-Bonnet formula and has the conformal transformation law
\[
Q_g e^{4u}=P_{g_0}u+Q_{g_0}, \quad g=e^{2u}g_0.
\]
Here $P_{g_0}$ is the Paneitz operator \cite{Branson1985,Paneitz2008}. We use this convention throughout the paper. For smooth metrics, finite total $Q$-curvature variation means $\int_M |Q_g|\,dV_g<\infty$. Our aim is to find geometric conditions for finite-point compactification and to describe the blow-down limits of complete ends.

To identify the blow-down limit of each end, we need to establish the convergence of intrinsic distances on rescaled annuli. However, weak convergence of curvature measures and conformal factors alone does not ensure distance convergence.
Near curvature concentration points, shrinking neighborhoods in the background metric may still have intrinsic diameters bounded away from zero. It is therefore natural to ask under what conditions on curvature concentration the intrinsic distances converge.

A similar problem has been studied in the theory of surfaces with bounded integral curvature. In this setting, the Gauss curvature of a nonsmooth metric is described by a signed Radon measure. The theory was developed by Alexandrov and Reshetnyak \cite{Alexandrov2005,AlexandrovZalgaller1967,Reshetnyak1993}.
Reshetnyak used logarithmic potentials to construct intrinsic
distances from curvature measures. His local convergence theorem assumes weak convergence of the positive and negative curvature components, with every atom of the positive limiting component having mass below $2\pi$. Under these assumptions, the associated intrinsic distances converge uniformly on compact sets.

Troyanov \cite{Troyanov2023} discussed this theory from the conformal point of view and posed the problem of extending Reshetnyak's convergence theorem to closed surfaces. This problem was solved by Chen and Li \cite{Chen-Li}, who proved a global version in a fixed conformal class. Under diameter normalization and the same assumptions on weak convergence of curvature measures and positive curvature concentration, they proved uniform convergence of the intrinsic distances. They also established smooth approximation within the
fixed conformal class for metrics with finite intrinsic distances.

The conformal transformation law for $Q$-curvature suggests a similar approach in dimension four. We study the corresponding distance and approximation problems with signed $Q$-curvature measures in place of Gauss curvature measures. To this end, we adapt the approach of Chen and Li \cite{Chen-Li} to the fourth-order Paneitz equation.

Let $g=e^{2u}g_0$, where $u\in L^1_{\mathrm{loc}}(M)$. Suppose that
\[
  \mathbb Q_g=(P_{g_0}u+Q_{g_0})\,dV_{g_0}
\]
is a finite signed Radon measure. The equation is understood in the sense
of distributions. If $u$ is smooth, then $\mathbb Q_g=Q_g\,dV_g$.
We define the intrinsic distance by
\[
  d_g(x,y)=\inf_\gamma\int_\gamma e^u\,ds_{g_0},
\]
where $\gamma$ runs over piecewise smooth curves joining $x$ to $y$.
For nonsmooth $u$, we define the length integral using traces, as explained in Section 3.1.

As in dimension two, the concentration of positive curvature plays an important role in distance convergence. In dimension four, the corresponding threshold is $8\pi^2$. This can be seen from the logarithmic model
$$
u_a(x)=\frac{a}{8\pi^2}\log\frac{1}{|x|},
\quad \Delta^2u_a=a\delta_0.
$$
The metric $e^{2u_a}g_{\mathrm{euc}}$ has finite radial distance to the origin exactly when $a<8\pi^2$. Positive and negative curvature concentrations may cancel in the signed weak limit. We therefore impose the atomic bound on the weak limit of the positive curvature components.

\begin{theorem}\label{thm:main}
Let $(M^4,g_0)$ be a closed four-manifold with
$\ker P_{g_0}=\mathbb R$, and let $g_k=e^{2u_k}g_0$
be conformal metrics with $\operatorname{diam}(M,d_{g_k})=1$.
Assume that their $Q$-curvature measures $\mu_k=\mathbb Q_{g_k}$ admit decompositions $\mu_k=\mu_k^1-\mu_k^2$ into nonnegative finite Radon measures.
Suppose that $\mu_k^1\rightharpoonup\mu^1$ and $\mu_k^2\rightharpoonup\mu^2$, where $\mu^1$ and $\mu^2$
are finite nonnegative Radon measures.
If
\[
\mu^1(\{x\})<8\pi^2
\quad\text{for every }x\in M,
\]
then $u_k$ converges weakly in $W^{2,p}(M)$ for $1 \le p < 2$ to a function $u$, and $d_{g_k}\to d_g$ uniformly on $M\times M$, where $g = e^{2u} g_0$ and $\mu^{1}-\mu^{2}=(P_{g_0} u + Q_{g_0})dV_{g_0} $ in the sense of distributions.
\end{theorem}

We also prove smooth approximation within a fixed conformal class. Let $(M^4,g_0)$ be closed with $\ker P_{g_0}=\mathbb R$, and let $g=e^{2u}g_0$ have finite total $Q$-curvature variation and finite intrinsic distances on $M\times M$.
By Theorem \ref{thm1.2}, there exists a sequence of smooth conformal metrics $g_k=e^{2u_k}g_0$ such that, for every $1\leq p<2$,
\[
u_k\to u\quad\text{in }W^{2,p}(M),\quad \mathbb Q_{g_k}\rightharpoonup\mathbb Q_g,\quad
    d_{g_k}\to d_g\quad\text{uniformly on }M\times M.
\]
This approximation also allows atoms of mass $8\pi^2$.

For complete conformal metrics on noncompact conformally flat
four-manifolds, Theorem \ref{thm1.3} gives a corresponding local approximation under the same finiteness assumptions.
The approximating metrics are also complete.
The conformal factors converge in $W^{2,p}_{\mathrm{loc}}(M)$
for every $1\leq p<2$, the curvature measures converge weakly
as Radon measures, and the intrinsic distances converge locally uniformly on $M\times M$.

We now return to the compactification problem and the geometry of complete ends. The local distance estimates established above allow us to study the convergence of intrinsic distances on rescaled annuli. To apply these estimates, we need suitable control of the conformal factor under rescaling. In flat coordinates, the $Q$-curvature equation controls $\Delta^2u$ but leaves the biharmonic part of $u$ undetermined. Finite total $Q$-curvature variation therefore does not determine the growth of distances or volumes at infinity by itself.

Chang, Qing and Yang \cite{ChangQingYang2000} proved a Chern-Gauss-Bonnet formula for complete conformal metrics on $\mathbb R^4$ with finite total $Q$-curvature and nonnegative scalar curvature near infinity.
They also studied finite-point compactification for domains in
$S^4$. More precisely, let $M\subset S^4$ be a domain with a complete smooth metric conformal to the round metric. If
\[
0<c\leq R_g\leq C,\quad
|\nabla_g R_g|\leq C,\quad
\operatorname{Ric}_g\geq-Cg,\quad
\int_M |Q_g|\,dV_g<\infty,
\]
then $S^4\setminus M$ is finite \cite[Theorem~2.1]{ChangQingYang2000Compactification}.

More recently, Ma and Qing \cite{MaQing2025} obtained a finite-point compactification theorem in dimension four under weaker curvature assumptions. They proved that a compact singular set is finite if the conformal metric is complete near the singular set, has nonnegative scalar curvature there, and the negative part of its $Q$-curvature is
integrable near the singular set.

The compactification problem has also been studied under integral bounds on the Ricci curvature.
Carron and Herzlich \cite{CarronHerzlich2002} studied complete conformal metrics on domains in closed manifolds of dimension $n>2$. They proved finite-point compactification under $L^{n/2}$-integrability of the Ricci curvature and an additional volume growth bound. Bo Chen and Yuxiang Li \cite{ChenLi2022} later removed the assumption of volume growth.

In our setting, finite-point compactification can also be obtained from the large-scale geometry of the metric. In fact, the following criterion holds in any dimension $n\geq2$ and does not require the assumption of curvature.
Let $M$ be a noncompact connected domain in a closed connected
$n$-manifold with a complete smooth conformal metric $g$. Suppose for some $q\in M$,
\[
\liminf_{R\to\infty}
\frac{\operatorname{Vol}_g(B_R^g(q))}{R^n}<\infty,
\]
and $(M,R_k^{-1}d_g,q)$ converges in the pointed
Gromov-Hausdorff sense to a proper metric space for some
sequence $R_k\to\infty$. Then Proposition \ref{pro5} shows
that the complement of $M$ is finite. Here proper means that every closed bounded ball is compact. The volume bound and the blow-down convergence may hold along different sequences.

Finite-point compactification alone does not imply this volume
bound, even with finite total $Q$-curvature variation. An example discussed in \cite{Li2024II} is the metric $g=e^{2|x|^2}g_{\mathrm{euc}}$ on $\mathbb{R}^4=S^4\setminus\{\infty\}$. It is complete and has $Q_g=0$, but
\[
\frac{\operatorname{Vol}_g(B_R^g(0))}{R^4}\to+\infty
\quad\text{as }R\to+\infty.
\]
In this example, the conformal factor $u=|x|^2$ is biharmonic. This illustrates the need for additional control of the conformal factor under rescaling. The following proposition gives several geometric conditions under which a uniform local gradient estimate holds.

\begin{pro}\label{pro1}
Let $(\overline M,g_0)$ be a closed four-manifold and
$E\subset\overline M$ closed. Suppose that $g=e^{2u}g_0$
is smooth on $M=\overline M\setminus E$, with
$\int_M |Q_g|\,dV_g<\infty$.
Assume that one of the following conditions holds in a
neighbourhood $U$ of $E$:
\begin{enumerate}
\item $R_g\geq0$ on $U\cap M$.

\item There exists $C<\infty$ such that
\[
\int_{B_r^{g_0}(x)} |R_g|^2\,dV_g\leq C.
\]

\item There exists $C<\infty$ such that
\[
\operatorname{Vol}_g(B_s^g(x))\leq Cs^4
\quad\text{for every }x\in U\cap M\text{ and }s>0.
\]

\item There exists $C<\infty$ such that
\[
\operatorname{Vol}_g(B_r^{g_0}(x))
\leq C\operatorname{Vol}_g(B_{r/2}^{g_0}(x)).
\]
\end{enumerate}
Here $B_s^g(x)$ and $B_r^{g_0}(x)$ denote balls in
$(M,g)$ and $(\overline M,g_0)$, respectively.
Conditions {\rm(2)} and {\rm(4)} hold uniformly for
$0<r<r_1$ and $B_{2r}^{g_0}(x)\subset U\cap M$,
where $r_1>0$ is fixed.

Then there exist $p>1$, $r_0>0$, and $A<\infty$ such that
\begin{equation}\label{eq6.5}
r^{1-4/p}
\|\nabla_{g_0}u\|_{L^p(B_r^{g_0}(x),g_0)}
\leq A
\end{equation}
whenever $0<r<r_0$ and $B_{2r}^{g_0}(x)\subset M$.
\end{pro}

When the omitted set is finite, \eqref{eq6.5} allows us to control the conformal factors on rescaled annuli and to study the asymptotic geometry of each end. Under the assumption of finite total $Q$-curvature variation, a Euclidean upper volume bound at a fixed base point also implies \eqref{eq6.5} when the omitted set is finite (Proposition \ref{pro2}).

These observations lead to our main result, which relates finite-point compactification, conformal extension and blow-down convergence.

For $\beta>0$, let $C_\beta$ be the metric cone over
$(S^3,\beta^2g_{S^3})$, and set $C_0=[0,\infty)$
with the usual distance.
We write $\bigvee_{i=1}^m C_{\beta_i}$ for the space
obtained by identifying the origins of the cones and rays,
with the induced length distance.

\begin{thm}\label{thm6.9}
Let $(\overline M,g_0)$ be a closed connected four-manifold,
and let $E\subset\overline M$ be closed.
Set $M=\overline M\setminus E$.
Assume that $M$ is connected and noncompact and that
$g=e^{2u}g_0$ is smooth and complete.
Suppose that $\int_M|Q_g|\,dV_g<\infty$.
Fix $q\in M$. Then the following statements are equivalent:
\begin{enumerate}
\item
$E$ is finite and $g$ satisfies \eqref{eq6.5}.

\item
A proper blow-down exists at $q$ and
\[
\limsup_{R\to\infty}
\frac{\operatorname{Vol}_g(B_R^g(q))}{R^4}<\infty.
\]

\item
As $R\to+\infty$, $(M,R^{-1}d_g,q)$ converges in
the pointed Gromov-Hausdorff sense to a finite wedge of round
cones and rays, and
\[
\lim_{R\to+\infty}
\frac{\operatorname{Vol}_g(B_R^g(q))}{R^4}<+\infty.
\]

\item
$u$ admits an extension $\bar u\in L^1(\overline M,g_0)$
such that $\bar g=e^{2\bar u}g_0\in\mathcal M(\overline M,g_0)$.
\end{enumerate}
More precisely, if these equivalent conditions hold,
write $E=\{p_1,\ldots,p_m\}$. Then there exist
$\beta_1,\ldots,\beta_m\geq0$ such that
\begin{equation}\label{eq6.6}
(M,R^{-1}d_g,q)
\xrightarrow[R\to+\infty]{\mathrm{pGH}}
\bigvee_{i=1}^mC_{\beta_i},
\end{equation}
and, with $V_4=\frac{\pi^2}{2}$,
\begin{equation}\label{eq6.7}
\lim_{R\to+\infty}
\frac{\operatorname{Vol}_g(B_R^g(q))}{V_4R^4}
=\sum_{i=1}^m\beta_i^3.
\end{equation}

In this case, the extension $\bar u$ belongs to
$W^{2,p}(\overline M,g_0)$ for every $1\le p<2$.
Moreover, $\bar g=e^{2\bar u}g_0\in\mathcal M(\overline M,g_0)$
and
\[
    \mathbb Q_{\bar g}
    =
    \widehat{\mathbb Q}_g
    +8\pi^2\sum_{i=1}^{m}(1+\beta_i)\delta_{p_i},
\]
where $\widehat{\mathbb Q}_g$ denotes the extension of
$\mathbb Q_g$ by zero to $\overline M$.

If, in addition, one of the geometric conditions in
Proposition \ref{pro1} holds, then (1) may be replaced
by the finiteness of $E$, and $\limsup$ in (2) may
be replaced by $\liminf$.
\end{thm}

The limiting spaces may contain non-Euclidean cones and
rays. For comparison, Li and Wang \cite{LiWang2024}
proved that conformal metrics of infinite volume on
punctured balls in dimension $n\geq3$, with
$L^{n/2}$-integrable scalar curvature, have Euclidean
blow-downs and normalized asymptotic volume ratio one.
Li and Xu \cite{LiXu2026} proved a lower bound
for the intrinsic asymptotic volume ratio of complete normal
metrics on $\mathbb R^n$. They obtained equality under
nonnegative $Q$-curvature.
Recently, Liu and Ma \cite{LiuMa2026} studied complete simply connected locally conformally flat four-manifolds with nonnegative scalar curvature and nonnegative $Q$-curvature near infinity. They identified each end invariant in the Chern-Gauss-Bonnet formula with the cube root of the normalized asymptotic volume ratio of the corresponding end.
In our four-dimensional setting, Theorem \ref{thm6.9}
gives a precise asymptotic volume ratio and identifies
the limit of the whole rescaled family, without a sign
assumption on $Q$-curvature.

The blow-down analysis follows the approach in the author's unpublished manuscript \emph{On Complete Alexandrov Surfaces with Bounded Integral Curvature} (2026). We give the four-dimensional arguments in Section 6.

The paper is organized as follows. Section 2 collects the estimates and approximation results used later. Section 3 establishes local estimates for the intrinsic
distance. Section 4 develops the bubbling and neck analysis and proves Theorem \ref{thm:main}. Section 5 establishes smooth approximation theorems for conformal metrics with measure-valued Q-curvature. Section 6 proves the finite-point compactification criterion in Proposition \ref{pro5} and establishes the blow-down and volume ratio formulas in Theorem \ref{thm6.9}.
The appendix contains auxiliary proofs and extends several Euclidean results to general smooth backgrounds.

\section{Preliminaries}

In this section, we collect the background material necessary for the four-dimensional analysis. 
We begin by introducing the $Q$-curvature measure and its basic properties, which serve as the 
four-dimensional analogue of the Gauss curvature measure in \cite{Chen-Li}. 

\subsection{Signed Radon measures and $Q$-curvature}

Let $M$ be a smooth four-dimensional manifold without boundary, equipped with a Riemannian 
metric $g_0$. We denote by $Q_{g_0}$ its $Q$-curvature and by $dV_{g_0}$ its volume form. 
Recall that the $Q$-curvature is a fourth-order curvature quantity that transforms under 
$g = e^{2u}g_0$ as
\[
Q_g = e^{-4u}\bigl(Q_{g_0}+P_{g_0} u\bigr).
\]

For a function $u \in L^1_{\mathrm{loc}}(M)$ such that $Q_{g_0}+P_{g_0} u$ is a signed Radon 
measure, we define the conformal metric $g = e^{2u}g_0$ and set
\[
dV_{g_u} := e^{4u} dV_{g_0}, \quad \mathbb{Q}_{g} := \mu(g),
\]
where $\mu(g)$ is the signed Radon measure given by
\[
\int_{M} \phi \, d\mu(g) = \int_{M} \bigl( \phi Q_{g_0} + u P_{g_0} \phi \bigr) dV_{g_0}, 
\quad \forall \phi \in C_0^\infty(M).
\]
We call $\mathbb{Q}_{g}$ the \emph{$Q$-curvature measure} of $g$. When $u$ is smooth, 
this coincides with $\mathbb{Q}_{g} = Q_g dV_{g}$.

We denote by $\mathcal M(M,g_0)$ the class of possibly singular conformal metrics $g=e^{2u}g_0$, where $u\in L^1_{\mathrm{loc}}(M)$ and the distribution $\mathbb{Q}_g$ defined above is a locally finite signed Radon measure.
Finite total $Q$-curvature variation means $|\mathbb{Q}_g|(M)<+\infty$.

We work in $g_0$-normal coordinates: on small charts $g_0$ is
uniformly comparable to the Euclidean metric, so that lengths
$ds_{g_0}$, distances $d_{g_0}$, and volume elements are equivalent to their Euclidean counterparts.

\subsection{Uniform estimates}

Throughout the paper, $D\subset\mathbb R^4$ denotes the open unit ball centered at the origin and $g_{\mathrm{euc}}$ the Euclidean metric. For $r>0$ and $x\in\mathbb R^4$ we write
\[
D_r(x):=x+rD=\{z:\ |z-x|<r\},\quad D_r:=D_r(0),
\]
and $\overline{xy}$ denotes the segment joining $x$ and $y$.

Let $\mu$ be a signed Radon measure in the domain $\Omega \subset \mathbb{R}^4$. By Jordan decomposition, there exist unique nonnegative Radon measures $\mu^+, \mu^-$ such that $\mu = \mu^+ - \mu^-$ and $|\mu| = \mu^+ + \mu^-$. We write
\[
\mathbb{Q}_g = \mathbb{Q}_g^+ - \mathbb{Q}_g^-, \quad |\mathbb{Q}_g| = \mathbb{Q}_g^+ + \mathbb{Q}_g^-.
\]

We first recall some basic properties of logarithmic potentials associated with signed Radon measures in \(\mathbb{R}^4\). The following estimates are derived from the logarithmic potential representation and standard interior estimates for biharmonic functions.

\begin{pro}\label{A1}
Let $\mu$ be a finite signed Radon measure supported in $D \subset \mathbb{R}^4$ with $0 < |\mu|(\mathbb{R}^4) < +\infty$, and define
\[
I_\mu(x) = \int_D \Phi(x-y)\,d\mu(y), \quad \Phi(x) = -\frac{1}{8\pi^2}\log|x|.
\]
Then $I_\mu$ is a weak solution of $\Delta^2 I_\mu = \mu$ in $\mathbb{R}^4$, and for any $D_R \subset \mathbb{R}^4$ we have $I_\mu \in W^{2,q}(D_R)$ for any $q \in [1,2)$ with
\[
\|\nabla I_\mu\|_{L^q(D_R)} \le C(q) |\mu|(\mathbb{R}^4) R^{4/q-1}, \quad 
\|\nabla^2 I_\mu\|_{L^q(D_R)} \le C(q) |\mu|(\mathbb{R}^4) R^{4/q-2}.
\]
Moreover, for any $p < 32\pi^2$,
\[
\int_{D_R} \exp\Big( \frac{p |I_\mu(x)|}{|\mu|(\mathbb{R}^4)} \Big) dx \le C(R,p).
\]
\end{pro}

\begin{cor}\label{A2}
Let $\mu$ be a signed Radon measure on $\mathbb{R}^4$ supported in $D \subset \mathbb{R}^4$ with $|\mu|(D) < \tau$. Suppose $u \in L^1(D)$ satisfies 
\[
\Delta^2 u = \mu \quad \text{weakly in } D, \quad \|u\|_{L^1(D)} < \gamma.
\]
Then the following holds:
\begin{enumerate}
    \item $u \in W^{2,q}(D_{1/2})$ for any $1 \le q < 2$, and
    \[
    \|u\|_{W^{2,q}(D_{1/2})} \le C(q) \bigl(\|u\|_{L^1(D)} + |\mu|(D)\bigr).
    \]
    \item For any $p < \frac{32\pi^2}{\tau}$, there exists $\beta = \beta(\tau, p, \gamma)$ such that
    \[
    \int_{D_{1/2}} e^{p|u|} \, dx \le \beta.
    \]
    \item Moreover, for any $1 \le q < 2$ that satisfies 
    $\frac{2q}{2-q}<\frac{32\pi^2}{\tau}$, one has
    \[
    \|e^u\|_{W^{2,q}(D_{1/2})} \le \beta',
    \]
    where $\beta'$ depends only on $q$, $\tau$, and $\gamma$.
\end{enumerate}
\end{cor}

\begin{lem}\label{lem1.5}
Let $u\in L^1_{\mathrm{loc}}(D)$ satisfy $\Delta^2u=\mu$
in the sense of distributions, where $\mu$ is a finite
signed Radon measure. If $\|\nabla u\|_{L^1(D)} \le A$, then for every $0<r\le 1/2$,
\[
 \|\nabla u\|_{L^q(D_r)} \le C A r^{\frac{4}{q}} + C(q) r^{\frac{4-q}{q}} |\mu|(D),
 \quad 1\leq q<4,
\]
\[
\|\nabla^2 u\|_{L^q(D_r)} \le C A r^{\frac{4}{q}} + C(q) r^{\frac{4-2q}{q}} |\mu|(D),
 \quad 1\leq q<2.
\]
\end{lem}

We next record the corresponding local estimates for the Paneitz operator on a closed four-manifold.

\begin{lem}\label{lem1.7}
Let $(M^4,g_0)$ be a closed four-manifold and assume that $\ker P_{g_0}=\mathbb R.$ Let $g=e^{2u}g_0$ be a conformal metric and $u$ satisfy $P_{g_0} u=\mu$, where $\mu$ is a signed Radon measure.
Then for all $0<r\le r_0$ and $1\le q<4$,
\[
r^{q-4}\int_{B_r(x)}|\nabla u|^q\le C |\mu|(M)^q.
\]
Moreover, for every $1\le q<2$,
\[
r^{2q-4}\int_{B_r(x)}|\nabla^2u|^q
\le C|\mu|(M)^q.
\]
Here, $r_0>0$ depends only on $(M,g_0)$,
and $C>0$ depends only on $(M,g_0)$ and $q$.
\end{lem}
\begin{proof}
Let $G$ be the normalized Green kernel of $P_{g_0}$.
Since $\ker P_{g_0}=\mathbb R$, we have
\[
u-\bar u=\int_M G(\cdot,y)\,d\mu(y).
\]
The Green kernel estimates give
\[
|\nabla_x^jG(x,y)|
\leq C d_{g_0}(x,y)^{-j},
\quad j=1,2.
\]
By Minkowski's inequality, for $j=1,2$ and $1\leq q<4/j$,
\[
\|\nabla^j u\|_{L^q(B_r(x))}
\leq \int_M
\|\nabla_x^jG(\cdot,y)\|_{L^q(B_r(x))}\,d|\mu|(y)
\leq C r^{4/q-j}|\mu|(M).
\]
This proves both estimates.
\end{proof}

We finally record a stability result for the biharmonic equation that will be used in the distance estimates.

\begin{lem}\label{A3}
Let $\mu_k$ be a signed Radon measure on a bounded domain $D \subset \mathbb{R}^4$, and let $u_k \in L^1_{\rm loc}(D)$ satisfy 
\[
\Delta^2 u_k = \mu_k \quad \text{weakly}.
\] 
Assume that $\mu_k \to \mu$ weakly as measures and $u_k \to u$ in $L^1_{\rm loc}(D)$. Then:

\begin{enumerate}
    \item $\Delta^2 u = \mu$ weakly, and $u_k \rightharpoonup u$ in $W^{2,q}_{\rm loc}(D)$ for all $1 \le q < 2$;
    \item If $|\mu_k|(D) \to 0$, then $u_k \to u$ strongly in $W^{2,q}_{\rm loc}(D)$ for all $1 \le q < 2$, and $u$ is biharmonic in $D$.
\end{enumerate}
\end{lem}

\subsection{Smooth approximation}

The proofs of the following two approximation
propositions are given in Appendix \ref{Smooth approximation}.

\begin{pro}\label{pro1.2}
Let $(M^4,g_0)$ be a closed four-manifold and assume that
$\ker P_{g_0}=\mathbb R$. Let $g=e^{2u}g_0$ be a conformal metric such that $P_{g_0}u=\mu$ in the sense of distributions, where $\mu$ is a finite signed Radon measure
on $M$. Then there exists a sequence $u_k\in C^\infty(M)$ such that, for
every $1\le q<2$,
\[
u_k\to u\quad\text{in }W^{2,q}(M,g_0),
\]
and
\[
P_{g_0}u_k\rightharpoonup\mu
\quad\text{as signed Radon measures on }M.
\]
Moreover,
\[
\sup_k |P_{g_0}u_k|(M)\le |\mu|(M).
\]

Setting $g_k=e^{2u_k}g_0$, we have
\[
\mathbb Q_{g_k}\rightharpoonup\mathbb Q_g
\quad\text{as signed Radon measures}
\]
and
\[
\sup_k|\mathbb Q_{g_k}|(M)
\le|\mu|(M)+\int_M|Q_{g_0}|\,dV_{g_0}.
\]

\end{pro}

We next turn to the noncompact conformally flat setting.

\begin{pro}\label{pro1.4}
Let $(M^4,g_0)$ be a conformally flat four-manifold and
let $g=e^{2u}g_0$ be a conformal metric whose $Q$-curvature
measure $\mathbb Q_g$ is a finite signed Radon measure.
Then there exist $u_k\in C^\infty(M)$ such that, setting
$g_k=e^{2u_k}g_0$,
\[
u_k\to u \quad\text{in }W^{2,q}_{\mathrm{loc}}(M,g_0)
\quad\text{for every }1\le q<2,
\]
and
\[
\mathbb Q_{g_k}\rightharpoonup\mathbb Q_g \quad\text{weakly as Radon measures on $M$} .
\]
Moreover,
\[
|\mathbb Q_{g_k}|\rightharpoonup|\mathbb Q_g|,\quad
(\mathbb Q_{g_k})^\pm
\rightharpoonup(\mathbb Q_g)^\pm
\quad\text{ as Radon measures on }M,
\]
and for every compact set $K\subset M$,
\[
    \sup_k|\mathbb Q_{g_k}|(K)<\infty.
\]
\end{pro}

With these preliminary results at hand, we are now ready to study the distance function associated with the singular conformal metric $g = e^{2u}g_0$ and to prove the distance comparison theorem in the next section.

\section{Distance functions}

\subsection{Definition and basic properties}
Let $(M^4,g_0)$ be a connected Riemannian manifold and let $g=e^{2u}g_0\in\mathcal M(M,g_0)$. Using a local parametrix, the kernel argument in the proof of Lemma \ref{lem1.7} gives
$u\in W^{2,q}_{\mathrm{loc}}(M)$ for every $1\le q<2$. Taking $q\in(3/2,2)$, the trace theorem allows us to define 
\[
d_{g,M}(x,y) :=\inf_\gamma\int_\gamma e^u\,ds_{g_0}\in[0,+\infty], 
\] 
where $\gamma$ ranges over piecewise smooth curves joining $x$ to $y$ in $M$, and $e^u$ along each smooth regular piece is understood as $e^{\operatorname{Tr}_\gamma u}$. Constant curves have length zero. We denote the above curve integral by $\ell_g(\gamma)$; restricting the admissible curves to an open set $\Omega$ defines $d_{g,\Omega}$.

Set
\[
A_\tau:=\{x\in M:|\mathbb{Q}_g|(\{x\})\ge\tau\},
\quad \tau>0.
\]
For $0<\epsilon<8\pi^2$, the local logarithmic-potential
representation and Jensen's inequality give
$e^u\in L^p_{\mathrm{loc}}(M\setminus A_\epsilon)$
for every $4<p<32\pi^2/\epsilon$.
Polar coordinates and H\"older's inequality allow us to
join any two points in $M\setminus A_\epsilon$ by a finite
chain of coordinate segments of finite $g$-length.
Consequently,
\[
d_{g,M}(x,y)<+\infty,
\quad x,y\in M\setminus A_\epsilon.
\]

The following elementary properties will be used repeatedly in the sequel.

\begin{lem}\label{lem:distanceprops}
Let $\Omega_1, \Omega_2$ be relatively compact domains in $M$ with piecewise smooth 
boundaries, $\overline{\Omega}_1 \subset \Omega_2$. Then:
\begin{enumerate}
\item $d_{g,\Omega_2}(x, \partial\Omega_1) = \inf\{\ell_g(c) : c(0)=x,\; c(1)\in\partial\Omega_1,\; 
c((0,1))\subset\Omega_1\}$ for $x\in\Omega_1$;
\item $d_{g,M}(\partial\Omega_1, \partial\Omega_2) = \inf\{\ell_g(c) : c(0)\in\partial\Omega_1,\; 
c(1)\in\partial\Omega_2,\; c((0,1))\subset\Omega_2 \setminus \overline{\Omega_1}\}$;
\item $d_{g,\Omega_2}(x,y) \le d_{g,\Omega_1}(x,y)$ for $x,y\in\Omega_1$;
\item If $x,y\in\Omega_1$ and $d_{g,\Omega_2}(x,y) \ne d_{g,M}(x,y)$, then 
$d_{g,M}(x,y) \ge d_{g,M}(\partial\Omega_1, \partial\Omega_2)$.
\end{enumerate}
\end{lem}

\begin{defi}
Let $\Omega$ be a relatively compact domain in $M$.
A relatively compact domain $U$ containing $\overline{\Omega}$ is called a \textbf{quasi-geodesic convex neighborhood} of $\Omega$ if for any $x,y\in \Omega$, and a curve $\gamma$ from $x$ to $y$ in $M$ , there exists another curve $\gamma^{\prime}$ from $x$ to $y$ , such that $\gamma^{\prime}\subset U$ and $\ell_{g}(\gamma^{\prime})\leq \ell_{g}(\gamma )$ .
\end{defi}

The above definition immediately implies that
\[
d_{g,U}|_{\Omega\times\Omega}=d_{g,M}|_{\Omega\times\Omega}.
\]
Indeed, for every $x,y\in\Omega$, any curve in $M$ joining $x$ and $y$
can be replaced by a curve contained in $U$ whose length is not greater.

\begin{lem}\label{lem1.2}
Let $(M,g)$ be a Riemannian manifold and let $\Omega\subset U\subset M$ be relatively compact domains with piecewise smooth boundaries. If
\[
d_{g,M}(\partial \Omega,\partial U) > \operatorname{diam}(\Omega, d_{g,M}),
\]
then $U$ is a quasi-geodesic convex neighborhood of $\Omega$.
\end{lem}

\subsection{Distance comparison under small total curvature}

We first work in the Euclidean setting. For
$g=e^{2u}g_{\mathrm{euc}}\in\mathcal M(D)$, we write
$\mathbb Q_g=\Delta^2u$ in the sense of distributions
and assume $|\mathbb Q_g|(D)<\infty$. Applications to general smooth backgrounds are treated in Appendix B.

\begin{lem}\label{lem1.1}
Let $g=e^{2u}g_{\mathrm{euc}}\in\mathcal{M}(D)$. Assume that $\|\nabla u\|_{L^{1}(D)}<A$. Then for any $\epsilon > 0$ and $q \in (3, 4)$, there exists a constant
$C = C(\epsilon, q) > 0$ such that, for every $x\in D$ with
$\overline{D}_{2|x|}(0)\subset D$ and every piecewise smooth curve
$\gamma \subset D$ connecting $0$ to $x$, the inequality
\[
\int_{\gamma} e^{u} \, ds \geq e^{u_{0,|x|}} |x| \, e^{- C |x|^{1 - \frac{4}{q}} \|\nabla u\|_{L^{q}(D_{2|x|})} - \epsilon }
\]
holds, where $u_{0,|x|}$ is the average of $u$ over $D_{|x|}(0)$.
\end{lem}
\begin{proof}
The proof is similar to that of \cite[Lemma 3.4]{Chen-Li}.
We give the details in Appendix \ref{Distance estimates}.
\end{proof}

\begin{cor}\label{cor1.2}
Let $g = e^{2u} g_{\mathrm{euc}} \in \mathcal{M}(D)$ and assume $\|\nabla u\|_{L^1(D)} < A$. Then for any $\epsilon > 0$, there exist constants $r(\epsilon), \tau(\epsilon) > 0$ such that if $|\mathbb{Q}_g|(D) < \tau(\epsilon)$, then for all
$x \in D_{r(\epsilon)}\setminus\{0\}$,
\[
e^{u_{0,|x|} - 2\epsilon} \le \frac{d_{g,D}(0,x)}{|x|} \le e^{u_{0,|x|} + 2\epsilon}.
\]
Moreover, for every $0 < r \le r(\epsilon)$ and every
$x \in \overline{D}_{r}\setminus\{0\}$,
\[
\frac{d_{g,D}(0,x)}{r} \le e^{u_{0,r} + 2\epsilon}.  
\]
\end{cor}

\begin{proof}
Fix $q\in(3,4)$. By Lemma \ref{lem1.1}, for any $\epsilon>0$, there exists $C=C(\epsilon,q)>0$ such that whenever $\overline{D}_{2|x|}(0)\subset D$, every piecewise smooth curve $\gamma\subset D$ connecting $0$ to $x$ satisfies
\[
\int_{\gamma} e^{u} \, ds \ge e^{u_{0,|x|}} |x| \,
e^{-C |x|^{1 - \frac{4}{q}} \|\nabla u\|_{L^{q}(D_{2|x|})} - \epsilon}.
\]
According to Lemma \ref{lem1.5} (applied on the ball $D_{2|x|}$), we can choose $r(\epsilon), \tau(\epsilon)$ with
$2r(\epsilon)<\min\{\tfrac12,\operatorname{dist}(0,\partial D)\}$ such that, when $|\mathbb{Q}_g|(D) < \tau(\epsilon)$ and $|x| < r(\epsilon)$,
\[
C |x|^{1 - \frac{4}{q}} \|\nabla u\|_{L^q(D_{2|x|})} \le \epsilon.
\]
It follows that
\[
d_{g,D}(0,x) \ge e^{u_{0,|x|} - 2\epsilon} |x|.
\]

On the other hand, we assume that the ball-form upper bound fails. Then there exists $\epsilon > 0$, a sequence $g_k = e^{2u_k}g_{\mathrm{euc}} \in \mathcal{M}(D)$ with $\|\nabla u_k\|_{L^1(D)} < A$, and $x_k \in \overline{D}_{r_k}\setminus\{0\}$ with $r_k \to 0$ such that
\[
|\mathbb{Q}_{g_k}|(D) \to 0 \quad \text{and} \quad
\frac{d_{g_k,D}(0,x_k)}{r_k} > e^{\epsilon + (u_k)_{0,r_k}}.
\]
Set
\[
\rho_k:=|x_k|\le r_k,\quad
\lambda_k:=\frac{\rho_k}{r_k}\in(0,1],\quad
y_k:=\frac{x_k}{r_k}\in\overline{D}_1,\quad
\hat y_k:=\frac{y_k}{|y_k|}\in\partial D_1 .
\]
Note that
\[
r_k^{1 - \frac{4}{q}} \|\nabla u_k\|_{L^q(D_{2r_k})}
\le C\bigl(A r_k+|\mathbb{Q}_{g_k}|(D)\bigr)\to0,
\]
define
\[
u_k'(y)=u_k(r_k y)-(u_k)_{0,r_k},
\]
then
\[
\|\nabla u_k'\|_{L^q(D_2)} = r_k^{1 - \frac{4}{q}}
\|\nabla u_k\|_{L^q(D_{2r_k})} \to 0.
\]

Let $\tilde\mu_k$ be the push-forward of $\mathbb{Q}_{g_k}|_{D_{2r_k}}$ under the map $z\mapsto z/r_k$, so that $\Delta^2 u_k'=\tilde\mu_k$ in $D_2$ and
$m_k:=|\tilde\mu_k|(D_2)=|\mathbb{Q}_{g_k}|(D_{2r_k})\to 0$.
We decompose $u_k'=\bar v_k+I_{\tilde\mu_k}$ in $D_2$. By Proposition \ref{A1},
\[
\|\nabla\bar v_k\|_{L^q(D_2)}
\le\|\nabla u_k'\|_{L^q(D_2)}+C(q)m_k,
\]
then the interior estimates give
\[
\|\nabla\bar v_k\|_{L^1(D_{3/2})}
\le C\|\nabla\bar v_k\|_{L^q(D_2)}
\le C\|\nabla u_k'\|_{L^q(D_2)}+Cm_k\to0.
\]
Moreover, $|(I_{\tilde\mu_k})_{D_{3/2}}|\le C m_k\to0$, and
\[
(\bar v_k)_{D_{3/2}}
=(u_k)_{0,\frac32r_k}-(u_k)_{0,r_k}-(I_{\tilde\mu_k})_{D_{3/2}},
\]
with
\[
\big|(u_k)_{0,\frac32r_k}-(u_k)_{0,r_k}\big|
\le C r_k^{1-\frac4q}\|\nabla u_k\|_{L^q(D_{2r_k})}\to0
\]
by Poincar\'e and H\"older. Hence
\[
\sup_{D_1}|\bar v_k|
\le C\|\nabla\bar v_k\|_{L^1(D_{3/2})}
+C|(\bar v_k)_{D_{3/2}}|\to0.
\]

Writing $\tilde\mu_k=\tilde\mu_k^{+}-\tilde\mu_k^{-}$ and
$\alpha_k:=|\tilde\mu_k^{+}|(D_2)/8\pi^{2}\to0$ (if
$|\tilde\mu_k^{+}|(D_2)=0$, the estimate below is trivial), we have
$-I_{\tilde\mu_k^{-}}\le\frac{\log3}{8\pi^{2}}m_k$ on $\overline D_1$.
Jensen's inequality gives
\[
e^{I_{\tilde\mu_k^{+}}(x)}
\le\int_{\overline D_2}|x-w|^{-\alpha_k}\,
\frac{d\tilde\mu_k^{+}(w)}{|\tilde\mu_k^{+}|(D_2)}
\quad\text{for } x\in\overline D_1 .
\]
Therefore, by Tonelli's theorem, applied at $x=s\hat y_k$, together with the change of variables $s=t\,|y_k|$, 
we obtain
\[
\lambda_k\int_0^1 e^{I_{\tilde\mu_k^{+}}(ty_k)}\,dt
=\int_0^{\lambda_k} e^{I_{\tilde\mu_k^{+}}(s\hat y_k)}\,ds
\le\int_{\overline D_2}\bigg(\int_0^{\lambda_k}|s\hat y_k-w|^{-\alpha_k}\,ds\bigg)
\frac{d\tilde\mu_k^{+}(w)}{|\tilde\mu_k^{+}|(D_2)}
\le\frac{2^{\alpha_k}}{1-\alpha_k},
\]
and consequently
\[
\lambda_k\int_0^1 e^{u_k'(ty_k)}\,dt
\le e^{\sup_{D_1}|\bar v_k|}\,e^{\frac{\log3}{8\pi^{2}}m_k}\,\big(\frac{2^{\alpha_k}}{1-\alpha_k}\big)
\ \le\ e^{\epsilon}
\]
for all sufficiently large $k$. Since
$d_{g_k,D}(0,x_k)\le\int_{\overline{0x_k}}e^{u_k}\,ds$,
\[
\int_{\overline{0x_k}}e^{u_k}\,ds
=\rho_k\int_0^1 e^{u_k(tx_k)}\,dt
=\lambda_k\,r_k\,e^{(u_k)_{0,r_k}}\int_0^1 e^{u_k'(ty_k)}\,dt,
\]
we conclude
\[
\frac{d_{g_k,D}(0,x_k)}{r_k}
\le \lambda_k\, e^{(u_k)_{0,r_k}}\int_0^1 e^{u_k'(ty_k)}\,dt
\le e^{(u_k)_{0,r_k}+\epsilon}
\]
for all sufficiently large $k$, contradicting
$\frac{d_{g_k,D}(0,x_k)}{r_k}>e^{\epsilon+(u_k)_{0,r_k}}$.
\end{proof}

\begin{cor}\label{cor1.4}
Assume $g = e^{2u}g_{\mathrm{euc}} \in \mathcal{M}(D)$ with $\|\nabla u\|_{L^1(D)} \le A$. There exist constants
\[
0<c_0\le\min\left\{ \frac{32\pi^2}{5},\ \frac{\log 2}{2C(3/2)C_P} \right\}
\quad\text{and}\quad r_0>0,
\]
both depending only on $A$ (where $C(3/2)$ is the constant in Lemma \ref{lem1.5} and $C_P$ the Poincar\'e constant in dimension four), such that if $|\mathbb Q_g|(D) < c_0$, then for any $y \in D_{r_0}(x) \subset D_{2r_0}(x) \subset D_{1/2}$,
\[
d_{g,D}(y,x) = d_{g,D_{2r_0}(y)}(y,x).
\]
Moreover, for any $\Omega \subset D$, if $D_{2r_0} \subset \Omega$ then
\[
d_{g,\Omega}|_{D_{r_0/4}\times D_{r_0/4}} = d_{g,D_{2r_0}}|_{D_{r_0/4}\times D_{r_0/4}}.
\]
\end{cor}
\begin{proof}
The proof follows the curve comparison argument in \cite[Corollary 3.6]{Chen-Li}, using Corollary \ref{cor1.2}
and Lemma \ref{lem1.5}.
\end{proof}

\begin{lem}\label{lem1.4}
Let $(M,g_0)$ be a four-dimensional Riemannian manifold and
let $g=e^{2u}g_0\in\mathcal M(M,g_0)$.
Fix $p\in M$ and $0<\tau<32\pi^2$, and assume that
$d_{g,M}(p,\cdot)$ is finite almost everywhere on $M$.
Then, for every $1\le q<32\pi^2/\tau$, we have
\[
d_{g,M}(p,\cdot)\in W^{1,q}_{\mathrm{loc}}(M\setminus A_\tau),
\]
where $A_\tau=\left\{x\in M:\,|\mathbb Q_g|(\{x\})\ge \tau\right\}$.
Moreover,
\[
|\nabla^{g_0}d_{g,M}(p,x)|\le e^{u(x)}
\]
for almost every $x\in M\setminus A_\tau$.
In particular, $d_{g,M}(p,\cdot)\in C^0(M \setminus A_{8\pi^2})$.

\end{lem}

\begin{proof}
Let $f=d_{g,M}(p,\cdot)$. Fix $x_0\in M\setminus A_\tau$ and take $1<q<\frac{32\pi^2}{\tau}$.
Let $(U,x)$ be a coordinate chart around $x_0$.
Since $|\mathbb Q_g|(\{x_0\})<\tau$, the local
Green representation and Corollary \ref{A2} give, after shrinking and rescaling the chart, $e^u\in L^q(D)$.
Moreover, $g_0$ is uniformly comparable to the
Euclidean metric on the chart.

Now we show that $f$ has weak derivatives in $L^q$.
Let $h\in\mathbb R^4$ with $0<|h|<1/2$.
For almost every $x\in D_{1/2}$, the triangle
inequality gives
\[
|f(x+h)-f(x)|
\le \int_0^1 e^{u(x+th)}
|h|_{g_0(x+th)}\,dt\le C|h|\int_0^1e^{u(x+th)}\,dt.
\]
Using Jensen's inequality and Fubini's theorem,
we obtain
\[
\begin{aligned}
\int_{D_{1/2}}
\left|\frac{f(x+h)-f(x)}{|h|}\right|^q dx
&\le C\int_{D_{1/2}}
\left(\int_0^1e^{u(x+th)}\,dt\right)^q dx\\
&\le C\int_0^1\int_{D_{1/2}}
e^{qu(x+th)}\,dx\,dt\le C\int_{D}e^{qu}\,dx.
\end{aligned}
\]
Therefore,
\[
\sup_{0<|h|<1/2}\left\|\frac{f(\cdot+h)-f}{|h|}\right\|_{L^q(D_{1/2})}<\infty.
\]
Since $f$ is finite almost everywhere, applying Fubini's theorem also gives $f\in L^q(D_{1/2})$.
By \cite[Proposition 9.3]{Brezis2011},
\[
f\in W^{1,q}(D_{1/2}).
\]

When $\tau<8\pi^2$, choosing $4<q<\frac{32\pi^2}{\tau}$, the Sobolev embedding theorem yields $f\in C^0$.
\end{proof}

\section{Reshetnyak convergence on closed manifolds}

In this section, we prove a four-dimensional generalization of Reshetnyak's convergence theorem. We first establish local uniform convergence of the functions $d_{g_k,D}$ under a small total $Q$-curvature assumption (Proposition \ref{pro1.3}). We then prove a four-dimensional three-circle lemma (Lemma \ref{lem1.3}) and use it to rule out nontrivial bubbles when every point mass of the $Q$-curvature measure is less than $8\pi^2$ (Proposition \ref{pro1.5}). Combining these results, we obtain the global convergence theorem (Theorem \ref{thm1} and Theorem \ref{thm:main}). 

\subsection{Local uniform convergence under small total curvature}

We begin by recalling the notion of an $a$-string introduced in \cite{Chen-Li}.

\begin{defi}[$a$-string]
Let $(X,d)$ be a metric space. A finite ordered set of points $\alpha = (x_0, x_1, \dots, x_m) \subset X$ is called an \textbf{$a$-string} if for every $i = 1, \dots, m$,
\[
a \le d(x_{i-1}, x_i) \le 2a.
\]
We denote by $\Gamma_a(X,d)$ the collection of all $a$-strings in $(X,d)$. For $\alpha \in \Gamma_a(X,d)$, we define 
\[
\alpha^- = x_0,\quad \alpha^+ = x_m,\quad \ell(\alpha) = m,
\]
and for any other distance $d'$ on $X$, the $d'$-length of $\alpha$ as
\[
 \mathcal{L}_{d'}(\alpha) = \sum_{i=1}^{m} d'(x_{i-1}, x_i).
\]
\end{defi}

We recall the following lemma from \cite{Chen-Li}.

\begin{lem}\label{lem1.6}
Let $\gamma : [0,1] \to D \subset \mathbb{R}^4$ be a piecewise $C^1$ curve with $|\gamma(1)-\gamma(0)|\ge a>0$. Then there exists $\alpha \in \Gamma_a(D, d_{\mathrm{euc}})$ such that $\alpha^- = \gamma(0)$, $\alpha^+ = \gamma(1)$, $\alpha \subset \gamma([0,1])$.
\end{lem}

We are now in a position to prove the main result of this subsection.

\begin{pro}\label{pro1.3}
Let $D\subset\mathbb{R}^4$, $g_k=e^{2u_k}g_{\mathrm{euc}}\in\mathcal{M}(D)$ and $g=e^{2u}g_{\mathrm{euc}}\in\mathcal{M}(D)$. Assume that $\|\nabla u\|_{L^1(D)}\le A$, $|\mathbb{Q}_{g_k}|(D)<c_0$ and $u_k\to u$ in $L^1_{\mathrm{loc}}(D)$, where $c_0$ is as in Corollary \ref{cor1.4}.
Then there exists $r_0>0$ such that
\[
d_{g_k,D}\to d_{g,D}\quad\text{in }C^0(D_{r_0/4}\times D_{r_0/4}).
\]
\end{pro}
\begin{proof}
Since $\frac{32\pi^2}{c_0} > 4$, by Corollary \ref{A2} and Lemma \ref{lem1.4}, applying Morrey's inequality to each variable, we obtain that $d_{g_k,D}$ are locally uniformly H\"older continuous on $D\times D$. Thus, after passing to a subsequence, $d_{g_k,D}\to d$ in $C^0_{\mathrm{loc}}(D\times D)$.
Passing to a further subsequence, we may assume that
\[
|\mathbb Q_{g_k}|\rightharpoonup\nu
\quad\text{as Radon measures on }D.
\]
Since $\mathbb Q_{g_k}\rightharpoonup\mathbb Q_g$, we have
$|\mathbb Q_g|\le\nu$.

First, $d$ is a distance function. In fact, symmetry and the triangle inequality are preserved under uniform limits.  
To verify positivity, take $x_0 \neq 0$ and set $y_0 = 0$.  
For any curve $\gamma$ from $0$ to $x_0$ in $D$, Lemma \ref{A3} and Lemma \ref{lem1.5} give
\[
|x_0|^{1 - \frac{4}{q}} \|\nabla u_k\|_{L^q(D_{2|x_0|})} \le C\bigl(|x_0|\|\nabla u\|_{L^1(D)} + C(q)c_0\bigr).
\]
Applying Corollary \ref{cor1.2} and $u_k \to u$ in $L_{\mathrm{loc}}^1(D)$,
\[
d_{g_k, D}(0, x_0) \ge e^{(u_k)_{0,|x_0|}}|x_0|e^{-C} > 0,
\]
so $d(0, x_0) > 0$. Thus, $d$ is indeed a distance.

Next, we prove $d = d_{g,D}$ on $D_{r_0/4} \times D_{r_0/4}$. 
Choose $1<p<4/3$ such that $\frac{4p}{4-3p}<\frac{32\pi^2}{c_0}$. By local elliptic estimates, Corollary \ref{A2}, and H\"older's inequality, $e^{u_k}$ is uniformly bounded in
$W^{3,p}_{\mathrm{loc}}(D)$. Therefore, using the compactness of the trace operator together with $u_k\to u$ in $L^1_{\mathrm{loc}}(D)$, we obtain
\[
d(0,x) = \lim_{k\to\infty} d_{g_k, D}(0,x) \le \inf_{\gamma} \lim_{k\to\infty} \int_{\gamma} e^{u_k}
= \inf_{\gamma} \int_{\gamma} e^u = d_{g, D}(0,x).
\]

Now we only need to prove $d(0,x) \ge d_{g, D}(0,x).$ We show that there exists an $a$-string $\alpha \in \Gamma_a(\overline{D_{r_0/2}}, d_{\mathrm{euc}})$ such that
\[
d(0,x) \le \mathcal{L}_d(\alpha) < d(0,x) + \epsilon.
\]
Fix $0<a<|x|$ and $\epsilon > 0$. By Corollary \ref{cor1.4}, choose curves $\gamma_k \subset \overline{D_{r_0/2}}$ such that
\[
d_{g_k, D}(0,x) \le \int_{\gamma_k} e^{u_k} \le d_{g_k, D}(0,x) + \epsilon.
\]
Since $|\gamma_k(1)-\gamma_k(0)|=|x|>a$, we can choose
an $a$-string $\alpha_k = (x_0^k, \dots, x_{m_k}^k) \subset \gamma_k$ with $\alpha_k^- = 0$, $\alpha_k^+ = x$, and
\[
\mathcal{L}_{d_{g_k, D}}(\alpha_k) \le \int_{\gamma_k} e^{u_k}\le d_{g_k, D}(0,x) + \epsilon.
\]
Since $d$ is a distance function and $d_{g_k} \to d$ uniformly, there exists $\delta > 0$ such that $d_{g_k}(y,z) \ge \delta$ for all $k$ large and all $y,z$ with $d_{\mathrm{euc}}(y,z) \ge a$. Thus
\[
m_k \delta \le \sum_{i=1}^{m_k} d_{g_k}(x_{i-1}^k, x_i^k) \le \ell_{g_k}(\gamma_k) \le C,
\]
so $m_k$ is bounded. Passing to a subsequence, $\alpha_k \to \alpha_\infty$ in $D_{r_0/2}$. Since $d_{g_k, D} \to d$ in $C_{\mathrm{loc}}^{0,\alpha}(D\times D)$, we obtain
\[
\mathcal{L}_d(\alpha_\infty) = \lim_{k\to\infty} \mathcal{L}_{d_{g_k, D}}(\alpha_k) \le d(0,x) + \epsilon.
\]

Now fix $\epsilon>0$, and let $\tau(\epsilon)$ and $r(\epsilon)$ be as in Corollary \ref{cor1.2}. Define
\[
\mathcal{S} = \left\{ y \in \overline{D_{r_0/2}} : \nu(\{y\}) > \frac{\tau(\epsilon)}{4} \right\},
\]
choose $\delta_0>0$ so that the balls $D_{\delta_0}(y)$, $y\in S$, are pairwise disjoint and contained
in $D$. Set $E_{\delta_0}=\bigcup_{y\in S}D_{\delta_0}(y)$,
choose $0<\delta<\delta_0$ so that for every $y\in\overline{D_{r_0/2}}\setminus E_{\delta_0}$
\[
\nu\bigl(\overline{D_{2\delta}(y)}\bigr)
<\frac{\tau(\epsilon)}2,
\quad
\overline{D_{2\delta}(y)}\subset D.
\]
By weak convergence and $|\mathbb Q_g|\le\nu$, for each such $y$,
\[
|\mathbb Q_{g_k}|(D_{2\delta}(y))<\tau(\epsilon),
\quad
|\mathbb Q_g|(D_{2\delta}(y))<\tau(\epsilon)
\]
for all sufficiently large $k$.

Let $a < \min\{r(\epsilon)\delta/2, r_0/4,|x|\}$. Choose an $a$-string $\alpha = (x_0, \dots, x_m) \in \Gamma_a(\overline{D_{r_0/2}}, d_{\mathrm{euc}})$ with $\alpha^- = 0$, $\alpha^+ = x$ and
\[
d(0,x) \le \mathcal{L}_d(\alpha) < d(0,x) + \epsilon.
\]

\emph{Case 1:} $E_{\delta_0} \cap \alpha = \emptyset$. 

Using Corollary \ref{cor1.2},
\[
d_{g, D}(0,x)\le \mathcal{L}_{d_{g, D}}(\alpha) \le \sum_{i=0}^{m-1} e^{\epsilon + u_{x_i, a_i}} a_i,
\]
\[
d(x_{i-1}, x_i)=\lim _{k\to \infty}d_{g_k}(x_{i-1}, x_i) \ge \lim _{k\to \infty}e^{(u_k)_{x_{i-1}, a_i} - \epsilon} a_i=e^{u_{x_{i-1}, a_i} - \epsilon}a_i,
\]
where $a_i = |x_i - x_{i-1}| $.
Then
\[
d_{g,D}(0,x) \le \sum_{i=1}^m d_{g,D}(x_{i-1}, x_i) \le e^{2\epsilon} \sum_{i=1}^m d(x_{i-1}, x_i) = e^{2\epsilon} \mathcal{L}_d(\alpha)\le e^{2\epsilon} (d(0,x) + \epsilon).
\]
Letting $\epsilon \to 0$, we have $d_{g,D}(0,x) \le d(0,x)$.

\emph{Case 2:} $E_{\delta_0}\cap\alpha\ne\emptyset$.

Choose $a$ sufficiently small that distinct bad balls are
separated by more than $2a$. For each bad ball, replace the portion of the current chain between its first and last vertices by a single edge; by the triangle inequality, this does not increase the $d$-length.

Delete all vertices of the resulting chain that lie in
$E_{\delta_0}$. The remaining points form several maximal
consecutive subsequences $\alpha_1,\ldots,\alpha_{m_0}$,
each contained in $E_{\delta_0}^c$.
Since each bad ball is encountered at most once,
$m_0\le |\mathcal{S}|+1$.

For each $\alpha_i$, applying the comparison from Case 1, we have
\[
d_{g,D}(\alpha_i^-,\alpha_i^+) \le e^{2\epsilon}L_d(\alpha_i).
\]
The connecting pieces, including the initial and final ones
when needed, have endpoints at Euclidean distance at most
$2\delta_0+4a$.
By the local H\"older continuity of $d_{g,D}$, each connection
has $d_{g,D}$-distance at most $C(2\delta_0+4a)^\sigma$,
where $C$ and $\sigma>0$ are independent of
$\epsilon$, $\delta_0$ and $a$.
Therefore,
\[
d_{g,D}(0,x)
\le e^{2\epsilon}\sum_{i=1}^{m_0}L_d(\alpha_i)
+C(m_0+1)(2\delta_0+4a)^\sigma.
\]
Since $\sum_i L_d(\alpha_i)\le L_d(\alpha)\le d(0,x)+\epsilon$
and $m_0\le |\mathcal{S}|+1$, after adjusting $C$ we obtain
\[
d_{g,D}(0,x)
\le e^{2\epsilon}\bigl(d(0,x)+\epsilon\bigr)
+C(|\mathcal{S}|+1)(2\delta_0+4a)^\sigma.
\]
Letting $\delta_0\to 0$, with $\delta$ and $a$ chosen as above, and then letting $\epsilon\to 0$, we obtain
$d_{g,D}(0,x)\le d(0,x)$ in both cases.
\end{proof}

The following corollaries are consequences of
Proposition \ref{pro1.3}.
We omit the proof of Corollary \ref{cor1.3},
which follows the argument in \cite[Corollary 4.4]{Chen-Li}.
The proof of Corollary \ref{cor1.5} is given in
Appendix \ref{Distance estimates}.

\begin{cor}\label{cor1.3}
Let $g_k = e^{2u_k}g_0 \in \mathcal{M}(M, g_0)$. Assume $u_k \to u$ in $L^1_{\mathrm{loc}}(M)$ 
and $|\mathbb{Q}_{g_k}|$ converges weakly to a measure $\nu$. Then:
\begin{enumerate}
\item Let $K \subset M$ be a compact set and suppose $\nu(\{x\}) < c_0$ for all $x \in K$. 
For any sequence of curves $\gamma_k \subset K$ with $\gamma_k(0) \to x_0$, $\gamma_k(1) \to y_0$ and 
$\ell_{g_k}(\gamma_k) \le C$, we have
\[
\liminf_{k \to \infty} \ell_{g_k}(\gamma_k) \ge d_{g,M}(x_0, y_0).
\]
\item Let $U, V$ be compact domains in $M$ with $U \subset V$. If $\nu(\{x\}) < c_0$ for 
all $x \in \overline{V \setminus U}$, then
\[
d_{g_k}(\partial U, \partial V) \to d_g(\partial U, \partial V).
\]
\end{enumerate}
\end{cor}

\begin{cor}\label{cor1.5}
Let $g = e^{2u}g_0 \in \mathcal{M}(M, g_0)$. Assume that $|\mathbb{Q}_g|(M) < +\infty$ and that $d_{g,M}(x,y) < +\infty$ for all $x, y \in M$. Then $d_{g,M}$ is continuous on $M \times M$. Moreover, if $S \subset M$ is a finite set, then
\[
d_{g,M \setminus S} = d_{g,M}|_{M \setminus S}.
\]
\end{cor}

\subsection{A three-circle lemma on cylinders}

To analyze the behavior of metrics near points of curvature concentration, we work in cylindrical coordinates.
The following lemma provides exponential decay estimates for distances along long cylindrical neck regions and serves as a four-dimensional version of the three-circle lemma in \cite{Chen-Li}.

Given $L>0$, set
\[
Q=S^3\times [-L,3L+1],
\]
\[
S_i=S^3\times \{iL\},
\]
\[
Q_i=S^3\times [(i-1)L,iL].
\]

\begin{lem}\label{lem1.3}
Let \(L\), \(\Lambda\) and \(\kappa\) be positive constants. Let $g=e^{2u}g_{\mathrm{cyl}}$, where $g_{\mathrm{cyl}}=dt^2+g_{S^3}$. Suppose that for a.e. \(t \in [-L, 3L]\), \(L > 1\),
\[
\int_{S^3} \partial_t(\Delta_{\mathrm{cyl}} u) \, d\theta
- 4\int_{S^3} \partial_t u \, d\theta>8\pi^2 \kappa > 0,
\quad 
\|\nabla u\|_{L^1(S^3 \times [t, t+1])}+\|\nabla^2 u\|_{L^1(S^3 \times [t, t+1])}< \Lambda .
\]
Assume \(L=L(\kappa, \Lambda)\) to be sufficiently large. Then there exists \(\tau_0 = \tau_0(\kappa, \Lambda)<c_0\) such that if
\[
\int_{Q} |Q_g| \, dV_g < \tau_0,
\]
then
\begin{equation}\label{eq1.1}
    d_{g,Q}(S_2, S_1) < e^{-\frac{\kappa}{2} L} d_{g,Q}(S_1, S_0),
\end{equation}
\begin{equation}\label{eq1.2}
    \frac{\operatorname{diam}(Q_1, g)}{d_g(S_0, S_1)} < e^{(8C'+2)\Lambda}+1,
\end{equation}
where \(C'\) is the product of the interior \(C^0\) estimate constant and the Poincaré constant.

\end{lem}
\begin{proof}
Assume (\ref{eq1.1}) is not true. Then we can find a sequence of metrics \(g_k = e^{2u_k} g_{\mathrm{cyl}}\) with
\[
\int_Q |Q_{g_k}| dV_{g_k} \to 0
\]
and
\[
d_{g_k,Q}(S_2, S_1) \geq e^{-\frac{\kappa}{2} L} d_{g_k,Q}(S_1, S_0).
\]
By the Poincar\'e inequality and compact Sobolev embedding, we may choose constants $c_k$ such that, after passing to a subsequence,
\[
u_k-c_k\to v\quad\text{in }L^1_{\mathrm{loc}}(Q).
\]
Passing to the limit in the curvature equation gives
$P_{\mathrm{cyl}}v=0$. Let $g_\infty=e^{2v}g_{\mathrm{cyl}}$.
By Corollary \ref{cor1.3} and Corollary \ref{A2}, we obtain
\[
e^{-c_k}d_{g_k,Q}(S_i,S_{i-1}) \to d_{g_\infty,Q_i}(S_i,S_{i-1}), \quad i=1,2.
\]
Consequently,
\[
\frac{d_{g_\infty,Q_2}(S_2,S_{1})}{d_{g_\infty,Q_1}(S_1,S_0)}\ge e^{-\frac{\kappa}{2}L}.
\]

Write
\[
v=\phi_0+ v',\quad
\phi_0(t)=\frac1{2\pi^2}\int_{S^3}v(t,\theta)\,d\theta.
\]
$P_{\mathrm{cyl}}v=0$ gives 
\[
\phi_0^{(4)}-4\phi_0''=0,\quad
\phi_0(t)=ae^{2t}+be^{-2t}+ct+d.
\]
From the bound $L^1$ on the second derivative of $\phi_0$, we deduce
\[
|a|e^{6L}+|b|e^{2L}\le C_0\Lambda.
\]
Hence,
\[
|\phi_0(t)-(ct+d)|\le \varepsilon_L:=C_0\Lambda e^{-2L}, \quad 0\le t\le2L.
\]
Since
\[
\int_{S^3} \partial_t v \, d\theta = 2\pi^2 \phi_0'(t),\quad
\int_{S^3} \partial_t(\Delta_{\mathrm{cyl}} v) \, d\theta = 2\pi^2 \phi_0'''(t),
\]
and the hypothesis gives
\[
\int_{S^3} \partial_t(\Delta_{\mathrm{cyl}} u_k) \, d\theta
- 4\int_{S^3} \partial_t u_k \, d\theta>8\pi^2 \kappa.
\]
Passing to the limit in the sense of distributions, we obtain
\[
2\pi^2 \phi_0'''(t) - 8\pi^2 \phi_0'(t) =-8\pi^2c\ge8\pi^2\kappa.
\]
Setting $\alpha=-c$,
\[
\kappa\le\alpha\le\frac{\Lambda}{2\pi^2}+2\varepsilon_L.
\]

By interior $C^0$ estimates and Poincaré inequality, $v'$ satisfies
\[
\sup_{S^3\times [0,2L]} |v'| \le 4C'\Lambda.
\]
Write $g_\infty = e^{2v}(dt^2 + d\theta^2)$ and $g_\infty' = e^{2\phi_0(t)}(dt^2 + d\theta^2)$. Then $g_\infty = e^{2v'} g_\infty'$ and
\[
e^{-8C'\Lambda} g_\infty' \leq g_\infty \leq e^{8C'\Lambda} g_\infty'.
\]
Therefore,
\[
e^{-\kappa L/2}\le\frac{d_{g_\infty,Q_2}(S_2,S_1)}{d_{g_\infty,Q_1}(S_1,S_0)}\le e^{8C'\Lambda}
\frac{\int_L^{2L}e^{\phi_0(t)}\,dt}{\int_0^Le^{\phi_0(t)}\,dt}\le e^{8C'\Lambda+2\varepsilon_L-\alpha L}\le e^{-\frac{3\kappa}{4} L}
\]
for sufficiently large $L$, contradicting the assumption.

Suppose next that (\ref{eq1.2}) is false. Choose a sequence
satisfying the hypotheses with
\[
\int_Q|Q_{g_k}|\,dV_{g_k}\to0,\quad
\frac{\operatorname{diam}(Q_1,g_k)}
     {d_{g_k,Q}(S_0,S_1)}
\ge e^{(8C'+2)\Lambda}+1.
\]
As above, choose constants $c_k$ and pass to a subsequence
such that $u_k-c_k\to v$ in $L^1_{\mathrm{loc}}(Q)$,
where $P_{\mathrm{cyl}}v=0$. 

Choose points $x_k=(t_k,\omega_k)$ and
$y_k=(t_k',\omega_k')$ in $Q_1$ such that
\[
d_{g_k,Q_1}(x_k,y_k)
\ge\operatorname{diam}(Q_1,g_k)-\frac{e^{c_k}}{k}.
\]
Let $\gamma_k\subset S^3$ be a minimizing geodesic
connecting $\omega_k$ and $\omega_k'$.
Define $\Gamma_k=\partial(\gamma_k\times[0,L])$,
then $x_k,y_k\in\Gamma_k$. We have
\[
d_{g_k,Q_1}(x_k,y_k)\le\frac12\ell_{g_k}(\Gamma_k).
\]
If $\omega_k=\omega_k'$, the radial segment is counted twice.

Assume $\omega_k\to\omega_\infty$ and
$\omega_k'\to\omega_\infty'$.
By Corollary \ref{A2} and the trace embedding theorem,
using $\ell_{S^3}(\gamma_k)\le\pi$, we obtain
\[
\begin{aligned}
\limsup_k e^{-c_k}\operatorname{diam}(Q_1,g_k)
&\le\frac12\limsup_k e^{-c_k}\ell_{g_k}(\Gamma_k)\\
&\le e^{4C'\Lambda}
\left[
\frac{\pi}{2}\bigl(e^{\phi_0(0)}+e^{\phi_0(L)}\bigr)
+\int_0^Le^{\phi_0(t)}\,dt
\right]\\
&\le e^{4C'\Lambda+d+\varepsilon_L}
\left[
\frac{\pi}{2}(1+e^{-\alpha L})
+\frac{1-e^{-\alpha L}}{\alpha}
\right].
\end{aligned}
\]
Since, by Corollary \ref{cor1.3},
\[
e^{-c_k}d_{g_k,Q}(S_0,S_1)
\to d_{g_\infty,Q_1}(S_0,S_1)
\ge e^{-4C'\Lambda+d-\varepsilon_L}
\frac{1-e^{-\alpha L}}{\alpha},
\]
we have
\[
\limsup_k
\frac{\operatorname{diam}(Q_1,g_k)}
     {d_{g_k,Q}(S_0,S_1)}
\le e^{8C'\Lambda+2\varepsilon_L}
\left[
1+\frac{\pi\alpha}{2}
\frac{1+e^{-\alpha L}}{1-e^{-\alpha L}}
\right].
\]
We can choose $L=L(\kappa,\Lambda)$ sufficiently large so that
\[
\varepsilon_L\le\frac{\Lambda}{8\pi^2},
\quad e^{-\kappa L}\le\frac13.
\]
Since
$\kappa\le\alpha\le\Lambda/(2\pi^2)+2\varepsilon_L$,
it follows that
\[
\limsup_k
\frac{\operatorname{diam}(Q_1,g_k)}
     {d_{g_k,Q}(S_0,S_1)}
\le e^{8C'\Lambda+2\varepsilon_L}(1+\pi\alpha)
<e^{(8C'+2)\Lambda},
\]
which yields a contradiction.
\end{proof}

\subsection{Global Reshetnyak convergence}
The main difficulty in proving global convergence is to rule out the formation of nontrivial bubbles at points of curvature concentration. The three-circle lemma from the previous subsection controls distances along neck regions. We use it in the following proposition to show that bubbles are trivial when the positive limiting curvature component has atomic mass strictly below $8\pi^2$.

\begin{pro}\label{pro1.5}
Assume that $g_k = e^{2u_k}g_{\mathrm{euc}} \in \mathcal{M}(D)$, $D\subset \mathbb{R}^4$, $d_{g_k,D}$ is finite on $D$, and the $Q$-curvature measures satisfy
\[
(\mathbb Q_{g_k})^+\to \mu^1,\quad (\mathbb Q_{g_k})^-  \to \mu^2
\]
weakly as Radon measures. Suppose that
\begin{enumerate}
    \item $\mu^1(\{0\}) < 8\pi^2$, $\mu^2(\{0\}) < \beta$;
    \item $(\mu^1 + \mu^2)(D\setminus\{0\}) < \dfrac{\tau_0}{4}$;
    \item $d_{g_k}(x,\partial D_{1/2}(x)) \le l_0$ for every $x \in \overline{D}_{1/2}$;
    \item $\|\nabla u_k\|_{L^1(D)}+\|\nabla^2 u_k\|_{L^1(D)} < A$,
\end{enumerate}
where $\beta, l_0, A$ are positive constants and $\tau_0 = \min\{\tau_0(\kappa,\Lambda),8\pi^2-\mu^1(\{0\})\}$, $\tau_0(\kappa,\Lambda)$ is as in Lemma \ref{lem1.3}. Then there exists a subsequence $g_{k_i}$ such that
\[
\lim_{r\to 0}\; \lim_{i\to\infty}\; \operatorname{diam}\bigl(D_r,\, g_{k_i}\bigr) = 0.
\]
\end{pro}  

\begin{proof}
Denote $\mu = \mu^1 - \mu^2$ and $\nu = \mu^1 + \mu^2$. The proof proceeds in two main cases depending on whether the total curvature of $D_{1/2}$ is small or not.

\emph{Case 1: }
Assume $|\mathbb{Q}_{g_k}|(D_{1/2}) \le \tau_0$ for all sufficiently large $k$. Let $c_k$ be the average of $u_k$ on $D_{1/2}$. By the Poincar\'e and Sobolev inequalities, the sequence $\{u_k - c_k\}$ is bounded in $W^{1,q}(D_{1/2})$ for any $1 \le q < 4$. Hence, a subsequence converges weakly in $W^{1,q}$ to some limit $u$, and we set $g = e^{2u}g_{\mathrm{euc}}$.

From assumption (3) and Corollary \ref{cor1.3} we obtain
\[
e^{-c_k} l_0 \ge e^{-c_k} d_{g_k}(0, \partial D_{1/2})\ge e^{-c_k} d_{g_k}(\partial D_{1/8}, \partial D_{1/4}) \to d_g(\partial D_{1/8}, \partial D_{1/4}) > 0,
\]
so $c_k$ is bounded above. Using Proposition \ref{pro1.3}, $d_{e^{-2c_k}g_k}$ converges to $d_g$ on $D_{r_0/4}$. For $r < r_0/4$ we then have
\[
\sup_{x \in D_r} d_{g_k}(x, \partial D_r) = e^{c_k} \sup_{x \in D_r} d_{e^{-2c_k}g_k}(x, \partial D_r) \le C \sup_{x \in D_r} d_{e^{-2c_k}g_k}(x, \partial D_r) \to C \sup_{x \in D_r} d_g(x, \partial D_r),
\]
which tends to $0$ as $r \to 0$ by the continuity of $d_g$. Consequently,
\[
\lim_{r \to 0} \lim_{k \to \infty} \operatorname{diam}(D_r, g_k) = 0.
\]

\emph{Case 2:}
Now suppose $|\mathbb{Q}_{g_k}|(D_{1/2}) > \tau_0$ along a subsequence (still write $g_k$). Define
\[
m = \left\lceil \frac{4\nu(\{0\})}{\tau_0} \right\rceil,
\]
which is finite since $\nu(\{0\}) <8\pi^2+\beta$. We argue by induction on $m$. When $m \le 2$, we have $\nu(\{0\}) \le \tau_0/2$, together with assumption (2) we get $\nu(D_{1/2}) < \tau_0$. Then $|\mathbb{Q}_{g_k}|(D_{1/2}) < \tau_0$ for large $k$, reducing to Case 1.

Assume $m > 2$ and that the proposition holds for any $i<m$.
For each $k$, choose $r_k\geq 0$ as the smallest radius
for which there exists $x_k\in\overline{D}_{1/2}$ with
$|\mathbb{Q}_{g_k}|(\overline{D}_{r_k}(x_k))
\geq\tau_0/4$, where $\overline{D}_0(x_k)=\{x_k\}$. Since $\nu(\{0\}) > (m-1)\tau_0/4$, we have $r_k \to 0$. 

Define
\[
\lambda_k = \inf \left\{ r > 0 : |\mathbb{Q}_{g_k}|(D_r(x_k)) \ge (m-1)\frac{\tau_0}{4} \right\}.
\]
From $|\mathbb{Q}_{g_k}|(D_{2\epsilon}) \ge \nu(\{0\}) > (m-1)\tau_0/4$ we know $\lambda_k \to 0$ as $k\to\infty$. 
If $\lambda_k > 0$, we set $t_k = \lambda_k$. If $\lambda_k = 0$, then for every $\epsilon > 0$ we have $|\mathbb{Q}_{g_k}|(D_\epsilon(x_k)) \ge (m-1)\tau_0/4$. 
Since $d_{g_k,D}$ is finite on $D$, Corollary \ref{cor1.5} implies the continuity of $d_{g_k}$, we can choose $t_k$ such that
$t_k < \frac{1}{k^2}$ and $\operatorname{diam}(D_{k t_k}(x_k), g_k) < \frac{1}{k}$.
In both cases, we have $t_k \to 0$ and for all $\lambda > t_k$,
\[
|\mathbb{Q}_{g_k}|(D_\lambda(x_k)) \ge (m-1)\frac{\tau_0}{4}.
\]
Using (2) we have
\[
|\mathbb{Q}_{g_k}|(D\setminus D_{2t_k}(x_k)) < \frac{\tau_0}{2}
\]
when k is sufficiently large.

We divide $D_r(x_k)$ into the neck region $D_r(x_k) \setminus D_{t_k/r}(x_k)$ and the bubble region $D_{t_k/r}(x_k)$. 
Set $x = x_k + \rho e^{i\theta}$ with $\rho > 0$ and define $t = -\log \rho$. Then the annulus $\{ \rho : t_k/r \le \rho \le r \}$ corresponds to a cylinder
\[
Q_k :=  S^3 \times [-\log r, \log r - \log t_k].
\]
In these coordinates, the metric $g_k = e^{2u_k}g_{\mathrm{euc}}$ transforms to $\tilde g_k = e^{2\tilde u_k} ( dt^2+g_{S^3})$, where $\tilde u_k(\theta, t) = u_k(x_k + e^{-t}e^{i\theta}) - t$.

For fixed $r$, there is an integer $m_0\ge0$ so that $-\log r\in[m_0L,(m_0+1)L]$. Since $t_k\to0$ we can choose $m_k\to\infty$ so that $\log r-\log t_k\in[m_kL,(m_k+1)L]$.

Set $\kappa=\frac12\left(1-\frac{\mu^1(\{0\})}{8\pi^2}\right)>0$ and $\tau_0=\min\{\tau_0(\kappa,\Lambda),\,8\pi^2-\mu^1(\{0\})\}$. 
Fix $0<\delta_0<1$. For all sufficiently large $k$
and almost every $\delta\in(0,\delta_0)$, we have
\[
\int_{\partial D_\delta(x_k)}
\partial_r(\Delta u_k)\,d\sigma
=\mathbb Q_{g_k}(D_\delta(x_k))
\leq\mu^1(\{0\})+\frac{\tau_0}{4}
<8\pi^2(1-\kappa).
\]
Then
\[
\int_{S^3 \times \{t\}}\partial_t(\Delta_{\mathrm{cyl}}  \tilde u_k)\, d\theta-4\int_{S^3} \partial_t  \tilde u_k \, d\theta = -\int_{\partial D_{e^{-t}}(x_k)} \frac{\partial(\Delta  u_k)}{\partial r}\, d\sigma+8\pi^2 >8\pi^2\kappa.
\]

By Lemma \ref{lem1.5} with $q=1$, we have
\[
\|\nabla_{\mathrm{cyl}}\widetilde u_k\|_
{L^1(S^3\times[s,s+1])}+\|\nabla_{\mathrm{cyl}}^2\widetilde u_k\|_{L^1(S^3\times[s,s+1])}<\Lambda
\]
on every unit cylinder involved below, where $\Lambda$
is independent of $k$ and $s$.
Applying Lemma \ref{lem1.3}, we obtain
\[
\begin{aligned}
&\operatorname{diam}(D_r(x_k) \setminus D_{t_k/r}(x_k),g_k)=\operatorname{diam}(S^3\times[-\log r,\log r-\log t_k],\tilde g_k)\\
&\le C\sum_{i=m_0}^{m_k}d_{g_k}(S^3\times\{iL\},S^3\times\{(i+1)L\})\le C\sum_{i=m_0}^{m_k}e^{-(i-1)\frac{\kappa}{2}}d_{g_k}(S^3\times\{L\},S^3\times\{2L\})\\
&\le Ce^{-m_0L\frac{\kappa}{2}}d_{g_k}(S^3\times\{L\},S^3\times\{2L\})\le Ce^{-m_0L\frac{\kappa}{2}}d_{g_k}(x_k,\partial D_{1/2}(x_k))\le Ce^{-m_0L\frac{\kappa}{2}}l_0.
\end{aligned}
\]
Since $m_0 \to +\infty$ as $r\to0$, we have
\[
\lim_{r\to0}\lim_{k \to \infty} \operatorname{diam}(D_r(x_k) \setminus D_{t_k/r}(x_k),  g_k) = 0.
\]

We now consider the bubble region $D_{t_k/r}(x_k)$ and show
\[
\lim_{r\to0}\lim_{k \to \infty} \operatorname{diam}(D_{t_k/r}(x_k),  g_k) = 0.
\]  
If $\lambda_k=0$, we get
\[
\begin{aligned}
\lim_{r\to0}\lim_{k\to\infty}\operatorname{diam}(D_r,g_k)&\le\lim_{r\to0}\lim_{k\to\infty}\bigl(\operatorname{diam}(D_r\setminus D_{t_k/r}(x_k),g_k)+\operatorname{diam}(D_{t_k/r}(x_k),g_k)\bigr)\\
&\le\lim_{r\to0}\lim_{k\to\infty}\bigl(\operatorname{diam}(D_r\setminus D_{t_k/r}(x_k),g_k)+\operatorname{diam}(D_{kt_k}(x_k),g_k)\bigr)\\
&\le\lim_{r\to0}\lim_{k\to\infty}\bigl(\operatorname{diam}(D_r\setminus D_{t_k/r}(x_k),g_k)+\frac{1}{k}\bigr)=0.
\end{aligned}
\]
Now, we assume $\lambda_k>0$. Then $t_k=\lambda_k$. Define
\[
u'_k(y) = u_k(x_k + t_k y)+ \log t_k, \quad g'_k = e^{2u'_k}g_{\mathrm{euc}}.
\]
For any $y, y' \in \mathbb{R}^4$,
\begin{equation}\label{eq1.8}
    d_{g'_k}(y, y') =  d_{g_k}(x_k + t_k y, x_k + t_k y').
\end{equation}
Hence
\[
\operatorname{diam}(D_{t_k/r}(x_k), g_k) = \operatorname{diam}(D_{1/r}, g'_k). 
\]
We claim that
\[
\lim_{r \to 0} \lim_{k \to \infty} \operatorname{diam}(D_{1/r}, g'_k) = 0.
\]

Let $\mu'^1, \mu'^2$ be the weak limits of $\mathbb{Q}_{g'_k}^+$ and $\mathbb{Q}_{g'_k}^-$ respectively, and set $\nu' = \mu'^1 + \mu'^2$.  
Define
\[
\mathcal{S} = \left\{ x \in \mathbb{R}^4 : \nu'(\{x\}) > \frac{\tau_0}{4} \right\}.
\]
It suffices to verify that

\begin{equation}\label{eq1.3}
    \lim_{r\to0}\lim_{k\to\infty}\operatorname{diam}(D_{1/r}\setminus\cup_{x\in\mathcal{S}}D_r(x),g'_k)=0
\end{equation}
and for any $x\in\mathcal{S}$
\begin{equation}\label{eq1.4}
    \lim_{r\to0}\lim_{k\to+\infty}\operatorname{diam}(D_r(x),g'_k)=0.
\end{equation}

We first prove (\ref{eq1.3}). Let \(c'_k\) be the mean value of \(u'_k\) in \(D\) and set
\[
\hat{g}_k = e^{2(u'_k - c'_k)}g_{\mathrm{euc}}.
\]
We claim \(c'_k \to -\infty\). By Lemma \ref{lem1.5} with $q=1$, for every fixed $R>0$ and all sufficiently large $k$, we have
\begin{equation}\label{eq1.5}
\begin{aligned}
\|\nabla u_k'\|_{L^1(D_R)}
&=t_k^{-3} \|\nabla u_k\|_{L^1(D_{t_kR}(x_k))}\le C_R,\\
\|\nabla^2u_k'\|_{L^1(D_R)}
&=t_k^{-2}\|\nabla^2u_k\|_{L^1(D_{t_kR}(x_k))} \le C_R.
\end{aligned}
\end{equation}
Taking a subsequence, we may assume \(u'_k - c'_k \to u'\) in \(L_{\mathrm{loc}}^1 (\mathbb{R}^4)\) . Set \(g' = e^{2u'} g_{\mathrm{euc}}\). For any fixed $R>0$ and $\delta>0$, we have $x_k+t_kD_R\subset D_{\delta/2}$ for all sufficiently large $k$. Then
\[
\mathbb{Q}_{\hat{g}_k}^{+}(D_R) = \mathbb{Q}_{g'_k}^{+}(D_R) = \mathbb{Q}_{g_k}^{+}(x_k + t_kD_R)\leq \mathbb{Q}_{g_k}^{+}(\overline{D_{\frac{\delta}{2}}})
\]
when \(k\) is sufficiently large. Then
\[
\limsup_{k\to\infty}\mathbb Q_{\hat g_k}^{+}(D_R)
\leq\mu^1(\overline{D_{\delta/2}})
\leq\mu^1(D_\delta).
\]
Letting \(\delta \to 0\), we have
\begin{equation}\label{eq1.6}
\mu^{\prime1}(D_R)
\le \limsup_{k\to\infty}\mathbb Q_{\hat g_k}^{+}(D_R)
\le \mu^1(\{0\})<8\pi^2.
\end{equation}
Thus, for almost every $R>0$,
\[
\int_{\partial D_R}
\frac{\partial(\Delta u')}{\partial r}\,d\sigma
=\mathbb Q_{g'}(D_R)
\le \mu^{\prime1}(D_R)<8\pi^2.
\]
Using Lemma \ref{lem1.3} and Corollary \ref{cor1.3}, we have
\[
\lim_{m\to +\infty}\lim_{k\to +\infty}d_{\hat{g}_k}(\partial D_{e^{m L}},\partial D_{e^{(m - 1)L}}) = \lim_{m\to +\infty}d_{g'}(\partial D_{e^{m L}},\partial D_{e^{(m - 1)L}}) = +\infty .
\]
Observe that
\[
e^{c'_k} d_{\hat{g}_k}(\partial D_{e^{m L}},\partial D_{e^{(m - 1)L}}) = d_{g_k}(\partial D_{e^{m L}t_k}(x_k),\partial D_{e^{(m - 1)L}t_k}(x_k))
\]
is uniformly bounded by assumption (3), we conclude that \(c'_k \to -\infty\), proving the claim.

If $\mathcal{S}=\emptyset$, then $\nu'(\{x\})\le\tau_0/4<c_0$ for every $x\in\mathbb R^4$. By Proposition \ref{pro1.3} and a finite covering argument,
\[
\operatorname{diam}(D_{1/r},\hat g_k)\le C(r).
\]
Since $c'_k\to-\infty$, for every fixed $r>0$,
\[
\operatorname{diam}(D_{1/r},g'_k)
\le C(r)e^{c'_k}\to0.
\]

If \(\mathcal{S} \neq \emptyset\), we may assume that \(d_{\hat{g}_k,(D - x_k)/t_k}\) converges in
\(C^{0}((D_{1/r}\backslash \cup_{x\in S}D_{r}(x))\times (D_{1/r}\backslash \cup_{x\in S}D_{r}({x})))\). Since \(d_{g'_k,(D - x_k)/t_k} = e^{c'_k}d_{\hat{g}_k,(D - x_k)/t_k}\) and \(c'_k\to -\infty\), this convergence forces \(d_{g'_k,(D - x_k)/t_k}\to 0\) uniformly in the same domain. Consequently, for any fixed \(r\),
\[
\lim_{k\to \infty}\operatorname{diam}\left(D_{\frac{1}{r}}\backslash \cup_{x\in S}D_{r}(x),g'_k\right) = 0.
\]
Thus (\ref{eq1.3}) is established.

Next, we show (\ref{eq1.4}) under the assumption \(\mathcal{S} \neq \emptyset\) .The argument proceeds by induction. It suffices to verify that \(g'_k\) satisfies conditions (1)-(4) and that
\begin{equation}\label{eq1.7}
    \left\lceil\frac{4\nu'(\{x\})}{\tau_{0}}\right\rceil\leq m - 1,\quad \forall x\in \mathcal{S}.
\end{equation}
According to Theorem 1.40 in \cite{Evans-Gariepy},
(\ref{eq1.6}) gives that for any \(x\in \mathcal{S}\),
\[
\mu^{\prime1}(\{x\})\le\mu^{\prime1}(\mathbb R^4)
\le\mu^1(\{0\})<8\pi^2,\quad \nu'(\mathbb R^4)\le\nu(\{0\})\le\frac{m\tau_0}{4}.
\]
It follows (1). (3) and (4) follow from (\ref{eq1.8}) and (\ref{eq1.5}), respectively.

We claim \(\frac{r_k}{t_k}\to 0\).
Take \(x_0\in \mathcal{S}\). For any \(\delta > 0\) we have \(\nu'(\overline{D_{\delta}(x_0)}) > \frac{\tau_0}{4}\), and therefore \(|\mathbb{Q}_{\hat{g}_k}|(\overline{D_{\delta}(x_0)}) > \frac{\tau_0}{4}\) for large \(k\). Hence
\[
|\mathbb{Q}_{g_k}|(D_{2t_k\delta}(t_k x_0 + x_k))\geq |\mathbb{Q}_{g_k}|(\overline{D_{t_k\delta}(t_k x_0 + x_k)}) = |\mathbb{Q}_{\hat{g}_k}|(\overline{D_{\delta}(x_0)}) > \frac{\tau_0}{4},
\]
which implies \(\frac{r_k}{t_k}\leq 2\delta\). Letting \(\delta \to 0\) prove the claim.
For any \(\delta > 0\) and sufficiently large \(k\) we have \(\delta t_k > r_k\). Then
\[
|\mathbb{Q}_{g'_k}|(\overline{D_\delta})\geq |\mathbb{Q}_{g'_k}|(D_\delta) = |\mathbb{Q}_{g_k}|(D_{\delta t_k}(x_k))\geq \frac{\tau_0}{4}.
\]
Applying Theorem 1.40 in \cite{Evans-Gariepy} again gives
\[
\nu'(\overline{D_{\delta}})\geq \frac{\tau_{0}}{4}.
\]
Letting \(\delta \to 0\) yields \(\nu'(\{0\})\geq \frac{\tau_{0}}{4}\). 
Note that
\[
\nu'(D)\leq \lim_{k\to +\infty}|\mathbb{Q}_{g_k}|(D_{t_k}(x_k))\le \frac{m - 1}{4}\tau_{0},
\]
and from \(\nu'(U)\leq \nu (\{0\})\) for every bounded open set \(U\), we have
\[
\nu'(\mathbb{R}^4) = \lim_{i\to +\infty}\nu'(D_{i})\leq \nu (\{0\})\leq \frac{m\tau_{0}}{4},
\]
therefore,
\[
\nu'(\mathbb{R}^4\setminus \{0\}) = \nu'(\mathbb{R}^4) - \nu'(\{0\})\leq \frac{m - 1}{4}\tau_{0}. 
\]

If \(x = 0\), then it directly gives
\[
\nu'(\{0\})\leq \nu'(D)\leq \frac{m - 1}{4}\tau_{0}.
\]
If \(x\in \mathcal{S}\setminus \{0\}\), then we obtain
\[
\nu'(\{x\})\leq \nu'(\mathbb{R}^4\setminus \{0\})\leq (m - 1)\frac{\tau_{0}}{4}.
\]
Thus, (\ref{eq1.7}) holds and (2) follows directly. Applying the induction hypothesis to \(g_{k}^{\prime}\) and passing to a subsequence, we obtain (\ref{eq1.4}). Finally,
\[
\begin{aligned}
    \lim_{k\to \infty}\mathrm{diam}(D_{\frac{1}{r}}(x_k),g_k^{\prime})&\leq \lim_{s\to 0}\lim_{k\to \infty}\mathrm{diam}(D_{\frac{1}{r}}\backslash \cup_{x\in \mathcal{S}}D_s(x),g_k^{\prime})\\
    &+\sum_{x\in \mathcal{S}}\lim_{s\to 0}\lim_{k\to \infty}\mathrm{diam}(D_s(x),g_k^{\prime}) = 0.
\end{aligned}
\]
Therefore, the conclusion holds for \(m\), which completes the induction.
\end{proof}

The local convergence theorem together with the bubble triviality proposition yields the Reshetnyak convergence theorem on Euclidean domains.

\begin{thm}\label{thm1}
Let $\Omega\subset\mathbb R^4$ be a bounded domain with
piecewise smooth boundary, and let $\mu_n^1,\mu_n^2$
be nonnegative Radon measures supported in a fixed compact set $K\subset\Omega$, weakly converging on $\mathbb R^4$ to $\mu^1$ and $\mu^2$, respectively, $\mu_n = \mu_n^1 - \mu_n^2,\ \mu = \mu^1 - \mu^2$. Define
$$u_n(x) = -\frac{1}{8\pi^2} \int_{\mathbb{R}^4} \log|x-y| \, d\mu_n(y), \quad 
   u(x) = -\frac{1}{8\pi^2} \int_{\mathbb{R}^4} \log|x-y| \, d\mu(y),$$
and $g_n = e^{2u_n} g_{\text{euc}}$, $g = e^{2u} g_{\text{euc}}$.
Suppose $\mu^1(\{x\}) < 8\pi^2$ for all $x \in \Omega$, then
$d_{g_n}$ converges uniformly to $d_g$ on any compact subset of $\Omega$.
\end{thm}
\begin{proof}
We choose \(\tau_0\) in Proposition \ref{pro1.5}.
Set
\[
\nu_n=\mu_n^1+\mu_n^2,\quad \nu=\mu^1+\mu^2.
\]
Then $\nu_n\rightharpoonup\nu$ as Radon measures on
$\mathbb R^4$. Define
\[
\mathcal{S} = \{ x \in \Omega : \nu(\{x\}) \ge \frac{\tau_0}{4} \},
\]
\(\mathcal{S}\) is a finite set, for simplicity, we assume \(\mathcal{S}  = \{p_0\}\).
According to Proposition \ref{A1} and Corollary \ref{A2}, for any \(r\), \(\|\nabla u_n\|_{L^1(D_r)}+\|\nabla^2 u_n\|_{L^1(D_r)}\) and \(d_{g_n}|_{D_r\times D_r}\) are bounded.
Using Proposition \ref{pro1.5}, for any \(\epsilon>0\), there exist $\delta,N_0$ such that $d_{g_n}(x,x')<\epsilon$ for any \(x, x' \in D_\delta(p_0)\) and \(n>N_0\).

For any \(p \in \Omega \setminus \mathcal{S}\), we may choose $r_p>0$ such that $\overline{D_{r_p}(p)}\subset\Omega$ and $\nu\bigl(\overline{D_{r_p}(p)}\bigr)<\tau_0$. By weak convergence,
\[
\limsup_{n\to\infty}\nu_n(D_{r_p}(p))\le\limsup_{n\to\infty}
\nu_n\bigl(\overline{D_{r_p}(p)}\bigr)
\le\nu\bigl(\overline{D_{r_p}(p)}\bigr)<\tau_0.
\]
Therefore, for sufficiently large $n$,
\[
|\mathbb Q_{g_n}|(D_{r_p}(p))=|\mu_n|(D_{r_p}(p))\le\nu_n(D_{r_p}(p))<\tau_0\le c_0.
\]
Applying Proposition \ref{pro1.3}, there exists \(0<r_0<r_p\) such that
\[
\sup_{x,y \in D_{r_0}(p)} \left|d_{g_n,D_{r_p}(p)}(x,y)
-d_{g,D_{r_p}(p)}(x,y)
\right|\to0.
\]

By the local estimates and the Arzela-Ascoli theorem, passing to a subsequence, there exists a continuous function $d$ such that
\[
d_n\to d
\quad\text{in }C^0_{\mathrm{loc}}
\bigl((\Omega\setminus\mathcal S)\times(\Omega\setminus\mathcal S)).
\]
By Proposition \ref{pro1.5},
\[
\lim_{r\to0}\limsup_{n\to\infty}
\operatorname{diam}_{d_n}(D_r(p_0))=0,
\]
then the triangle inequality gives a continuous extension of $d$ to $\Omega\times\Omega$.
So $d_n$ converges uniformly on $K\times K$ to $d$
for every compact set $K\subset\subset\Omega$.

We prove that $d=d_g$. First, let $x,y\in\Omega\setminus \mathcal{S}$. 

Given $\epsilon>0$, Corollary \ref{cor1.5} ensures a
piecewise smooth curve $\gamma\subset\Omega\setminus \mathcal{S}$ joining $x$ to $y$ such that
\[
\ell_g(\gamma)\le d_{g}(x,y)+\varepsilon.
\]
By the local trace convergence used in Proposition \ref{pro1.3},
\[
d(x,y)=\lim_{n\to\infty}d_n(x,y)
\le\lim_{n\to\infty}\ell_{g_n}(\gamma)
=\ell_g(\gamma)
\le d_{g}(x,y)+\epsilon.
\]
Letting $\epsilon\to0$ gives $d(x,y)\le d_g(x,y)$.

On the other hand, for each $k$, we can choose a piecewise smooth curve $\gamma_k\subset\Omega$ joining $x$ to $y$ such that
\[
d_{g_k,\Omega}(x,y)\le \ell_{g_k}(\gamma_k)\le d_{g_k,\Omega}(x,y)+\frac1k.
\]
Since $d_k(x,y)\to d(x,y)$, we have
\[
\ell_{g_k}(\gamma_k)\to d(x,y).
\]

Since $u_k\to u$ uniformly near $\partial\Omega$,
it suffices to apply Corollary \ref{cor1.3}(1) to the portions
of $\gamma_k$ away from $\partial\Omega$.
Suppose that there exists a sufficiently small $\delta>0$,
with $\overline{D_\delta(p_0)}\subset\subset\Omega$ and
$x,y\notin\overline{D_\delta(p_0)}$, such that
$\gamma_k\subset\Omega\setminus D_\delta(p_0)$
for infinitely many $k$.
Passing to this subsequence, we obtain
\[
d(x,y)=\lim_{k\to\infty}\ell_{g_k}(\gamma_k)
\ge d_g(x,y).
\]

Otherwise, for every sufficiently small $\delta>0$,
$\gamma_k\cap D_\delta(p_0)\neq\emptyset$ for all sufficiently large $k$.
Fix such a $\delta$, and let $t_1^k,t_2^k$ be the first
and last times such that $\gamma_k(t)\in\partial D_\delta(p_0)$.
Then
\[
\ell_{g_k}(\gamma_k)\ge\ell_{g_k}(\gamma_k|_{[0,t_1^k]})+\ell_{g_k}(\gamma_k|_{[t_2^k,1]}).
\]
By compactness of $\partial D_\delta(p_0)$,
after passing to a subsequence we may assume that
\[
\gamma_k(t_1^k)\to x_1,\quad
\gamma_k(t_2^k)\to y_1,
\quad x_1,y_1\in\partial D_\delta(p_0).
\]
Applying Corollary \ref{cor1.3} to the initial and final
portions of $\gamma_k$, whose lengths are uniformly bounded,
we obtain
\[
d(x,y)
=\lim_{k\to\infty}\ell_{g_k}(\gamma_k)
\ge d_g(x,x_1)+d_g(y_1,y)
\ge d_g(x,y)
-\operatorname{diam}_{d_g}
  \bigl(\overline{D_\delta(p_0)}\bigr).
\]
Letting $\delta\to0$ and using Corollary \ref{cor1.5},
we conclude that
\[
d(x,y)\ge d_g(x,y).
\]
Thus $d=d_g$ on $(\Omega\setminus \mathcal{S}) \times (\Omega\setminus \mathcal{S})$.

When $x=p_0$ and $y\neq p_0$ (the case $y=p_0$ and $x\neq p_0$ is symmetric), choose a sequence $x_m\in\Omega\setminus\{p_0\}$ with $x_m\to p_0$.
By the continuity of $d$ and $d_g$, we have
\[
d(p_0,y)
=\lim_{m\to\infty}d(x_m,y)
=\lim_{m\to\infty}d_g(x_m,y)
=d_g(p_0,y).
\]
If $x=y=p_0$, both distances are zero.
Thus $d= d_g$ on $\Omega\times\Omega$.

\end{proof}

We are now in a position to establish the main theorem of this section.

\begin{proof}[Proof of Theorem \ref{thm:main}]

Let $c_k$ be the mean value of $u_k$ over $M$ in $g_0$. By Lemma \ref{lem1.7}, $u_k - c_k$ is bounded in $W^{2,q}$ for $1\le q<2$. Then a subsequence of $u_k - c_k$, which we still denote by $u_k - c_k$, weakly converges in $W^{2,q}$ to a function $u'$. Passing to the limit
\[
P_{g_0}u_k+Q_{g_0}=\mu_k
\]
against test functions, we obtain
\[
P_{g_0}u'+Q_{g_0}=\mu
\]
in the sense of distributions.

Let $g' = e^{2u'}g_0$. Set $\mu=\mu^1-\mu^2$ and $\nu=\mu^1+\mu^2$, and define
\[
\mathcal{S}=\left\{x\in M:\nu(\{x\})>\frac{\tau_0}{2}\right\}.
\]
By the localization argument in Appendix \ref{localization}, Proposition \ref{pro1.3} and Proposition \ref{pro1.5}
apply to the present background metric.

Fix a ball $U=B_r(p_0,g_0)$ with $\nu(\overline U)<c_0$.
By the application of Proposition \ref{pro1.3} in Appendix \ref{localization}, we may choose $s<r$ and $b>0$ such that, for all sufficiently large $k$,
\[
\inf_{z\in\partial B_s(p_0)}
d_{e^{-2c_k}g_k,U}(p_0,z)\ge b.
\]
Take $p_2\in U\setminus\overline{B_s(p_0)}$.
Since every curve from $p_0$ to $p_2$ meets
$\partial B_s(p_0)$,
\[
e^{-c_k}\ge d_{e^{-2c_k}g_k,M}(p_0,p_2)\ge b.
\]
Thus $c_k$ is bounded above.

Now we claim that the sequence $c_k$ is also bounded below. Otherwise, after passing to a subsequence, we would have $c_k\to -\infty$. By Lemma \ref{lem1.4}, $\| d_{e^{-2c_k}g_k,M}\|_{W^{1,q}(\Omega\times\Omega)}<C(\Omega)$ for $\Omega\subset\subset M\backslash\mathcal{S}$ and some $q>4$, then $d_{e^{2u_k-2c_k}g_0,M}$ converges uniformly in any $\Omega\subset\subset M\backslash\mathcal{S}$, so $d_{g_k,M}=e^{c_k}d_{e^{2u_k-2c_k}g_0,M}\to 0$ uniformly in any $\Omega\subset\subset M\backslash\mathcal{S}$. 
By Proposition \ref{pro1.5}, applied as in
Appendix \ref{localization}, we know $d_{g_k,M}\to 0$ uniformly in $M$, but this is impossible for $\operatorname{diam}(M,g_k)=1$.
Now, $|c_k|$ is a bounded sequence, we may assume $u_k\to u$ weakly in $W^{2,q}$. Then $u$ satisfies
\[
P_{g_0}u+Q_{g_0}=\mu
\]
in the sense of distributions.

By Proposition \ref{pro1.5}, for any $p\in \mathcal{S}$
\[
\lim_{r\to 0}\lim_{k\to+\infty}\operatorname{diam}(B_r(p,g_0),d_{g_k,M})=0.
\]
Note that $\|d_{g_k,M}\|_{W^{1,q}(\Omega\times\Omega)}<C(\Omega)$ for $\Omega\subset\subset M\backslash\mathcal{S}$ and some $q>4$, then a subsequence of $d_{g_k,M}$ converges to a nonnegative function $d$ in $C_{\mathrm{loc}}^0\left ( (M\backslash\mathcal{S})\times (M\backslash\mathcal{S})\right ) $. The same argument as in the proof of Theorem \ref{thm1} shows that a subsequence of $d_{g_k,M}$ converges in $C^0(M\times M)$ to the continuous function $d_{g,M}$, and $g=e^{2u}g_0$. 

We next show that the limit is independent of the choice of subsequence. Let $u$ and $u'$ be two such limits, and set
\[
g=e^{2u}g_0,\quad g'=e^{2u'}g_0.
\]
Since both limits correspond to the same weak limit measure $\mu$, they satisfy
\[
P_{g_0}u+Q_{g_0}=\mu,
\quad
P_{g_0}u'+Q_{g_0}=\mu
\]
in the sense of distributions. Subtracting the two equations yields
\[
P_{g_0}(u-u')=0.
\]
By assumption $\ker P_{g_0}=\mathbb R$, it follows that
\[
u-u'=c
\]
for some constant $c\in\mathbb R$. Normalization $\operatorname{diam}(M,g_k)=1$ leads to $c=0$. Hence, every subsequence of $d_{g_k,M}$ admits the same uniform limit $d_{g,M}$, which means that $d_{g_k,M}\to d_{g,M}$ uniformly in $M\times M$.
\end{proof}

\section{Smooth Approximation of Metrics with Measure-Valued $Q$-Curvature}

The convergence results above provide a natural approximation theory for conformal metrics with measure-valued $Q$-curvature. In this section, we study the basic geometric properties of such metrics and establish smooth approximation results. We first characterize the behavior of the intrinsic distance near atoms of the $Q$-curvature measure.

\begin{theorem}\label{thm3}
Let $(M^4,g_0)$ be a Riemannian manifold and $g=e^{2u}g_0\in \mathcal{M}(M ,g_{0})$ with $|\mathbb Q_g|(M)<+\infty.$
Then
\begin{enumerate}
\item
$d_{g,M}$ is finite and defines a distance function on $M'=\{x\in M:\mathbb Q_g(\{x\})<8\pi^2\}$.
\item
If $\mathbb Q_g(\{x\})>8\pi^2,$
then for any $\delta>0$,
\[
\lim_{r\to0}d_g\!\left(\partial B_\delta(x,g_0),\partial B_r(x,g_0)\right)=+\infty.
\]
Consequently, if there exist a neighborhood $U_x$ of $x$ and a constant $C>0$ such that
\[
d_{g,M'}<C\quad\text{on}\quad
(U_x\setminus\{x\})\times(U_x\setminus\{x\}),
\]
then $\mathbb Q_g(\{x\})\le 8\pi^2.$
\end{enumerate}
\end{theorem}

\begin{proof}
By the local regularity estimate, $e^u\in W^{3,q}_{\mathrm{loc}}(M')$ for some $q>1$. The trace theorem therefore gives $e^u|_\gamma\in L^1(\gamma)$ for every smooth curve $\gamma\subset M'$, so that $\ell_g(\gamma)<\infty$. Therefore, $d_g(x,y)<\infty$ for all $x,y\in M'$, which establishes (1).

We first prove (2) for the Euclidean background metric. The reduction from a general smooth background is justified in Appendix \ref{localization}. Assume that $\mathbb{Q}_g(\{0\})>8\pi^2$. Let $\kappa = \frac{\mathbb{Q}_{g}(\{0\}) - 8\pi^2}{2} >0.$ As $|\mathbb{Q}_{g}|(D\backslash \{0\})< +\infty$, we can take a small $r_{0}$ so that $|\mathbb{Q}_{g}|(D_{r_{0}}\backslash \{0\})< \kappa$.
For almost every $\delta\in(0,r_0)$, we have
\[
\int_{\partial D_\delta}
\frac{\partial(\Delta u)}{\partial r}\,d\sigma
=\mathbb Q_g(D_\delta)
\ge \mathbb Q_g(\{0\})
-|\mathbb Q_g|(D_{r_0}\setminus\{0\})
>8\pi^2+\kappa.
\]
In conformal cylindrical coordinates \(S^3\times(-\infty,0)\), we write
\[
g = e^{2v}( dt^{2}+g_{S^3}),\quad v(\theta,t)=u(e^{t+i\theta})+t.
\]
Then
\[
\int_{S^3} \partial_t(\Delta_{\mathrm{cyl}} v) \, d\theta
- 4\int_{S^3} \partial_t v \, d\theta =\int_{\partial D_\delta} \frac{\partial(\Delta u)}{\partial r} \, d\sigma-8\pi^2>\kappa. 
\]
and
\[
d_{g}(\partial D_{r},\partial D_{r^{\prime}}) = d_{g}(S^{3}\times \{\log r\} ,S^{3}\times \{\log r^{\prime}\}).
\]
By Lemma \ref{lem1.5}, for any \(t<-L\),
\[
\|\nabla v\|_{L^1(S^3\times[t,t+L])}+\|\nabla^2 v\|_{L^1(S^3\times[t,t+L])}\le \Lambda',
\]
where \(\Lambda'\) depends only on \(\|\nabla u\|_{L^1(D)}\) and \(|\mathbb Q_g|(D)\).
Hence, applying Lemma \ref{lem1.3}, we obtain
\[
d_{g,Q}(S^{3}\times \{-kL\},S^{3}\times \{-(k-1)L\})
\le e^{-\frac{\kappa L}{16\pi^2}} d_{g,Q}(S^{3}\times \{-(k+1)L\},S^{3}\times \{-kL\}),\quad k\in \mathbb{N}
\]
and iterating,
\[
d_g(S^3\times\{-kL\}, S^3\times\{-L\})
\to +\infty \quad \text{as } k\to\infty.
\]
\end{proof}

We now prove smooth approximation on closed four-manifolds.

\begin{theorem}\label{thm1.2}
Let $(M^4,g_0)$ be a closed four-manifold with
$\ker P_{g_{0}}=\mathbb{R}$, and let $g=e^{2u}g_0$ be a conformal metric such that $\mathbb{Q}_g$ is a finite signed Radon measure on $M$. Assume that $d_{g}$ is finite on $M\times M$.
Then there exists a sequence of smooth conformal metrics $g_k=e^{2u_k}g_0$ such that
\begin{enumerate}
\item $u_{k}\to u$ in $W^{2,q}(M ,g_{0})$ for every $q\in [1,2)$,
\item
$\mathbb{Q}_{g_k} \rightharpoonup \mathbb{Q}_g$ as signed Radon measures,
\item $d_{g_k}\to d_g$ uniformly on $M\times M$.
\end{enumerate}
\end{theorem}
\begin{proof}

\emph{Case 1.}
Assume that \(\mathbb Q_g(\{x\})<8\pi^2\) for every \(x\in M\).

By Proposition \ref{pro1.2}, there exist smooth conformal metrics $g_k=e^{2u_k}g_0$ such that $u_k\to u$ in $W^{2,q}(M,g_0)$ for every $1\le q<2$, and $\mathbb Q_{g_k}\to\mathbb Q_g$ as signed Radon measures on $M$.
Moreover, $\mathbb Q_{g_k}=\nu_k^+-\nu_k^-$ for nonnegative
Radon measures $\nu_k^\pm$ satisfying
\[
\nu_k^\pm\rightharpoonup\nu^\pm,
\quad
\nu^+(\{x\})=\max\{\mathbb Q_g(\{x\}),0\}<8\pi^2
\quad\text{for every }x\in M.
\]

Since $M$ is closed, we can choose $\lambda_{k}\in \mathbb{R}$ so that
\[
\operatorname{diam}(M ,e^{2\lambda_{k}}g_{k}) = \operatorname{diam}(M ,g).
\]
Let $g_{k}':= e^{2\lambda_{k}}g_{k} = e^{2(u_{k} + \lambda_{k})}g_{0}$. By Theorem \ref{thm:main}, $u_{k} + \lambda_{k}$ converges weakly in $W^{2,q}(M ,g_{0})$. So we can assume that $\lambda_{k}$ converges to a constant $\lambda$ as $u_{k}\to u$, and $u_{k} + \lambda_{k}\to u + \lambda$ in $W^{2,q}(M ,g_{0})$.
Note that $d_{g_k',M}\to d_{e^{2\lambda}g,M}$ uniformly on $M\times M$, then
\[
\operatorname{diam}(M,e^{2\lambda}g)
=
\operatorname{diam}(M,g).
\]
Hence $\lambda=0.$ It follows that $d_{g_k,M}\to d_{g,M}$ is uniform in \(M\times M\).

\emph{Case 2.}
Assume that there exists at least one $p\in M$ such that $\mathbb Q_g(\{p\})\ge 8\pi^2.$

Since $d_{g,M}$ is finite, Theorem \ref{thm3} implies $\mathbb Q_g(\{p\})= 8\pi^2$. For simplicity, we assume that there is only one point $p_0$ such that $\mathbb Q_g(\{p_0\})= 8\pi^2$.
Choose a $g_0$-normal coordinate neighborhood of $p_0$. Let $\eta_\delta$ be a cut-off function that satisfies $0\le\eta_\delta\le1$, $\eta_\delta=0$ on $B_\delta$ and $\eta_\delta=1$ outside $B_{2\delta}$.

Define
\[
u_{\delta,k}=u+\frac{1-\eta_\delta}{k}\log|x|.
\]
The cutoff estimates give
\[
|\nabla(u_{\delta,k}-u)|\le \frac{C}{k}\left(\frac1{|x|}+\frac{|\log|x||}{\delta}\right)\chi_{B_{2\delta}(p_0)}
\]
and
\[
|\nabla^2(u_{\delta,k}-u)|\le \frac{C}{k}\left(\frac1{|x|^2}+\frac1{\delta|x|}+\frac{|\log|x||}{\delta^2}\right)\chi_{B_{2\delta}(p_0)}.
\]
Consequently, for every $1\le q<2$,
\[
\|u_{\delta,k}-u\|_{W^{2,q}(B_{2\delta})}\le\frac{C}{k}\delta^{4/q-2}(1+|\log\delta|).
\]

In normal coordinates, a direct calculation using the
cutoff estimates gives
\[
\left|
P_{g_0}\bigl((1-\eta_\delta)\log|x|\bigr)\right|(M)
\le C(1+|\log\delta|).
\]
Choose $\delta_k\to0$ with $|\log\delta_k|/k\to0$, and set
$u_k'=u_{\delta_k,k}$ and $g_k'=e^{2u_k'}g_0$.
Then $u_k'\to u$ in $W^{2,q}(M,g_0)$ for every $1\le q<2$, and
\[
|\mathbb Q_{g_k'}-\mathbb Q_g|(M)
\le \frac{C(1+|\log\delta_k|)}{k}\to0.
\]
Moreover, $g_k'=g$ outside $B_{2\delta_k}(p_0)$ and
\[
\mathbb Q_{g_k'}(\{p_0\})
=8\pi^2\left(1-\frac1k\right).
\]

Since $u_k'-u$ is smooth on $M\setminus\{p_0\}$, we have
\[
\mathbb Q_{g_k'}(\{x\})=\mathbb Q_g(\{x\})<8\pi^2,
\quad x\ne p_0.
\]
Thus all atoms of $\mathbb Q_{g_k'}$ are strictly
smaller than $8\pi^2$.

Since $u_k'\le u$, we have $d_{g_k',M}\le d_{g,M}$.
We show that
\begin{equation}\label{eq3.1}
d_{g_k',M}\ge d_{g,M}-\sup_{y,y'\in \overline{B_{2\delta_k}(p_0)}}d_{g,M}(y,y').
\end{equation}
Let $x,x'\in M$. If both $x$ and $x'$ lie in $\overline{B_{2\delta_k}(p_0)}$, then
\[
d_{g,M}(x,x')\le\sup_{y,y'\in\overline{B_{2\delta_k}(p_0)}}
d_{g,M}(y,y'),
\]
so (\ref{eq3.1}) follows from $d_{g_k',M}(x,x')\ge0$.
Otherwise, by symmetry, assume that
$x\notin\overline{B_{2\delta_k}(p_0)}$.
Given $\epsilon>0$, let $\gamma$ be a curve that joins $x$ and $x'$ such that $\ell_{g_k'}(\gamma)<d_{g_k',M}(x,x')+\epsilon .$
If $\gamma\subset M\setminus B_{2\delta_k}(p_0)$, then $\ell_{g_k'}(\gamma)=\ell_g(\gamma),$ and therefore $d_{g_k',M}(x,x')\ge d_{g,M}(x,x')$.

Assume now that $\gamma\cap B_{2\delta_k}(p_0)\neq\emptyset$. If $x'\in B_{2\delta_k}(p_0)$, let $t_1$ be the first time such that $\gamma(t_1)\in\partial B_{2\delta_k}(p_0)$, then
\[
d_{g_k',M}(x,x')+\epsilon\ge\ell_{g_k'}(\gamma|_{[0,t_1]})=\ell_g(\gamma|_{[0,t_1]})\ge d_{g,M}(x,\gamma(t_1)).
\]
It follows that
\[
d_{g_k',M}(x,x')+\epsilon\ge d_{g,M}(x,x')-\sup_{y,y'\in \overline{B_{2\delta_k}(p_0)}}d_{g,M}(y,y').
\]

If $x'\notin B_{2\delta_k}(p_0)$, let $t_1<t_2$ be, respectively, the first and last times such that $\gamma(t_i)\in\partial B_{2\delta_k}(p_0)$. Then
\begin{equation*}
\begin{split}
    d_{g_k',M}(x,x')+\epsilon &\ge\ell_{g_k'}(\gamma|_{[0,t_1]})+\ell_{g_k'}(\gamma|_{[t_2,1]})=\ell_g(\gamma|_{[0,t_1]})+\ell_g(\gamma|_{[t_2,1]})\\
    &\ge d_{g,M}(x,\gamma(t_1))+d_{g,M}(x',\gamma(t_2))\\
    &\ge d_{g,M}(x,x')-\sup_{y,y'\in\overline{B_{2\delta_k}(p_0)}}d_{g,M}(y,y').
\end{split}
\end{equation*}
Letting $\epsilon\to0$, we obtain (\ref{eq3.1}).

Since $d_{g,M}$ is continuous on $M\times M$,
\[
\lim_{k\to\infty}\sup_{y,y'\in\overline{B_{2\delta_k}(p_0)}}
d_{g,M}(y,y')=0.
\]
Hence $d_{g_k',M}\to d_{g,M}$ uniformly on $M\times M$.

Repeating the argument of Case 1 for $g_k'$, we obtain smooth conformal metrics $g_k=e^{2 u_k}g_0$ with $\| u_{k}^{\prime} - u_{k}\|_{W^{2,q}}< \frac{1}{k}$, $|\mathbb{Q}_{g_{k}}|(M)< C$ and $\| d_{g_{k},M} - d_{g_{k}',M}\|_{C^{0}}< \frac{1}{k}$. Since $u_k'\to u$ in $W^{2,q}(M,g_0)$ and $\mathbb Q_{g_k'}\rightharpoonup\mathbb Q_g$, it follows that $u_k\to u$ in $W^{2,q}(M,g_0)$, $\mathbb Q_{g_k}\rightharpoonup\mathbb Q_g$, and $\|d_{g_k,M}-d_{g,M}\|_{C^0}\to 0$.

\end{proof}

Next, we prove the corresponding local approximation
result for complete conformal metrics on noncompact
conformally flat manifolds.

\begin{theorem}\label{thm1.3}
Let $(M^4,g_0)$ be a noncompact conformally flat manifold and let $g=e^{2u}g_0$ be a complete conformal metric whose $Q$-curvature measure $\mathbb{Q}_{g}$ is a finite signed Radon measure on $M$.
Assume that $d_g(x,y)<\infty$ for all $x,y\in M$.
Then there exists a sequence of complete smooth conformal metrics $g_k=e^{2u_k}g_0$ such that
\begin{enumerate}
\item
$u_k\to u$ in $W^{2,q}_{\mathrm{loc}}(M)$ for every $q\in[1,2)$,
\item
$\mathbb{Q}_{g_k} \rightharpoonup \mathbb{Q}_g$ as signed Radon measures,
\item
$d_{g_k}\to d_g$ in $C^0_{\mathrm{loc}}(M\times M)$.
\end{enumerate}
\end{theorem}
\begin{proof}
By Proposition \ref{pro1.4}, choose smooth conformal
metrics $g_k=e^{2u_k}g_0$ such that $u_k\to u$ in $W^{2,q}_{\mathrm{loc}}(M)$ for every $1\le q<2$, and
\[
\mathbb Q_{g_k}\rightharpoonup\mathbb Q_g,
\quad
|\mathbb Q_{g_k}|\rightharpoonup|\mathbb Q_g|
\quad\text{as Radon measures on }M.
\]

Let $\Omega\subset M$ be a relatively compact domain containing the finite set
\[
E:=\{p\in M:|\mathbb Q_g|(\{p\})\ge c_0\}.
\]
Since $M$ is complete and $\Omega$ is relatively compact, we can choose a relatively compact smooth domain $U$ with
$\overline{\Omega}\subset U$ such that
\[
d_g(\partial\Omega,\partial U) > \operatorname{diam}(\Omega,d_g).
\]
By Lemma \ref{lem1.2}, $U$ is a quasi-geodesic convex neighborhood of $\Omega$ with respect to $g$.
In particular, for all $x,y\in\Omega$,
\begin{equation}\label{eq3.2}
d_{g,M}(x,y)=d_{g,U}(x,y).
\end{equation}

Since $u_k\to u$ in $W^{2,q}(U)$, we obtain
\[
\sup_k\left(\|\nabla u_k\|_{L^1(U)}+\|\nabla^2u_k\|_{L^1(U)}\right)<\infty.
\]

We choose $\tau_0$ as in Proposition \ref{pro1.5}, and define
\[
\mathcal S=\left\{x\in U:\,|\mathbb Q_g|(\{x\})>\frac{\tau_0}{2}\right\}.
\]
Since $|\mathbb Q_g|(U)<\infty$, the set $S$ is finite.
We distinguish two cases.

\emph{Case 1.} Assume that for every $p\in U$, $\mathbb Q_g(\{p\})<8\pi^2$.
By Lemma \ref{lem1.4}, we have $\| d_{g_k,U}\|_{W^{1,q}(U\times U)}<C$ for some $q>4$. Using Proposition \ref{pro1.5}, we obtain for each $x\in\mathcal S$,
\[
\lim_{r\to 0}\lim_{k\to\infty}\operatorname{diam}(B_r(x,g_0),d_{g_k,U})=0.
\]
Arguing as in the proof of Theorem \ref{thm1}, we obtain
\[
d_{g_k,U}\to d_{g,U}
\quad\text{uniformly on }\Omega\times\Omega.
\]
For the lower bound, since $\overline U\subset\subset M$,
we apply Corollary \ref{cor1.3}(1) in $M$ away from $S$
and use \eqref{eq3.2}.

\emph{Case 2.} Assume that there exists $p\in U$ such that $\mathbb Q_g(\{p\})\ge 8\pi^2$.

By the argument of Case 2 in the proof of Theorem \ref{thm1.2}, there exists a sequence of conformal metrics
$g_k'=e^{2u_k'}g_0$ such that $u_k'\to u$ in $W^{2,q}(U)$, $d_{g_k',U}\to d_{g,U}$ uniformly in $U\times U$ and
\[
\mathbb Q_{g_k'}(\{x\})<8\pi^2, \quad \forall x\in U.
\]

By Proposition \ref{pro1.4} and the argument of
Case 1 applied to each fixed $g_k'$, we may choose
smooth conformal metrics $g_k=e^{2u_k}g_0$ such that
\[
\|u_k-u_k'\|_{W^{2,q}(U)}<\frac1k,
\quad
\|d_{g_k,U}-d_{g_k',U}\|_
{C^0(\overline\Omega\times\overline\Omega)}
<\frac1k,
\]
and such that both measure convergences below hold.
Thus, in both cases,
\[
u_k\to u
\quad\text{in }W^{2,q}_{\mathrm{loc}}(M)
\quad\text{for every }1\le q<2,
\]
\[
\mathbb Q_{g_k}\rightharpoonup\mathbb Q_g,
\qquad
|\mathbb Q_{g_k}|\rightharpoonup|\mathbb Q_g|,
\]
and
\[
d_{g_k,U}\to d_{g,U}
\quad\text{uniformly on }
\overline\Omega\times\overline\Omega.
\]

Since $E\subset\Omega$, Corollary \ref{cor1.3}(2) gives
\[
d_{g_k}(\partial\Omega,\partial U)
\to d_g(\partial\Omega,\partial U)>\operatorname{diam}_{d_{g,U}}\Omega.
\]
On the other hand, by the uniform convergence on
$\Omega\times\Omega$, we have
\[
\operatorname{diam}_{d_{g_k,U}}\Omega\to\operatorname{diam}_{d_{g,U}}\Omega.
\]
Hence, for all sufficiently large $k$,
\[
d_{g_k}(\partial\Omega,\partial U)
>\operatorname{diam}_{d_{g_k,U}}\Omega\ge\operatorname{diam}_{d_{g_k,M}}\Omega.
\]
By Lemma \ref{lem1.2}, $U$ is also
a quasi-geodesic convex neighborhood of $\Omega$
with respect to $g_k$. Consequently,
\[
d_{g_k,M}=d_{g_k,U}
\quad\text{on }\Omega\times\Omega.
\]
Combining this with
$d_{g,M}=d_{g,U}$ on $\Omega\times\Omega$, we obtain
\[
d_{g_k,M}\to d_{g,M}
\quad\text{uniformly on }\Omega\times\Omega.
\]
Since such domains $\Omega$ can be chosen to
exhaust $M$, the convergence is locally uniform
on $M\times M$.

Finally, choose the approximating sequence diagonally
along a smooth exhaustion $\Omega_k\subset\subset\Omega_{k+1}$
of $M$, with corresponding domains
$\Omega_k\subset\subset U_k\subset\subset M$ as above, so that
\[
d_{g_k,M}=d_{g_k,U_k}
\quad\text{on }\Omega_k\times\Omega_k.
\]
Choose $f_k\in C^\infty(M)$ with $f_k\ge0$ and
$f_k=0$ on $U_k$ such that
$\widehat g_k=e^{2f_k}g_k$ is complete.
For $x,y\in\Omega_k$,
\[
d_{g_k,M}(x,y)
\le d_{\widehat g_k,M}(x,y)
\le d_{g_k,U_k}(x,y)
=d_{g_k,M}(x,y).
\]
Moreover, $\widehat u_k:=u_k+f_k$ agrees with $u_k$
on every fixed compact set for all sufficiently
large $k$. Hence all the preceding convergence
conclusions remain valid for $\widehat g_k$.
Thus we complete the proof.

\end{proof}

\section{Blow-Down Limits and Compactification}
In this section, we study the blow-down limits and
asymptotic volume ratios of complete conformal ends
under the uniform local rescaling bound.
We derive this bound from geometric assumptions
and prove a local extension result.
For a finite omitted set, we also obtain the rescaling
bound from an upper volume bound at one base point.
Combining these results with Proposition \ref{pro5}, we prove Theorem \ref{thm6.9}.

\subsection{Local estimates and extension}

\begin{lem}\label{lem2.1}
Let $f\in L^1(\R^4)$ with $f|_{D_1^c}=0$ and
$$
u(x)=-\frac{1}{8\pi^2}\int_{\R^4}f(y)\log|x-y|dy.
$$
Then for any $p\in (1,4)$, $q\in(1,2)$, $s\in (1,4/3)$ and $D_r(x_0)\subset D_1$, we have
$$
r^{1-4/p}\|\nabla u\|_{L^p(D_r(x_0))}\leq C\|f\|_{L^1},\s r^{2-4/q}\|\nabla^2 u\|_{L^q(D_r(x_0))}\leq C\|f\|_{L^1},
$$
$$
r^{3-4/s}\|\nabla^3u\|_{L^s(D_r(x_0))}\leq C\|f\|_{L^1}.
$$
\end{lem}

\begin{proof}
For $j=1,2,3$, we have
\[
|\nabla^j\log|x-y||\le C_j|x-y|^{-j}.
\]
Fix $1<t<4/j$. Since $jt<4$, for every $y\in\mathbb R^4$,
\[
\int_{D_r(x_0)}|x-y|^{-jt}\,dx
\le C_{j,t}r^{4-jt}.
\]
Indeed, if $|y-x_0|<2r$, then $D_r(x_0)\subset D_{3r}(y)$, and
the estimate follows by integration in polar coordinates. If
$|y-x_0|\ge2r$, then $|x-y|\ge r$ on $D_r(x_0)$, which gives
the same estimate.

The derivatives of $u$ are given in the sense of distributions by
\[
\nabla^ju(x)
=-\frac{1}{8\pi^2}
\int_{\mathbb R^4}\nabla_x^j\log|x-y|\,d\mu(y).
\]
By Minkowski's inequality,
\[
\|\nabla^ju\|_{L^t(D_r(x_0))}\le C_j\int_{\mathbb R^4}
\left(\int_{D_r(x_0)}|x-y|^{-jt}\,dx\right)^{1/t}
\,d|\mu|(y)\le C_{j,t}r^{4/t-j}|\mu|(\mathbb R^4).
\]
Taking $(j,t)=(1,p),(2,q),(3,s)$, we obtain the required estimates.
\end{proof}

\begin{lem}\label{lem2.2}
Let $g_k=e^{2u_k}g_{euc}$. If $\int_{D_1}|Q_k|dV_{g_k}\rightarrow 0$, and 
$\|\nabla u_k\|_{W^{2,p}(D_\frac{1}{2})}\rightarrow+\infty$, then there exists $x_k\rightarrow x_0\in \overline{D_\frac{2}{3}}$, $r_k\rightarrow 0$, and $c_k$ such that $u_k(x_k+r_kx)-c_k$ converges to a nontrivial linear function locally in $W^{3,p}(\R^4)$, $p\in(1,4/3)$.   
\end{lem}
\begin{proof}
Let $f_k = Q_k e^{4u_k}$, then $\|f_k\|_{L^1(D_1)} \to 0 $ and $u_k$ satisfy
$$\Delta^2 u_k = Q_k e^{4u_k}=f_k.$$
Define $$v_k=-\frac{1}{8\pi^2}\int_{\R^4}f_k(y)\log|x-y|dy,$$
according to Lemma \ref{lem2.1}, for $p\in (1,4/3)$, we have
$$\|\nabla v_k\|_{W^{2,p}(D_{1})} \leq C \|f_k\|_{L^1(D_1)} \to 0. 
$$
Let $w_k = u_k - v_k $, then
$$ \Delta^2 w_k = 0,\ \|\nabla w_k\|_{W^{2,p}(D_{1/2})} \to \infty.$$
By the interior estimates for biharmonic functions,
\[
 \|\nabla w_k\|_{W^{2,p}(D_{1/2})}
 \leq C\|\nabla w_k\|_{L^\infty(D_{5/8})}.
\]
Thus
\[
 \|\nabla w_k\|_{L^\infty(D_{5/8})}\to+\infty.
\]

Define
 $$\rho_k = \sup_{x \in D_{2/3}} \left(\frac{2}{3} - |x|\right) (|\nabla w_k(x)|+|\nabla^2 w_k(x)|^{\frac{1}{2}}). $$
There exists $x_k \in D_{2/3}$ such that $ \rho_k = \left(\frac{2}{3} - |x_k|\right)(|\nabla w_k(x_k)|+|\nabla^2 w_k(x_k)|^{\frac{1}{2}})$. We set $r_k = (|\nabla w_k(x_k)|+|\nabla^2 w_k(x_k)|^{\frac{1}{2}})^{-1}$.
Since
\[
 \rho_k\geq\left(\frac23-\frac58\right)\|\nabla w_k\|_{L^\infty(D_{5/8})}\to +\infty,
\]
we have
\[
 \frac{r_k}{2/3-|x_k|}=\frac1{\rho_k}\to 0.
\]
which leads to $D_{Rr_k}(x_k) \subset D_{2/3}$ for any fixed $R$, when $k$ is sufficiently large.

Define
$$ \tilde{w}_k(x) = w_k(x_k + r_k x) -  w_k(x_k), $$
then $\tilde{w}_k(0) = 0 $, and
$$| \nabla \tilde{w}_k(0)| =r_k|\nabla w_k(x_k)| \le 1,  |\nabla^2 \tilde{w}_k(0)|  =r_k^2|\nabla^2 w_k(x_k)| \le  1.$$
For large $k$ and any $x\in D_R$, $x_k + r_k x \in D_{2/3}$,
 $$\left(\frac{2}{3} - |x_k|\right) r_k^{-1} =\rho_k \ge  \left(\frac{2}{3} - |x_k + r_k x|\right) (|\nabla w_k(x_k + r_k x)|+|\nabla^2 w_k(x_k + r_k x)|^{\frac{1}{2}}),$$ 
so that
 $$|\nabla \tilde{w}_k(x)|+|\nabla^2 \tilde{w}_k(x)|^{\frac{1}{2}}=r_k(|\nabla w_k(x_k + r_k x)|+|\nabla^2 w_k(x_k + r_k x)|^{\frac{1}{2}}) \leq \frac{\frac{2}{3} - |x_k|}{\frac{2}{3} - |x_k| - r_k |x|} \le 2. $$
 Since $\tilde{w}_k(0) = 0$, we have $|\tilde{w}_k(x)| \le 2R$, so $\tilde{w}_k$ is uniformly bounded in $W^{2,\infty}(D_R)$.

By the interior estimates for biharmonic functions,
$\widetilde w_k$ is locally bounded in $C^4$.
After passing to a subsequence, it converges to a
biharmonic function $w_\infty$ in $C^3_{\mathrm{loc}}(\mathbb R^4)$.
By the above estimates, both $\nabla w_\infty$ and
$\nabla^2 w_\infty$ are bounded on $\mathbb R^4$.
Since $\Delta w_\infty$ is bounded and harmonic,
it is constant by Liouville's theorem.
Thus each component of $\nabla w_\infty$ is also bounded
and harmonic, and hence constant.
Since $w_\infty(0)=0$, we have $w_\infty(x)=b\cdot x$ for some $b\in\mathbb R^4$.
Moreover, passing to the limit in $|\nabla \tilde{w}_k(0)|+|\nabla^2 \tilde{w}_k(0)|^\frac{1}{2} = 1$
we obtain $|b|=1$. 

Define
$$ \tilde{v}_k(x) = v_k(x_k + r_k x) - \lambda_k,$$where $\lambda_k$ is chosen such that $\int _{D_1}\tilde{v}_k=0$.
Using the Sobolev–Poincaré inequality and Lemma \ref{lem2.1}, $\|\tilde{v}_k\|_{W^{3,p}(D_R)} \to 0$ for any $R>0$ and $p\in (1,4/3)$. That is, $\tilde{v}_k \to 0$ in $W^{3,p}_{loc}(\mathbb{R}^4).$

Let $$ \tilde{u}_k(x) = \tilde{v}_k(x)+\tilde{w}_k(x)=u_k(x_k+r_kx)-c_k,$$
where $c_k=\lambda_k+w_k(x_k)$, then $\tilde{u}_k\to w_\infty$ in $W^{3,p}_{loc}(\mathbb{R}^4)$ for any $p\in (1,4/3)$.
\end{proof}

\begin{lem}\label{lem6.3}
    Let $g = e^{2b\cdot y} g_{\mathrm{euc}}$ be a metric in $\mathbb{R}^4$, where $b \in \mathbb{R}^4$ is a unit vector. Denote by $B_R^g$ the geodesic ball of radius $R$ centered at the origin with respect to $g$. Then
$$\lim_{R \to \infty} \frac{\operatorname{Vol}_g(B_R^g)}{V_4 R^4} = +\infty,$$
where $V_4 = \frac{\pi^2}{2}$ is the volume of the unit Euclidean ball in $\mathbb{R}^4$.
\end{lem}
\begin{proof}
Assume $b=(1,0,0,0)$. For $\cos\theta>0$, the radial
curve gives
\[
 d_g(0,(r,\theta))
 \leq\int_0^r e^{s\cos\theta}\,ds
 =\frac{e^{r\cos\theta}-1}{\cos\theta}.
\]
Fix $0<\alpha<\pi/2$ and let
\[
 T(\theta)=\frac{\log(1+R\cos\theta)}{\cos\theta}.
\]
Then all points with $0\leq\theta\leq\alpha$ and
$0\leq r<T(\theta)$ belong to $B_R^g(0)$.

The volume element is $dV_g = e^{4r\cos\theta} r^3 dr \, d\Omega_3.$ Substitute $u = r\cos\theta$, then
$$\int_0^{T(\theta)} e^{4r\cos\theta} r^3 dr = \frac{1}{\cos^4\theta} \int_0^{\log(1+R\cos\theta)} e^{4u} u^3 du.$$
Hence, for sufficiently large $R$ and
$0\leq\theta\leq\alpha$,
\[
 \int_0^{T(\theta)}e^{4r\cos\theta}r^3\,dr
 \geq\frac{R^4}{16}
       \bigl[\log(1+R\cos\alpha)\bigr]^3
 \geq c_\alpha R^4(\log R)^3.
\]
Integrating over the cone,
$$\operatorname{Vol}_g(B_R^g) \ge \int_{|\theta|\le\alpha}  c_\alpha R^4 (\log R)^3 d\Omega_3 = C_\alpha R^4 (\log R)^3.$$
Therefore
$$\frac{\operatorname{Vol}_g(B_R^g)}{V_4 R^4} \ge \frac{C_\alpha}{V_4} (\log R)^3 \to \infty.$$
\end{proof}

\begin{cor}\label{cor6.4}
Let $g_k = e^{2u_k} g_{\text{euc}} \enspace \text{on} \enspace D_1 \subset \mathbb{R}^4$ and suppose $\int_{D_1} |Q_k| \, dV_{g_k} \to 0$. Assume that one of the following conditions holds:

(1) $ R_{g_k} \ge 0$ for all $k$;

(2) There exists $\epsilon_0>0$ such that $\int_{D_1} |R_{g_k}|^2 \, dV_{g_k} <\epsilon_0$ for all $k$;

(3) There exists $C>0$ such that, for every
convergent sequence ${x_k}\subset D_{2/3}$, there
exists $k_0$ such that, for every $k\geq k_0$ and $r>0$,
\[
 \frac{\operatorname{Vol}_{g_k}(B_r^{g_k}(x_k))}{V_4 r^4} \le C;
\]

(4) There exists $C>0$ such that, for every
convergent sequence ${x_k}\subset D_{2/3}$, there
exists $k_0$ such that, for every $k\geq k_0$ and every
Euclidean ball $D_r(x_k)\subset D_1$,
\[
 \operatorname{Vol}_{g_k}(D_r(x_k))
 \leq C\operatorname{Vol}_{g_k}(D_{r/2}(x_k)).
\]
    
 Then $\|\nabla u_k\|_{W^{2,p}(D_\frac{1}{2})}$ is bounded for every $1<p<4/3$.
\end{cor}

\begin{proof}
We argue by contradiction. Suppose that
$\|\nabla u_k\|_{W^{2,p}(D_{1/2})}$ is unbounded. Since $\int_{D_1}|Q_k|\,dV_{g_k}\to 0$, Lemma \ref{lem2.2} implies that there exist $x_k \to x_0 \in \overline{D_{2/3}}$, $r_k \to 0$ and $c_k$ such that
$$v_k(x) := u_k(x_k + r_k x) - c_k \rightarrow b\cdot x \enspace \text{in }\  W^{3,p}_{\mathrm{loc}}(\mathbb{R}^4),$$
where $|b|=1$.

We show that each of conditions (1)-(4) gives a contradiction. Thus, $\|\nabla u_k\|_{W^{2,p}}$ is bounded.

(1) Since $v_k \to b\cdot x$ in $ W^{3,p}_{\mathrm{loc}}$, passing to a subsequence, there exists a null set $N \subset \mathbb{R}^4$ such that for every $y \notin N$,
$$v_k(y) \to b \cdot y,\quad \nabla v_k(y) \to b,\quad \Delta v_k(y) \to 0.
$$
Choosing $y_0 \notin N$, we have
$$\Delta v_k(y_0) + |\nabla v_k(y_0)|^2 \rightarrow |b|^2 > 0.$$

Recall the scalar curvature formula
$$R_{g_k}(x_k + r_k y_0) = -6 e^{-2c_k} r_k^{-2} e^{-2v_k(y_0)} \bigl( \Delta v_k(y_0) + |\nabla v_k(y_0)|^2 \bigr),$$
then
$$R_{g_k}(x_k + r_k y_0)e^{2c_k} r_k^{2} \rightarrow -6  e^{-2b\cdot y_0}  < 0.$$
For sufficiently large $k$, $R_{g_k}(x_k + r_k y_0) < 0 $, it contradicts $ R_{g_k} \ge 0 $.

(2) Assume that there exists $\epsilon_0 > 0$ such that
$$\int_{D_1} |R_{g_k}|^2 \, dV_{g_k} \le \varepsilon_0 \enspace \text{for all } k.$$
The scalar curvature transformation gives
$$\int_{D_{r_k R}(x_k)} |R_{g_k}|^2 \, dV_{g_k} = 36 \int_{D_R(0)} \bigl( \Delta_y v_k(y) + |\nabla_y v_k(y)|^2 \bigr)^2 \, dy.$$
Define
$$f_k(y) := \bigl( \Delta_y v_k(y) + |\nabla_y v_k(y)|^2 \bigr)^2 \ge 0.$$
For almost every $y \in D_R$, we have
$$f_k(y) \rightarrow 1 \enspace \text{as }\enspace k \to \infty.$$
Applying Fatou’s lemma,
$$\liminf_{k \to \infty} \int_{D_{r_k R}(x_k)} |R_{g_k}|^2 \, dV_{g_k} \ge 36 \cdot \frac{\pi^2}{2} R^4 > 0.$$
Choosing $R$ such that $18\pi^2R^4>\epsilon_0$, 
Since $D_{r_kR}(x_k) \subset D_1$ for large $k$, we have
$$\int_{D_1} |R_{g_k}|^2 \, dV_{g_k} \ge \int_{D_{r_k R}(x_k)} |R_{g_k}|^2 \, dV_{g_k} >\epsilon_0$$
for sufficiently large $k$, contradiction.

(3) Let
\[
 v_k(y)=u_k(x_k+r_ky)-c_k,\quad
 \widetilde g_k=e^{2v_k}g_{\mathrm{euc}}.
\]
For every fixed $R>0$, since
$D_{r_kR}(x_k)\subset D_1$ for sufficiently large $k$,
we have
\[
 |\mathbb Q_{\widetilde g_k}|(D_R)
 =|\mathbb Q_{g_k}|(D_{r_kR}(x_k))
 \leq|\mathbb Q_{g_k}|(D_1)\to 0.
\]
We denote $v(y)=b\cdot y$ and
$g=e^{2v}g_{\mathrm{euc}}$.
For every fixed $L>0$, since $v_k\to v$ in
$L^1(D_{2L})$ and
$|\mathbb Q_{\widetilde g_k}|(D_{2L})\to0$,
Corollary \ref{A2} and scaling give
\[
 \int_{D_L}e^{8|v_k|}\,dx\leq C(L).
\]
Since $v_k\to v$ almost everywhere, by Vitali's theorem,
\[
 e^{4v_k}\to e^{4v}
 \quad\text{in }L^1_{\mathrm{loc}}(\mathbb R^4).
\]

From condition (3),
\[
 \frac{\operatorname{Vol}_{\widetilde g_k}
             (B_R^{\widetilde g_k})}{V_4R^4}
 =
 \frac{\operatorname{Vol}_{g_k}
             (B_{r_ke^{c_k}R}^{g_k,D_1}(x_k))}
      {V_4(r_ke^{c_k}R)^4}
 \leq C.
\]
For any compact set $K\subset B_R^g(0)$,
Proposition \ref{pro1.3} and a finite covering argument
give $ K\subset B_R^{\widetilde g_k}(0)$ for sufficiently large $k$. Taking $k\to\infty$,
we obtain
\[
 \frac{\operatorname{Vol}_g(K)}{V_4R^4}
 =
 \lim_{k\to\infty}
 \frac{\operatorname{Vol}_{\widetilde g_k}(K)}{V_4R^4}
 \leq C.
\]
Taking the supremum over $K$, we have
\[
 \frac{\operatorname{Vol}_g(B_R^g)}{V_4R^4}
 \leq C,\quad R>0.
\]
But the left-hand side tends to infinity as
$R\to+\infty$, contradicting Lemma \ref{lem6.3}.

(4) Fix $R>0$. Since $x_k\in D_{2/3}$ and $r_k\to0$,
we have $D_{r_kR}(x_k)\subset D_1$ for sufficiently
large $k$. Applying condition (4) to $\{x_k\}$ with
radius $r_kR$, we obtain
\[
 \frac{\operatorname{Vol}_{\widetilde g_k}(D_R)}
      {\operatorname{Vol}_{\widetilde g_k}(D_{R/2})}
 =
 \frac{\operatorname{Vol}_{g_k}(D_{r_kR}(x_k))}
      {\operatorname{Vol}_{g_k}(D_{r_kR/2}(x_k))}
 \leq C.
\]
Passing to the limit gives
\[
 \frac{\operatorname{Vol}_g(D_R)}
      {\operatorname{Vol}_g(D_{R/2})}
 \leq C,\quad R>0.
\]

For any $R\geq1$, let $m=\lceil\log_2R\rceil$.
Then $R/2^m\leq1$. Applying the hypothesis repeatedly,
we obtain
\[
 \operatorname{Vol}_g(D_R)
 \leq C^m\operatorname{Vol}_g(D_1)
 \leq C\operatorname{Vol}_g(D_1)R^{\log_2C}.
\]
Since $m \le \log_2 R + 1$, we have $C^m \le C^{\log_2 R + 1} = C  R^{\log_2 C}$. Therefore,
$$\operatorname{Vol}_g(D_R) \le \bigl(C \operatorname{Vol}_g(D_1)\bigr)  R^{\log_2 C}.$$
We denote $\alpha=\log_2 C$, then $\operatorname{Vol}_g(D_R)/R^\alpha$ is bounded.

For each integer $ n \ge 1 $, set $ x_n = 2n b $. The balls $ D_1(x_n) $ are disjoint and lie in $ D_R(0) $ for $ 2n \le R-1 $.
For any $ y \in D_1(x_n) $, we have $ b\cdot y \ge |b|(2n-1) $. Hence
$$\int_{D_R(0)} e^{4b\cdot y} dy \ge \sum_{n=1}^{\lfloor (R-1)/2 \rfloor} \int_{D_1(x_n)} e^{4b\cdot y} dy \ge V_4 \sum_{n=1}^{\lfloor (R-1)/2 \rfloor} e^{4|b|(2n-1)}.$$
For sufficiently large $R$, the sum is bounded below
by $ce^{4R}$ for some $c>0$. Therefore,
\[
 \frac{\operatorname{Vol}_g(D_R)}{R^\alpha}
 \geq\frac{ce^{4R}}{R^\alpha}\to +\infty,
\]
a contradiction.
\end{proof}

As an application of Corollary \ref{cor6.4},
we give sufficient conditions for the bound \eqref{eq6.5}.

\begin{proof}[Proof of Proposition \ref{pro1}]
It suffices to consider small balls
$B_{2r}^{g_0}(x)\subset U\cap M$.
In (1) and (2), the scalar curvature formula is
\[
6\Delta_{g_0}u+6|\nabla_{g_0}u|^2
=R_{g_0}-R_ge^{2u}.
\]
Let $\eta\in C_c^\infty(B_r^{g_0}(x))$ be a cutoff satisfies
$0\le\eta\le1$, $\eta=1$ on $B_{r/2}^{g_0}(x)$, and
$|\nabla_{g_0}\eta|\le C/r$.
Integration by parts and Young's inequality give
\[
\begin{aligned}
\frac12\int\eta^2|\nabla_{g_0}u|^2\,dV_{g_0}
&\le C\int\bigl(|\nabla_{g_0}\eta|^2+\eta^2\bigr)\,dV_{g_0}
   +\frac16\int R_g^-e^{2u}\eta^2\,dV_{g_0}\\
&\le Cr^2+
C\left(\int_{B_r^{g_0}(x)}(R_g^-)^2\,dV_g\right)^{1/2}
 \left(\int\eta^4\,dV_{g_0}\right)^{1/2}\\
&\le Cr^2\left(1+
\|R_g^-\|_{L^2(B_r^{g_0}(x),g)}\right).
\end{aligned}
\]
Since $R_g^-=0$ in (1) and its $L^2(g)$ norm is
uniformly bounded in (2), we obtain
\[
\int_{B_{r/2}^{g_0}(x)}|\nabla_{g_0}u|^2\,dV_{g_0}\le Cr^2.
\]

In (3) and (4), the same bound follows from the argument in Appendix B. Thus a covering argument gives \eqref{eq6.5} near $E$. Away from $E$, the estimate follows from smoothness.
\end{proof}

To prove the extension statement in Theorem \ref{thm6.9},
we first establish the following local result.

\begin{lem}\label{lem6.1}
Let $g_0$ be smooth on a normal coordinate ball $D$
centred at $0$, and let $g=e^{2u}g_0$ be smooth on
$D\setminus\{0\}$, with $\int_D|Q_g|\,dV_g<\infty$.
Suppose that, for some $p_0>1$, there exist $r_0>0$
and $C<\infty$ such that
\[
r^{1-4/p_0}
\|\nabla_{g_0}u\|_{L^{p_0}(B_r^{g_0}(x),g_0)}
\le C
\]
whenever $0<r<r_0$ and
$B_{2r}^{g_0}(x)\subset D\setminus\{0\}$.
Then $u$ admits an extension $\bar u$ across $0$ such that
$\bar u\in W^{2,p}_{\mathrm{loc}}(D)$ for every $1\le p<2$.
Moreover, setting $\bar g=e^{2\bar u}g_0$, we have
\[
\mathbb Q_{\bar g}
=\widehat{\mathbb Q}_g+a\delta_0
\]
for some $a\in\mathbb R$, where
$\widehat{\mathbb Q}_g$ is the extension by zero at $0$.
\end{lem}

\begin{proof}
By H\"older's inequality, we may assume $1<p_0<4$.
On a sufficiently small ball $\Omega$ centred at $0$,
the local Green potential
\[
v(x)=\int_\Omega G(x,y)
      (Q_ge^{4u}-Q_{g_0})(y)\,dV_{g_0}(y)
\]
belongs to $W^{2,p}_{\mathrm{loc}}(\Omega)$ for every
$1\le p<2$.
For $h=u-v$, we have $P_{g_0}h=0$ on
$\Omega\setminus\{0\}$.
For $x\ne0$ sufficiently close to $0$, set
$s=\frac14d_{g_0}(x,0)$.
By the assumption and the Green kernel estimates, we obtain
\[
s^{1-4/p_0}
\|\nabla_{g_0}h\|_{L^{p_0}(B_s^{g_0}(x),g_0)}
\le C.
\]
Since $P_{g_0}1=0$, the interior estimates and the Poincar\'e
inequality give
\[
|\nabla_{g_0}h(x)|
\le Cs^{-4/p_0}
\|\nabla_{g_0}h\|_{L^{p_0}(B_s^{g_0}(x),g_0)}
\le Cs^{-1}
\le \frac{C}{d_{g_0}(x,0)}.
\]
Then, for a fixed small $\rho>0$ and $0<r<\rho$,
\[
|h(r\theta)|
\le \sup_{\partial D_\rho}|h|
+C\int_r^\rho\frac{dt}{t}
\le C(1+|\log r|).
\]
Since $\int_0^\rho t^3(1+|\log t|)\,dt<\infty$,
we get $h\in L^1_{\mathrm{loc}}(\Omega)$.

For $\varphi\in C_c^\infty(\Omega)$ with $\varphi(0)=0$,
we have
\[
|\langle(P_{g_0}h)\,dV_{g_0},\varphi\rangle|
\le C_\varphi r^{-3}\int_{D_{2r}}|h|\,dV_{g_0}
\le C_\varphi r(1+|\log r|)\to0.
\]
Hence $(P_{g_0}h)\,dV_{g_0}=a\delta_0$ for some
$a\in\mathbb R$.
Since $(P_{g_0}G(\cdot,0))\,dV_{g_0}=\delta_0$,
we have
$P_{g_0}\bigl(h-aG(\cdot,0)\bigr)=0$ in $\Omega$.
By elliptic regularity, $h-aG(\cdot,0)$ is smooth on
$\Omega$.
Since $v$ and $G(\cdot,0)$ belong to
$W^{2,p}_{\mathrm{loc}}(\Omega)$ for every $1\le p<2$,
we obtain
\[
u=v+aG(\cdot,0)+\bigl(h-aG(\cdot,0)\bigr)
\in W^{2,p}_{\mathrm{loc}}(\Omega).
\]
Together with the smoothness of $u$ away from $0$, this gives
$u\in W^{2,p}_{\mathrm{loc}}(D)$.

Finally, by the equation for $v$,
\[
\mathbb Q_{\bar g}
=(P_{g_0}v+Q_{g_0})\,dV_{g_0}
+(P_{g_0}h)\,dV_{g_0}
=\widehat{\mathbb Q}_g+a\delta_0.
\]
\end{proof}

\subsection{Blow-down limits of complete conformal ends}
We now study the blow-down of complete conformal ends.
Let $g=e^{2u}g_{\mathrm{euc}}$ be a smooth metric on
$E=\overline{D_1}\setminus\{0\}$ with $\int_E|Q_g|\,dV_g<+\infty$.
Suppose that $d_g$ is complete and there exist
$1<p_0<4/3$, $0<r_0<1/2$ and $A<+\infty$ such that
\begin{equation}\label{eq6.1}
    \sum_{j=1}^3 r^{j-4/p_0}
    \|D^ju\|_{L^{p_0}(D_{2r}\setminus D_{r/2})}
    \le A,\quad 0<r<r_0.
\end{equation}
We explain why \eqref{eq6.5} implies \eqref{eq6.1}. Choose $1<p_0<\min\{p,4/3\}$. By H\"older's inequality,
\eqref{eq6.5} also holds with $p$ replaced by $p_0$. Since the total $Q$-curvature variation is finite, Lemma \ref{lem6.1} applies.
Its proof gives
\[
u=V+a\log|x|+h,
\]
where $V$ is the logarithmic potential of
$\widehat{\mathbb{Q}}_g$ and $h$ is smooth near $0$. For $j=1,2,3$, Lemma~\ref{lem2.1} gives
\[
r^{j-4/p_0}\|D^jV\|_{L^{p_0}(D_{2r}\setminus D_{r/2})}\le C.
\]
Moreover, we have
\[
r^{j-4/p_0}\|D^j\log|x|\|_{L^{p_0}(D_{2r}\setminus D_{r/2})}\le C,
\quad
r^{j-4/p_0}\|D^jh\|_{L^{p_0}(D_{2r}\setminus D_{r/2})}\le Cr^j.
\]
Summing these estimates proves \eqref{eq6.1}, after changing $A$ and decreasing $r_0$ if necessary.

Let
\[
 \alpha=-\frac1{8\pi^2}\lim_{r\to0}\int_{\partial D_r}\partial_\nu\Delta u\,dS,
 \quad \nu=\frac{x}{|x|}.
\]
The limit exists since $\Delta^2u=Q_ge^{4u}$ is integrable near $0$.

\begin{lem}\label{lem6.5}
We have $\alpha\leq-1$. If $\alpha<-1$, then for any fixed $q\in E$, $(E,R^{-1}d_g,q)$  converges in the Gromov-Hausdorff
sense to $(\mathbb R^4,d_{g_\infty},0)$ as $R\to+\infty$, where $d_{g_\infty}$ is the distance induced by $g_\infty=|x|^{-2\alpha-4}g_{\mathrm{euc}}$.
\end{lem}

\begin{proof}
For simplicity, we map $\overline D_1\setminus\{0\}$ conformally to $\mathbb R^4\setminus D_1$. Let
\[
 u'(x)=u\left(\frac{x}{|x|^2}\right)-2\log|x|,
\]
then $g=e^{2u'}g_{\mathrm{euc}}$. For $t_k\to+\infty$, we set
\[
 u_k(x)=u'(t_kx)-c_k,\quad
 c_k=\frac{1}{|D_2\setminus D_{1/2}|}\int_{D_2\setminus D_{1/2}}u'(t_kx)\,dx.
\]
Let $g_k=e^{2u_k}g_{\mathrm{euc}}$. For any $0<a<b$, we have
\begin{equation}\label{eq6.3}
\int_{D_b\setminus D_a}|Q_{g_k}|\,dV_{g_k}
 =\int_{D_{bt_k}\setminus D_{at_k}}|Q_g|\,dV_g\to 0.
\end{equation}
The inversion formula and \eqref{eq6.1} give
\[
\sum_{j=1}^3s^{j-4/p_0}\|D^ju'\|_{L^{p_0}(D_{2s}\setminus D_{s/2})}\le C
\]
for all sufficiently large $s$.
Consequently, for any $0<a<b$,
\[
    \|\nabla u_k\|_{W^{2,p_0}(D_b\setminus\overline{D_a})}
    \le C(a,b).
\]
Then, using Poincar\'e's inequality, there exists a subsequence, still denoted by $u_k$, such that
\[
u_k\rightharpoonup u_\infty\quad\text{in }W^{3,p_0}_{\mathrm{loc}}(\mathbb R^4\setminus\{0\}),
\]
and $u_k\to u_\infty$ locally in $L^1$.
By (\ref{eq6.3}), $\Delta^2u_\infty=0$ on $\mathbb R^4\setminus\{0\}$.

Applying the same estimate on $D_2\setminus D_1$ at scale $rt_k$, and using weak lower semicontinuity, we have
\[
 \int_{D_{2r}\setminus D_r}|\nabla u_\infty|^{p_0}\,dx
 \leq\liminf_{k\to\infty}t_k^{p_0-4}\int_{D_{2rt_k}\setminus D_{rt_k}}|\nabla u'|^{p_0}\,dx \leq Cr^{4-p_0},
\]
where $C$ is independent of $r$. 
By interior estimates, $|\nabla u_\infty(x)|\le C|x|^{-1}$.
Hence
\[
r^{1-4/p_0}
\|\nabla u_\infty\|_{L^{p_0}(B_r(x))}
\le C\frac{r}{|x|}\le C
\]
whenever $B_{2r}(x)\subset\mathbb R^4\setminus\{0\}$.
Since $\Delta^2u_\infty=0$ on $\mathbb R^4\setminus\{0\}$, according to Lemma \ref{lem6.1}, $u_\infty$ extends across $0$ and $\Delta^2u_\infty=b\delta_0$ on $\mathbb R^4$ for some $b\in\mathbb R$.
Let
\[
\lambda=-\frac{b}{8\pi^2},
\quad
H=u_\infty-\lambda\log|x|,
\]
then we have $\Delta^2H=0$ on $\mathbb R^4$ in the sense of distributions. Hence $H$ is smooth on $\mathbb R^4$ by elliptic regularity.

For $|x|\ge1$, radial integration yields
\[
|H(x)|\le C_1+C_2\int_1^{|x|}\frac{dt}{t}=C(1+\log|x|).
\]
Since $H$ is smooth near $0$, we obtain
$|H(x)|\le C(1+\log(2+|x|))$ on $\mathbb R^4$.
For any fixed $x_0\in\mathbb R^4$, by the interior estimate,
\[
|\nabla H(x_0)|
\le \frac{C}{R}\|H\|_{L^\infty(D_R(x_0))}
\le C_{x_0}\frac{1+\log(2+R)}{R}.
\]
Letting $R\to+\infty$, we get $\nabla H(x_0)=0$.
Since $x_0$ is arbitrary, $H$ is constant. Hence
\[
u_\infty(x)=\lambda\log|x|+c.
\]

Let
\[
 f(R)=\int_{\partial D_R}\partial_\nu\Delta u'\,dS.
\]
By inversion and the definition of $\alpha$,
\[
 f(R)=16\pi^2-
 \int_{\partial D_{1/R}}\partial_\nu\Delta u\,dS
 \to 8\pi^2(\alpha+2)\quad \text{as}\quad R\to+\infty.
\]
Using the convergence of $u_k$, we obtain
\[
-8\pi^2\lambda=\int_{D_2\setminus D_1}\partial_r\Delta u_\infty\,dx=\lim_{k\to\infty}\int_{D_2\setminus D_1}\partial_r\Delta u_k\,dx=\lim_{k\to\infty}\int_1^2f(t_kr)\,dr=8\pi^2(\alpha+2).
\]

Together with $\frac{1}{|D_2\setminus D_{1/2}|}\int_{D_2\setminus D_{1/2}}u_k=0$, we have
\[
 \lambda=-\alpha-2,\quad
 c=- \frac{\lambda}{|D_2\setminus D_{1/2}|}\int_{D_2\setminus D_{1/2}}\log|x|\,dx.
\]

Since $\lambda$ and $c$ do not depend on the subsequence, the
whole sequence has the same limit. Replacing $c_k$ by $c_k+c$,
we obtain
\[
u_k\rightharpoonup(-\alpha-2)\log|x|
 \quad\hbox{in }W^{3,p_0}_{\mathrm{loc}}
       (\mathbb R^4\setminus\{0\}).
\]

We first prove that $\alpha\leq-1$. Suppose that $\alpha>-1$.
Define $c_s$ as above and set $r_s=se^{c_s}$. Since $c_{2s}-c_s\to\lambda\log2$, we have $r_{2s}/r_s\to 2^{-\alpha-1}<1,$
By Proposition \ref{pro1.3}, for sufficiently large $s$, there exists a curve joining $se_1$ to $2se_1$ in
$D_{4s}\setminus D_{s/2}$ with length at most $Cr_s$.
Choose $s_0$ sufficiently large. Joining these curves for $s=2^js_0$, we obtain a curve $\gamma$ tending to infinity with
\[
\ell_g(\gamma)\leq C\sum_{j=0}^{\infty}r_{2^js_0}<+\infty,
\]
which contradicts the completeness of $g$. Thus $\alpha\leq-1$.

We now assume that $\alpha<-1$. Let
\[
 g_k=e^{2u_k}g_{\mathrm{euc}},\quad
 g_\infty=|x|^{-2\alpha-4}g_{\mathrm{euc}},
\]
and set
\[
 \beta=-\alpha-1>0,\quad
 r_k=t_ke^{c_k},\quad
 E_k=\mathbb R^4\setminus D_{1/t_k},\quad
 q_k=q/t_k.
\]
For any compact set $K\subset\subset\mathbb R^4\setminus\{0\}$, there exists $R_0>1$ such that, for any $R>R_0$,
$K\subset D_R\setminus D_{1/R}$ and
\[
 \int_{D_R\setminus D_{1/R}}|Q_{g_k}|\,dV_{g_k}
 \to 0,\quad
 \|\nabla u_\infty\|_{L^1(D_R\setminus D_{1/R})}<+\infty.
\]
By Proposition \ref{pro1.3}, Corollary \ref{cor1.3}
and a covering argument, $ d_{g_k,D_R\setminus\overline D_{1/R}}\to d_{g_\infty,D_R\setminus\overline D_{1/R}}$ uniformly on $K\times K$.
In particular,
\[
 \operatorname{diam}_g\{t_k\leq|x|\leq2t_k\}\leq Cr_k.
\]
Since $t_k$ is arbitrary, the same estimate holds for all sufficiently large $s$. As above, $r_{2s}/r_s
 \to 2^{\lambda+1}=2^\beta>1$, thus $r_s\to+\infty$.

Summing over the annuli, we obtain
\[
 \operatorname{diam}_g(E\cap D_s)\leq Cr_s.
\]
Since $r_{\delta t_k}/r_k\to\delta^\beta$, we have
\[
 \limsup_{k\to\infty}
 \operatorname{diam}_{g_k}(E_k\cap D_\delta)
 \leq C\delta^\beta\to 0
 \quad\text{as }\delta\to0.
\]

For any $r>0$, choose $R>1$ such that
$(R^\beta-1)/\beta>r$. Since $d_{g_k}(\partial D_1,\partial D_R) \to\frac{R^\beta-1}{\beta}$, we have $B_r^{g_k}(q_k)\subset D_R$ when $k$ is sufficiently large.
By the above estimates and the distance convergence
on fixed annuli, we obtain
\[
d_{g_k}\to d_{g_\infty}
\quad\text{uniformly on }K\times K.
\]
Then
\[
 B_{r-\epsilon}^{g_\infty}(0)\cap E_k
 \subset B_r^{g_k}(q_k)
 \subset B_{r+\epsilon}^{g_\infty}(0)
\]
for any $0<\epsilon<r$ and all sufficiently large $k$.
It follows that
\[
 (E_k,d_{g_k},q_k)
 \xrightarrow[k\to\infty]{\mathrm{pGH}}
 (\mathbb R^4,d_{g_\infty},0).
\]
Since $d_{g_k}=r_k^{-1}d_g$, we get
\[
 (E,r_k^{-1}d_g,q)
 \xrightarrow[k\to\infty]{\mathrm{pGH}}
 (\mathbb R^4,d_{g_\infty},0).
\]

Let $\rho=|x|^\beta/\beta$, then
\[
 g_\infty=d\rho^2+\beta^2\rho^2g_{S^3}.
\]
Thus, the limit is a metric cone.

\end{proof}

When $\alpha=-1$, we first prove the following lemma.
We consider the conformal mapping
\[
 f:S^3\times[0,+\infty)\to E,\quad
 f(\theta,t)=e^t\theta,
\]
and endow $S^3\times[0,+\infty)$ with the pullback metric
\[
 h=f^*g=e^{2v}(dt^2+g_{S^3}),\quad
 v(t,\theta)=u'(e^t\theta)+t.
\]
We identify $E$ with this cylinder by $f$. Let
\[
 \Sigma_k=S^3\times\{k\},\quad
 C_k=S^3\times[k,k+1],
\]
and
\[
 L_k=d_h(\Sigma_k,\Sigma_{k+1}),\quad
 A_k=\operatorname{Vol}_h(C_k).
\]

\begin{lem}\label{lem6.6}
As $k\to+\infty$, we have
\[
 L_k/L_{k+1}\to 1,\quad
 A_k/L_k^4\to 2\pi^2.
\]
Moreover, there exists $C>0$ such that
\[
 \operatorname{diam}_{d_h}(C_k)\leq CL_k
\]
for all sufficiently large $k$.
\end{lem}

\begin{proof}
As in the proof of Lemma \ref{lem6.5}, take $t_k=e^k$,
and let $u_k(x)=u'(t_kx)-c_k$, since $\alpha=-1$, we have
\[
 u_k\rightharpoonup-\log|x|
 \quad\text{in }W^{3,p_0}_{\mathrm{loc}}
 (\mathbb R^4\setminus\{0\}).
\]
Let
\[
 w_k(t,\theta) =v(k+t,\theta)-\log r_k=u_k(e^t\theta)+t,\quad r_k=t_ke^{c_k}.
\]
Then
\[
 w_k\rightharpoonup0
 \quad\text{in }W^{3,p_0}_{\mathrm{loc}}(S^3\times\mathbb R).
\]
By compact embedding, $w_k\to 0$ in $L^1(S^3\times[0,1])$.
By \eqref{eq6.3}, Proposition \ref{pro1.3} and Corollary \ref{cor1.3} and a covering argument,
we obtain
\[
\frac{L_k}{r_k}\to1,\quad
\frac{L_{k+1}}{r_k}\to1,\quad
\operatorname{diam}_{d_h}(C_k)\le Cr_k.
\]
Consequently,
\[
\frac{L_k}{L_{k+1}}\to1,\quad
\operatorname{diam}_{d_h}(C_k)\le C'L_k.
\]

Next, we estimate $A_k$.
The $L^1$ convergence of $w_k$ implies that
$e^{4w_k}\to1$ in measure on $S^3\times[0,1]$.
By \eqref{eq6.3} and the local $L^1$ bound for $u_k$,
the local exponential estimate gives
\[
 \int_{D_e\setminus D_1}e^{8|u_k|}\,dx\leq C.
\]
By the change of variables $x=e^t\theta$, we obtain
\[
 \int_0^1\int_{S^3}e^{8|w_k|}\,d\theta\,dt
 \leq\int_{D_e\setminus D_1}|x|^4e^{8|u_k|}\,dx
 \leq C.
\]
Thus $e^{4w_k}$ is bounded in $L^2$ and hence uniformly
integrable. By Vitali's theorem,
\[
 e^{4w_k}\to 1
 \quad\text{in }L^1(S^3\times[0,1]).
\]
Hence,
\[
  \frac{A_k}{r_k^4}
  =\int_0^1\int_{S^3}e^{4w_k}\,d\theta\,dt
  \to 2\pi^2.
\]
Together with $L_k/r_k\to1$, this gives
$A_k/L_k^4\to2\pi^2$.
\end{proof}

\begin{theorem}\label{thm6.7}
Let $E$ satisfy the above assumptions and let $q\in E$.
As $R\to+\infty$, $(E,R^{-1}d_g,q)$ converges in the
pointed Gromov-Hausdorff sense to a cone with
cross section $\bigl(S^3,(-\alpha-1)^2g_{S^3}\bigr)$ when $\alpha<-1$, and to a ray when $\alpha=-1$.
Moreover,
\begin{equation}\label{eq6.4}
 \lim_{R\to+\infty}
 \frac{\operatorname{Vol}_g(B_R^g(q)\cap E)}{V_4R^4}
 =(-\alpha-1)^3,\quad V_4=\frac{\pi^2}{2}.
\end{equation}
\end{theorem}

\begin{proof}
When $\alpha<-1$, the distance convergence follows from
Lemma \ref{lem6.5}. We prove the volume formula.
Let $\beta=-\alpha-1>0$, and use the notation in the proof
of Lemma \ref{lem6.5}.

By the local exponential estimate and Vitali's theorem, $e^{4u_k}\to |x|^{-4\alpha-8}$ in $L^1_{\mathrm{loc}}
 (\mathbb R^4\setminus\{0\})$. In particular, $\operatorname{Vol}_g(D_{2s}\setminus D_s)\leq Cr_s^4$.
Summing these estimates, we obtain $\operatorname{Vol}_g(E\cap D_s)\leq Cr_s^4$.
Then
\[
 \limsup_{k\to\infty}
 \operatorname{Vol}_{g_k}(E_k\cap D_\delta)
 \leq C\lim_{k\to\infty}\left(\frac{r_{\delta t_k}}{r_k}\right)^4=C\delta^{4\beta}.
\]
Therefore,
\begin{align*}
 \operatorname{Vol}_{g_\infty}
 \bigl(B_{1-\epsilon}^{g_\infty}(0)\setminus D_\delta\bigr)
 &\leq\liminf_{k\to\infty}
 \frac{\operatorname{Vol}_g(B_{r_k}^g(q))}{r_k^4}\\
 &\leq\limsup_{k\to\infty}
 \frac{\operatorname{Vol}_g(B_{r_k}^g(q))}{r_k^4}\\
 &\leq\operatorname{Vol}_{g_\infty}
       \bigl(B_{1+\epsilon}^{g_\infty}(0)\bigr)
       +C\delta^{4\beta}.
\end{align*}
Notice that
\[
 \operatorname{Vol}_{g_\infty}(B_a^{g_\infty}(0))
 =2\pi^2\beta^3\int_0^a\rho^3\,d\rho
 =V_4\beta^3a^4.
\]
Letting $\delta\to0$ and then $\epsilon\to0$, we get
\[
 \lim_{k\to+\infty}\frac{\operatorname{Vol}_g(B_{r_k}^g(q))}
      {V_4r_k^4}= \beta^3.
\]
Since $t_k\to\infty$ is arbitrary and $s\mapsto r_s$ is continuous and tends to infinity, this proves \eqref{eq6.4}
when $\alpha<-1$.

When $\alpha=-1$, we may assume that $q\in\Sigma_0$. 
Every curve joining $q$ to $C_k$ crosses all preceding layers.
Thus, by Lemma \ref{lem6.6}, for every fixed positive integer $m$ and $k>m$, we have
\[
  \frac{d_h(q,C_k)}{L_k}
  \geq\sum_{j=1}^m\frac{L_{k-j}}{L_k}\to m.
\]
Since $m$ is arbitrary, we obtain
\[
  \frac{L_k}{d_h(q,C_k)}\to0.
\]

Let
\[
  N(R)=\max\{k\geq0:C_k\cap B_R^h(q)\neq\emptyset\},
  \quad
  M_R=\max_{0\leq k\leq N(R)}L_k.
\]
Applying the same observation to $C_{N(R)}$, we have
\[
  d_h(q,C_k)\leq R\quad(k\leq N(R)),\quad
  \sum_{k=0}^{N(R)-1}L_k\leq R.
\]
For any $\epsilon>0$, choose $K$ such that
$L_k\leq\epsilon d_h(q,C_k)$ for all $k\geq K$.
Then
\[
  \frac{M_R}{R}\leq
  \max\left\{\frac{\max_{0\leq k<K}L_k}{R},\epsilon\right\}.
\]
Letting $R\to+\infty$ and then $\epsilon\to 0$, we obtain
$M_R=o(R)$.

Let $\gamma:[0,+\infty)\to E$ be a unit-speed minimizing ray
starting from $q$. For $x\in C_k$, choose $t_x$ such that $\gamma(t_x)\in C_k$. Then
\[
 d_h\bigl(x,\gamma(d_h(q,x))\bigr)\leq d_h(x,\gamma(t_x))+|t_x-d_h(q,x)|\leq2CL_k.
\]
Therefore,
\[
 d_{H,d_h}\bigl(B_R^h(q),\gamma([0,R])\bigr)
 \leq2CM_R=o(R).
\]
Since $\gamma([0,R])$ is isometric to $[0,R]$, we get
\[
 (E,R^{-1}d_g,q)
 \xrightarrow[R\to+\infty]{\mathrm{pGH}}
 ([0,+\infty),d_{\mathrm{euc}},0).
\]

Moreover,
\[
\operatorname{Vol}_h(B_R^h(q))\leq\sum_{k=0}^{N(R)}A_k\leq C\sum_{k=0}^{N(R)}L_k^4\leq CM_R^3\sum_{k=0}^{N(R)}L_k\leq CM_R^3(R+M_R)=o(R^4).
\]
This proves \eqref{eq6.4} when $\alpha=-1$.

\end{proof}

\subsection{Finite-point compactification}
\begin{thm}\label{thm6.8}
Let $(\overline M,g_0)$ be a closed connected four-manifold,
let $p_1,\ldots,p_m\in\overline M$ be distinct. Assume that $g=e^{2u}g_0$ is smooth and complete on $M=\overline M\setminus\{p_1,\ldots,p_m\}$, $g$ satisfies
\eqref{eq6.5} and $\int_M|Q_g|\,dV_g<+\infty$.
In $g_0$-normal coordinates centred at $p_i$, the limits
\[
    \alpha_i=
    \lim_{r\to0}
    \frac{1}{2\pi^2\log r}
    \int_{S^3}u(r\theta)\,d\theta
\]
exist and satisfy $\alpha_i\le-1$.
Set $\beta_i=-\alpha_i-1$.
For every fixed $q\in M$,
\[
    (M,R^{-1}d_g,q)
    \xrightarrow[R\to+\infty]{\mathrm{pGH}}
    \bigvee_{i=1}^m C_{\beta_i},
\]
and
\[
    \lim_{R\to+\infty}
    \frac{\operatorname{Vol}_g(B_R^g(q))}{V_4R^4}
    =\sum_{i=1}^m\beta_i^3.
\]
Moreover, $u$ extends across the omitted points to a function in
$W^{2,p}(\overline M,g_0)$ for every $1\le p<2$.
The singular metric $\bar g=e^{2u}g_0$ belongs to
$\mathcal M(\overline M,g_0)$, and
\[
    \mathbb Q_{\bar g}
    =
    \widehat{\mathbb Q}_g+
    8\pi^2\sum_{i=1}^m(1+\beta_i)\delta_{p_i},
\]
where $\widehat{\mathbb Q}_g$ is the extension of
$\mathbb Q_g$ by zero to $\overline M$.
\end{thm}

\begin{proof}
Choose disjoint $g_0$-normal coordinate balls $\Omega_i$
centred at $p_i$, with $q\notin\overline{\Omega_i}$.
By Lemma \ref{lem6.1}, $\mu_i=(P_{g_0}u)\,dV_{g_0}$ is a finite signed measure on $\Omega_i$. In these coordinates, $p_i=0$. Set
\[
v_i(x)=\frac1{8\pi^2}\int_{\Omega_i}
       \log\frac1{|x-y|}\,d\mu_i(y)+c_i.
\]
By the local Green expansion, we have
\[
G(x,y)=\frac{1}{8\pi^2}\log\frac{1}{d_{g_0}(x,y)}+K(x,y),
\]
where $K(\cdot,y)$ is continuous at $y$ and uniformly bounded
on smaller balls. Then, by dominated convergence, we may choose
$c_i$ so that $u-v_i\to0$ at $p_i$.
For $D_i\subset\subset\Omega_i$, set
\[
E_i=\overline{D_i}\setminus\{p_i\},
\quad K=\overline M\setminus\bigcup_{i=1}^mD_i,
\]
and choose $q_i\in\partial D_i$.
Let $\widetilde g_i=e^{2v_i}g_{\mathrm{euc}}$.
For any $0<\epsilon<1$, we have
\begin{equation}\label{eq6.9}
(1-\epsilon)\widetilde g_i
\le g\le
(1+\epsilon)\widetilde g_i.
\end{equation}
in a sufficiently small punctured neighbourhood of $p_i$.
By Lemma \ref{lem2.1}, $v_i$ satisfies \eqref{eq6.1}.
Since $\widetilde g_i$ is complete at $p_i$ and has finite
total $Q$-curvature variation, Theorem \ref{thm6.7} applies.

Since $(\Delta^2v_i)\,dx=\mu_i$, we have
\[
\int_{\partial D_r}\partial_\nu\Delta v_i\,dS
=\mu_i(D_r)\to\mu_i(\{p_i\}).
\]
By spherical averaging of the logarithmic potential and
$u-v_i\to0$, we obtain
\[
\alpha_i=-\frac{\mu_i(\{p_i\})}{8\pi^2}.
\]
This agrees with the parameter defined in Lemma \ref{lem6.5}. Hence $\alpha_i\le-1$. We set $\beta_i=-\alpha_i-1$.

By Theorem \ref{thm6.7},
\[
(E_i,R^{-1}d_{\widetilde g_i,E_i},q_i)
\xrightarrow[R\to\infty]{\mathrm{pGH}}C_{\beta_i},
\]
and
\[
\lim_{R\to\infty}
\frac{\operatorname{Vol}_{\widetilde g_i}
(B_R^{\widetilde g_i,E_i}(q_i))}{V_4R^4}
=\beta_i^3.
\]

For $0<\epsilon<1$, by \eqref{eq6.9}, we have
\[
(1-\epsilon)d_{\widetilde g_i,E_i}-C_\epsilon
\le d_{g,E_i}
\le(1+\epsilon)d_{\widetilde g_i,E_i}+C_\epsilon
\]
for some $C_\epsilon>0$.
Dividing the distance comparison by $R$ and letting
$R\to\infty$ and $\epsilon\to0$, we obtain
\[
(E_i,R^{-1}d_{g,E_i},q_i)
\xrightarrow[R\to\infty]{\mathrm{pGH}}C_{\beta_i}.
\]

Moreover, for $0<\epsilon<1$ and $R>C_\epsilon$,
\[
B^{\widetilde g_i,E_i}_{(R-C_\epsilon)/(1+\epsilon)}(q_i)
\subset B_R^{g,E_i}(q_i)\subset
B^{\widetilde g_i,E_i}_{(R+C_\epsilon)/(1-\epsilon)}(q_i).
\]
By \eqref{eq6.9}, we also have
\[
(1-\epsilon)^4\,dV_{\widetilde g_i}
\le dV_g
\le(1+\epsilon)^4\,dV_{\widetilde g_i}
\]
near $p_i$. The outer annulus has finite volume in both metrics. Letting $\epsilon\to0$, we obtain
\[
\lim_{R\to\infty}
\frac{\operatorname{Vol}_g(B_R^{g,E_i}(q_i))}{V_4R^4}
=\beta_i^3.
\]

Since $K$ and the connected boundaries $\partial E_i$ are compact, there exists $C>0$ such that
\[
 0\leq |d_{g,E_i}(x,y)-d_g(x,y)|\leq C,
 \quad x,y\in E_i.
\]
For $i\neq j$, we also have
\[
 \left|d_g(x,y)-d_{g,E_i}(q_i,x)-d_{g,E_j}(q_j,y)\right|\leq C,\quad x\in E_i,\ y\in E_j.
\]
Since $R^{-1}\operatorname{diam}_g(K)\to0$, the convergence on each end gives
\[
(M,R^{-1}d_g,q)\xrightarrow[R\to+\infty]{\mathrm{pGH}}
\bigvee_{i=1}^m C_{\beta_i}.
\]

Moreover, for some fixed $C>0$ and all sufficiently
large $R$,
\[
 B_{R-C}^{g,E_i}(q_i)
 \subset B_R^g(q)\cap E_i
 \subset B_{R+C}^{g,E_i}(q_i),
\]
we obtain
\[
 \lim_{R\to+\infty}
 \frac{\operatorname{Vol}_g(B_R^g(q))}{V_4R^4}=\sum_{i=1}^m\lim_{R\to+\infty}
 \frac{\operatorname{Vol}_g(B_R^{g,E_i}(q_i))}{V_4R^4}=\sum_{i=1}^m\beta_i^3.
\]

Finally, applying Lemma \ref{lem6.1} to $u$ near each $p_i$,
we get $u\in W^{2,p}(\overline M,g_0)$ for every $1\le p<2$.
Moreover,
\[
\mathbb Q_{\bar g}=\widehat{\mathbb Q}_g-8\pi^2\sum_{i=1}^m\alpha_i\delta_{p_i}=\widehat{\mathbb Q}_g+8\pi^2\sum_{i=1}^m(1+\beta_i)\delta_{p_i}.
\]
The right-hand side is a finite signed Radon measure,
so $\bar g\in\mathcal M(\overline M,g_0)$.
\end{proof}

\begin{pro}\label{pro5}
Let $(\overline M^n,g_0)$, $n\ge2$, be a closed connected
Riemannian manifold, and let $E\subset\overline M$ be closed.
Suppose that $M=\overline M\setminus E$ is connected and
noncompact and that $g=e^{2u}g_0$ is smooth and complete on $M$.

For some $q\in M$, assume that
$$
\liminf_{R\to\infty}
\frac{\operatorname{Vol}_g(B_R^g(q))}{R^n}<\infty
$$
and that, for some sequence $R_k\to\infty$,
$$
(M,R_k^{-1}d_g,q)
\xrightarrow[k\to\infty]{\mathrm{pGH}}(X,d,o),
$$
where $(X,d)$ is a proper metric space.
Then $E$ is finite.
\end{pro}
\begin{proof}
We first show that $\dim_H E=0$ by a capacity argument as in
\cite[Proposition 2.2]{CarronHerzlich2002}.
Choose $T_j\to+\infty$ such that
\[
\operatorname{Vol}_g(B_{T_j}^g(q))\leq CT_j^n,
\quad T_{j+1}>4T_j.
\]
Let $\varphi_j$ be the cut-off function equal to $1$ on
$B_{T_j/2}^g(q)$, equal to $0$ outside $B_{T_j}^g(q)$, such that $|\nabla_g\varphi_j|\le \frac{2}{T_j}$.
Since $g$ is complete, $\varphi_j$ has compact support in $M$.
Moreover,
\[
\int_M|\nabla_g\varphi_j|^n\,dV_g
\leq\frac{2^n}{T_j^n}\operatorname{Vol}_g(B_{T_j}^g(q))
\leq2^nC.
\]
The gradient supports are pairwise disjoint. Set
\[
\chi_N=\frac1N\sum_{j=1}^N\varphi_j,
\quad \psi_N=1-\chi_N,
\]
and extend $\psi_N$ by $1$ on $E$.
Fix a small $g_0$-ball $K\subset\subset B_{T_1/2}^g(q)$.
Then $\psi_N=1$ near $E$ and $\psi_N=0$ on $K$.
By conformal invariance of the $n$-energy,
\[
\int_{\overline M}|\nabla_{g_0}\psi_N|^n\,dV_{g_0}
=\int_M|\nabla_g\chi_N|^n\,dV_g
\leq2^nCN^{1-n}\to0.
\]
For every $1<p<n$, H\"older's inequality and the
Poincar\'e inequality give $\|\psi_N\|_{W^{1,p}(\overline M,g_0)}\to0$. Thus $E$ has zero Sobolev $p$-capacity, and
$\dim_H E\leq n-p$. Letting $p\to n$, we obtain $\dim_H E=0$.

Suppose that $E$ is infinite. Fix a positive integer $m$
and distinct points $p_1,\ldots,p_m\in E$. Choose disjoint normal balls $U_i$ centered at $p_i$, such that $q\notin\overline U_i$ and $\partial U_i\cap E=\emptyset$.
Set
\[
S_i=\partial U_i,\quad  A_m=1+\max_{\bigcup_iS_i}d_g(q,\cdot)<+\infty.
\]
Since $E$ has empty interior and $g$ is complete, for any
$R>A_m$, we can choose $y_i\in U_i\cap M$ such that
$d_g(q,y_i)>R$. Let $\gamma_i$ be a unit-speed minimizing geodesic from $q$ to $y_i$.
If $\gamma_i(t)\in S_i$, then $t=d_g(q,\gamma_i(t))<A_m$.
Thus
\[
x_i(R):=\gamma_i(R)\in U_i,
\quad d_g(q,x_i(R))=R.
\]
By the triangle inequality,
\[
d_g(x_i(R),S_i)
\geq d_g(q,x_i(R))-\sup_{z\in S_i}d_g(q,z)
\geq R-A_m.
\]
For $i\ne j$, every curve joining $x_i(R)$ to $x_j(R)$
crosses $S_i$ and $S_j$.
Hence
\[
2R-2A_m\leq d_g(x_i(R),x_j(R))\leq2R.
\]
Taking $R=R_k$ and passing to a subsequence, we obtain
$x_1,\ldots,x_m\in\overline{B_1^d(o)}$ such that
\[
d(x_i,x_j)=2,\quad i\ne j.
\]
Since $m$ is arbitrary, this contradicts compactness of
$\overline{B_1^d(o)}$. Thus $E$ is finite.
\end{proof}

\begin{pro}\label{pro2}
Let $(\overline M,g_0)$ be a closed connected four-manifold,
let $E\subset\overline M$ be finite, and set
$M=\overline M\setminus E$.
Assume that $g=e^{2u}g_0$ is smooth and complete, with
$\int_M|Q_g|\,dV_g<\infty$.
If there exist $q\in M$ and $C<\infty$ such that
\[
\operatorname{Vol}_g(B_R^g(q))\le CR^4,
\quad R\ge1,
\]
then $g$ satisfies \eqref{eq6.5} for every fixed $p\in(1,4)$.
\end{pro}
\begin{proof}
Fix a point of $E$ and take $g_0$-normal coordinates on
a small ball $D$ centred at this point.
Then $f:=Q_ge^{4u}-Q_{g_0}\in L^1(D,g_0)$ and
$P_{g_0}u=f$ on $D\setminus\{0\}$.

We first prove that $u$ is integrable across $0$.
Set
\[
\rho(x)=d_g(q,x),\quad
\Phi(x)=\sqrt{\log(e+\rho(x))}.
\]
Since $|\nabla_{g_0}\rho|=e^u$ almost everywhere,
the volume bound gives
\[
\int_M|\nabla_{g_0}\Phi|^4\,dV_{g_0}
=\frac1{16}\int_M
\frac{dV_g}{(e+\rho)^4\log^2(e+\rho)}
<\infty.
\]
By completeness, $\min\{\Phi,L\}$ is constant near $0$.
Since $\Phi$ is bounded on a fixed outer annulus,
by the Poincar\'e inequality, we have
\[
\|\min\{\Phi,L\}\|_{L^4(D,g_0)}
\le C\bigl(1+\|\nabla_{g_0}\Phi\|_{L^4(D,g_0)}\bigr)
\le C.
\]
Letting $L\to\infty$, we obtain $\Phi\in L^4(D,g_0)$.
Moreover,
$e^u=2(e+\rho)\Phi|\nabla_{g_0}\Phi|$
almost everywhere, then
\[
u^+\le C+\frac32\Phi^2
+\log^+|\nabla_{g_0}\Phi|.
\]
Hence $u^+\in L^2(D,g_0)$.

Set $\phi_\epsilon(x)=(|x|-\epsilon)_+^4$.
By direct calculation and the normal coordinate estimates,
for a fixed sufficiently small $r_0>0$,
\[
c\leq P_{g_0}\phi_\epsilon\leq C,
\quad \epsilon<|x|<2r_0,
\]
where $c,C>0$ are independent of $\epsilon$. Also, $P_{g_0}\phi_\epsilon=0$ on $D_\epsilon$.
Take $\eta\in C_c^\infty(D_{2r_0})$ with $\eta=1$ on $D_{r_0}$.
Testing with $\eta\phi_\epsilon$ by smooth approximation
and using smoothness of $u$ on the outer annulus, we have
\[
\left|\int_{D_{r_0}}uP_{g_0}\phi_\epsilon\,dV_0\right|
\leq C_1\int_{D_{2r_0}}|f|\,dV_0+C_2.
\]
It follows that
\[
\begin{aligned}
c\int_{D_{r_0}\setminus D_\epsilon}u^-\,dV_0
&\le\int_{D_{r_0}}u^-P_{g_0}\phi_\epsilon\,dV_0\\
&=\int_{D_{r_0}}u^+P_{g_0}\phi_\epsilon\,dV_0
-\int_{D_{r_0}}uP_{g_0}\phi_\epsilon\,dV_0\\
&\le C\int_{D_{r_0}}u^+\,dV_0
+C_1\int_{D_{2r_0}}|f|\,dV_0+C_2
\leq C_3.
\end{aligned}
\]
The constants are independent of $\epsilon$.
Letting $\epsilon\to0$, we obtain $u\in L^1$ across $0$.

On a small ball $\Omega$ with
$m:=\int_\Omega|f|\,dV_{g_0}<4\pi^2$, we set
\[
v(x)=\int_\Omega G(x,y)f(y)\,dV_{g_0}(y),
\quad h=u-v,
\]
where $G$ is the local Green kernel.
Then $P_{g_0}h=0$ on $\Omega\setminus\{0\}$.
Since $v\in L^2_{\mathrm{loc}}(\Omega)$,
we also have $h^+\in L^2_{\mathrm{loc}}(\Omega)$.
Since $h\in L^1$, $(P_{g_0}h)\,dV_{g_0}$ has order
at most three and is supported at $0$.

We claim that $h-aG(\cdot,0)$ is smooth for some
$a\in\mathbb R$.
Otherwise, let $j=\max\{|\alpha|:c_\alpha\ne0\}$.
By the Green representation formula and the local expansion of $G$, we have
\[
r^jh(r\,\cdot)\to H:=\sum_{|\alpha|=j}c_\alpha D^\alpha\Gamma
\quad\text{as }r\to0,
\]
where $\Gamma(x)=\frac1{8\pi^2}\log\frac1{|x|}$.
The convergence is locally uniform away from $0$ and $H$ is homogeneous of degree $-j$. Since $j<4$, $H$ is locally integrable and satisfies
\[
\Delta^2H=\sum_{|\alpha|=j}c_\alpha
\partial^\alpha\delta_0\ne0
\]
in the distributional sense. Then $H\not\equiv0$.
If $j$ is odd, $H$ changes sign. If $j=2$, then $H\leq0$. Indeed, if $H$ is positive somewhere, then $h\geq c|x|^{-2}$ on a cone near $0$, so $\int_{D_\epsilon}(h^+)^2\,dV_0=\infty$ for small $\epsilon$, contrary to $h^+\in L^2_{\mathrm{loc}}$. Thus $H(\theta_0)<0$ for some $\theta_0\in S^3$, and $h(r\theta_0)\le0$ for $0<r<r_0$ with sufficiently small $r_0$.

For $0<m<4\pi^2$, the logarithmic Green kernel estimate
\cite{Ponge2014} and Jensen's inequality give
\[
\begin{aligned}
e^{v(x)}
&\leq C\exp\left(\frac1{2m}\int_\Omega
\log\frac{C}{|x-y|}\,|f(y)|\,dV_0(y)\right)\\
&\leq\frac{C}{m}\int_\Omega
|x-y|^{-1/2}|f(y)|\,dV_0(y).
\end{aligned}
\]
Since $|r\theta_0-y|\geq|r-\theta_0\cdot y|$ and
$\frac{1}{m}\int_\Omega|f|\,dV_0=1$, we obtain
\[
\int_0^{r_0}e^{u(r\theta_0)}\,dr
\le \int_0^{r_0}e^{v(r\theta_0)}\,dr
\le C\sup_{s\in\mathbb R}
\int_0^{r_0}|r-s|^{-1/2}\,dr
\le C\sqrt{r_0}<\infty.
\]
If $m=0$, then $v=0$ and the same conclusion holds.
The radial curve then has finite $g$-length, contradicting to completeness.

By the first derivative kernel estimate and Minkowski's inequality,
\[
r^{1-4/p}\|\nabla_{g_0}u\|_{L^p(B_r^{g_0}(b))}
\leq C_p,\quad 1<p<4,
\]
on all sufficiently small balls near $0$.
The finiteness of $E$ and compactness away from $E$ complete the proof.
\end{proof}

\begin{proof}[Proof of Theorem \ref{thm6.9}]
If (1) holds, Theorem \ref{thm6.8} gives (3), (4),
and the remaining conclusions.
A finite wedge of round cones and rays is proper. Together with the volume limit in $(3)$, this gives $(3)\Rightarrow(2)$.

Suppose that (2) holds. By Proposition \ref{pro5}, $E$ is finite. \eqref{eq6.5} follows from the volume bound in (2) and Proposition \ref{pro2}.

To prove $(4)\Rightarrow(1)$, let
$\mu=\mathbb Q_{\bar g}$ and fix $q\in M$.
Suppose that $p\in E$ and $\mu(\{p\})<8\pi^2$.
By Theorem \ref{thm3}(1), there is a piecewise smooth curve
from $q$ to $p$ of finite $\bar g$-length.
The part before its first intersection with $E$
has finite $g$-length and leaves every compact subset
of $M$, contradicting completeness.
Hence $\mu(\{p\})\ge8\pi^2$ for every $p\in E$.
Since $\mu$ is a finite signed Radon measure,
$E$ is finite. The local Paneitz Green representation and the first derivative kernel estimate give \eqref{eq6.5} near $E$. Away from $E$, the estimate follows from smoothness and compactness.

Suppose that one of the geometric conditions in
Proposition \ref{pro1} holds. Then $g$ satisfies \eqref{eq6.5}, so (1) is equivalent to the finiteness of $E$.
If a proper blow-down exists and the volume ratio has
finite lower limit, Proposition \ref{pro5} shows that
$E$ is finite. Conversely, (3) gives a proper blow-down and a finite volume limit.
\end{proof}

\begin{rem}
In the setting of Theorem \ref{thm6.9}, the finiteness of $E$ admits a characterization in terms of parabolicity and the number of ends. More precisely, $E$ is finite if and only if
$(M,g)$ is $4$-parabolic and has finitely many ends.

Recall that $(M,g)$ is $4$-parabolic if and only if there exist $\chi_k\in C_c^\infty(M)$ such that $0\leq\chi_k\leq1$,
$\chi_k=1$ on every fixed compact subset of $M$ for all
sufficiently large $k$, and
\[
\int_M |\nabla_g\chi_k|^4\,dV_g\to 0.
\]

If $E$ is finite, then $M$ has finitely many ends.
Logarithmic cutoffs and the conformal invariance of the
$4$-energy imply that $(M,g)$ is $4$-parabolic.
Conversely, suppose that $(M,g)$ is $4$-parabolic and has
finitely many ends. By the capacity argument in the proof of Proposition \ref{pro5}, we obtain $\dim_{\mathrm H}E=0$.
The finiteness of $E$ then follows from the argument in
\cite[proof of Theorem 2.1]{CarronHerzlich2002}.

In particular, under any of the geometric conditions in
Proposition \ref{pro1}, these two properties are also equivalent to the four conditions in Theorem \ref{thm6.9}.
\end{rem}

We give two examples to illustrate Theorem \ref{thm6.9}.

\medskip
\noindent\textbf{Example 1} (Round cones and the ray case).
For $\beta\geq0$, consider on $\mathbb R^4=S^4\setminus\{\infty\}$
the metric (cf.~\cite{Zhang2024})
\[
g_\beta=(1+|x|^2)^{\beta-1}g_{\mathrm{euc}},
\quad v_\beta=\frac{\beta-1}{2}\log(1+|x|^2).
\]
It is smooth and complete. Direct computation gives
\[
\Delta^2v_\beta=-\frac{48(\beta-1)}{(1+|x|^2)^4},
\]
\[
\int_{\mathbb R^4}|Q_{g_\beta}|\,dV_{g_\beta}
=8\pi^2|\beta-1|,
\]
\[
R_{g_\beta}
=-\frac{6(\beta-1)\bigl(4+(\beta+1)|x|^2\bigr)}
{(1+|x|^2)^{\beta+1}}.
\]
In inverted coordinates $y=x/|x|^2$, its Euclidean logarithmic factor is
\[
-(\beta+1)\log|y|+\frac{\beta-1}{2}\log(1+|y|^2).
\]
Denote this flat conformal factor by $w_\beta$.
Take $g_0$ to be the round metric on $S^4$.
Since $|Dw_\beta(y)|\le C_\beta|y|^{-1}$ near $0$,
the local $L^p$ estimate for $|y|^{-1}$ and smoothness
on the compact part imply \eqref{eq6.5}.
Since $E=\{\infty\}$, condition (1) of
Theorem \ref{thm6.9} holds.
Let $\bar g_\beta$ be the resulting extension. Here $\alpha_\infty=-(1+\beta)$, so the extended curvature
measure satisfies
\[
\mathbb Q_{\bar g_\beta}(\{\infty\})=8\pi^2(1+\beta).
\]

For $\beta>0$, the radial distance
\[
s(r)=\int_0^r(1+t^2)^{(\beta-1)/2}\,dt
\sim\frac{r^\beta}{\beta}
\]
and the angular radius is asymptotic to $\beta s$.
Thus the blow-down is $C_\beta$ and the normalized intrinsic
volume ratio is $\beta^3$. 
For $\beta>1$, these metrics have negative scalar curvature and do not satisfy the scalar curvature assumptions in the compactification theorem of Chang-Qing-Yang \cite[Theorem 2.1]{ChangQingYang2000Compactification}.

For $\beta=0$, $s=\operatorname{arsinh}r$ and
\[
g_\beta=ds^2+\tanh^2s\,g_{S^3}.
\]
Its blow-down is a ray and
$\operatorname{Vol}_{g_\beta}(B_R^{g_\beta}(0))\sim2\pi^2R$.
Hence rays and a zero limiting four-dimensional volume ratio
must be allowed in the characterization.

\medskip
\noindent\textbf{Example 2}
(Finiteness of $E$ does not imply the rescaling bound).
Consider
\[
g=e^{2|x|^2}g_{\mathrm{euc}}
\quad\text{on }\mathbb R^4=S^4\setminus\{\infty\};
\]
see \cite{Li2024II}.
The metric is complete and $Q_g=0$, since $\Delta^2|x|^2=0$.
Write $R(r)=\int_0^r e^{t^2}\,dt$. Radial symmetry gives
\[
R(r)\sim\frac{e^{r^2}}{2r},\quad
\operatorname{Vol}_g(B_{R(r)}^g(0))
=2\pi^2\int_0^r e^{4t^2}t^3\,dt
\sim\frac{\pi^2}{4}r^2e^{4r^2}.
\]
Consequently,
\[
\frac{\operatorname{Vol}_g(B_R^g(0))}{R^4}
\sim4\pi^2(\log R)^3\to+\infty.
\]
There is only one omitted point, but the volume condition fails.
In inverted coordinates the flat conformal factor is
\[
    w(y)=|y|^{-2}-2\log|y|.
\]
Fix any $1<p<4/3$. For all sufficiently small $r>0$,
\[
    r^{1-4/p}
    \|\nabla w\|_{L^p(D_r(3re_1))}
    \ge c_p r^{-2}\to+\infty
    \quad\text{as }r\to0.
\]
Thus \eqref{eq6.5} fails, although $E=\{\infty\}$.
By Proposition \ref{pro1}, none of its four geometric
conditions holds near $\infty$.
This example shows that condition (1) of
Theorem \ref{thm6.9} cannot be replaced by the finiteness
of $E$ without additional assumptions.
The metric also does not admit an extension with
measure-valued $Q$-curvature:
in the inverted chart,
\[
    \Delta^2w=-4\pi^2\Delta\delta_0+16\pi^2\delta_0,
\]
which is not a Radon measure.

\appendix

\section{Technical proofs}

\subsection{Smooth approximation}\label{Smooth approximation}
\begin{proof}[Proof of Proposition \ref{pro1.2}]
By self-adjointness and $P_{g_0}1=0$,
\[
\mu(M)=\langle u,P_{g_0}1\rangle=0.
\]
Let $G$ be the normalized Green kernel used in the proof
of Lemma \ref{lem1.7}. Then
\[
u(x)=\bar u+\int_M G(x,y)\,d\mu(y),
\quad
\bar u:=\frac{1}{\operatorname{Vol}_{g_0}(M)}
\int_M u\,dV_{g_0}.
\]

Let $\{\chi_i\}$ be a finite nonnegative smooth partition
of unity subordinate to coordinate charts $(U_i,\varphi_i)$,
with $\operatorname{supp}\chi_i\subset\subset U_i$. 
Let $\mu_{i,k}$ be the standard mollifications of
$\chi_i\mu$ in local coordinates, pulled back to $M$
and extended by zero outside $U_i$, with scales
$\varepsilon_k\to 0$ chosen so that
$\operatorname{supp}\mu_{i,k}\subset \subset U_i$.

Set $\mu_k:=\sum_i\mu_{i,k}$, then $\mu_k\rightharpoonup\mu$ and
\[
\mu_k(M)=\sum_i\int_M\chi_i\,d\mu=0,
\quad
|\mu_k|(M) \le\sum_i\int_M\chi_i\,d|\mu| =|\mu|(M).
\]
Define
\[
u_k(x):=\bar u+\int_M G(x,y)\,d\mu_k(y).
\]
Since $\mu_k(M)=0$, the normalized Green identity gives
$P_{g_0}u_k=\mu_k$ in the sense of distributions.
As $\mu_k$ has a smooth density, elliptic regularity
yields $u_k\in C^\infty(M)$.

For $1\leq q<2$, the Green kernel estimates give
\[
\lim_{\delta\to0}\sup_{y\in M}
\|\nabla_x^jG(\cdot,y)\|_{L^q(B_\delta^{g_0}(y))}
=0,\quad j=0,1,2.
\]
Away from the diagonal, the kernel is smooth.
Splitting the Green representation into these two parts
and using $\mu_k\rightharpoonup\mu$, we obtain
$u_k\to u$ in $W^{2,q}(M)$.

Finally, setting $g_k=e^{2u_k}g_0$, the conformal
transformation law gives
\[
\mathbb Q_{g_k}=\mu_k+Q_{g_0}\,dV_{g_0}\rightharpoonup \mu+Q_{g_0}\,dV_{g_0} =\mathbb Q_g,
\]
and
\[
\sup_k|\mathbb Q_{g_k}|(M) \le|\mu|(M)+\int_M|Q_{g_0}|\,dV_{g_0}.
\]
\end{proof}

\begin{proof}[Proof of Proposition \ref{pro1.4}]
Write $dV=dV_{g_0}$ and set
\[
\mu:=\mathbb Q_g-Q_{g_0}\,dV=(P_{g_0}u)\,dV.
\]
In conformally flat coordinates,
\[
(P_{g_0}v)\,dV=\Delta^2v\,dx.
\]
The local logarithmic-potential representation gives
$u\in W^{2,q}_{\mathrm{loc}}(M)$ for every $1\le q<2$
and $u\in W^{3,1}_{\mathrm{loc}}(M)$.

Choose a locally finite covering by relatively compact
conformally flat charts $U_i$, and a subordinate smooth
partition of unity $\{\chi_i\}$ with $\operatorname{supp}\chi_i\subset\subset U_i$. Set $v_i:=\chi_i u$. Since $[P_{g_0},\chi_i]$ has order at most three,
\[
\lambda_i:=(P_{g_0}v_i)\,dV=\chi_i\mu+([P_{g_0},\chi_i]u)\,dV
\]
is a finite signed measure supported in $U_i$.

Let $v_{i,k}\in C_c^\infty(U_i)$ be standard
mollifications of $v_i$ in local coordinates,
and extend them by zero to $M$. Since convolution commutes with $\Delta^2$,
\[
\bigl|(P_{g_0}v_{i,k})\,dV\bigr|(M)\le|\lambda_i|(M).
\]
Define $u_k:=\sum_i v_{i,k}$. Local finiteness and
standard Sobolev approximation give $u_k\in C^\infty(M)$ and
\[
u_k\to u\quad\text{in }W^{2,q}_{\mathrm{loc}}(M),\quad 1\le q<2.
\]
This representation gives
$\mathbb Q_{g_k}\rightharpoonup\mathbb Q_g$
and locally uniform total variation bounds.

Let $\rho_{i,k}$ be the mollifiers used above.
Since $\sum_i[P_{g_0},\chi_i]u=0$, and the background
curvature is smooth, we have
\[
\mathbb Q_{g_k}
=\sum_i \rho_{i,k}*(\chi_i\mathbb Q_g)+r_k\,dV,
\quad
r_k\to0\quad\text{in }L^1_{\mathrm{loc}}(M),
\]
where each convolution is taken in its coordinate
chart and transported back to $M$.
By positivity of the mollifiers, for every
nonnegative $\varphi\in C_c(M)$,
\[
\limsup_{k\to\infty}
\int_M\varphi\,d|\mathbb Q_{g_k}|
\le
\int_M\varphi\,d|\mathbb Q_g|.
\]
The reverse $\liminf$ inequality follows from
weak convergence and lower semicontinuity of
total variation. Hence $|\mathbb Q_{g_k}|\rightharpoonup|\mathbb Q_g|$ on $M$.
Convergence of the positive and negative parts
follows from
\[
(\mathbb Q_{g_k})^\pm
=\frac{|\mathbb Q_{g_k}|\pm\mathbb Q_{g_k}}2.
\]

\end{proof}

\subsection{Distance estimates}\label{Distance estimates}
\begin{proof}[Proof of Lemma \ref{lem1.1}]
Let $r = |x|$. Define $t_1 = \min\{ t : |\gamma(t)| = r \}$,
$\gamma_1 = \gamma|_{[0,t_1]}$, and $x_1 = \gamma(t_1)$.
Since
\[
\int_{\gamma}e^u\,ds\geq\int_{\gamma_1}e^u\,ds,
\]
it suffices to prove
\[
\int_{\gamma_1}e^u\,ds \ge e^{u_{0,r}}r
e^{-Cr^{1-\frac4q}\|\nabla u\|_{L^q(D_{2r})}-\epsilon}.
\]
Fix $p\in(3,4)$ and $s\in(4-p,1)$. Let $u'(y) = u(ry)$ for $y \in D_2$. By Lemma \ref{lem1.5}, $\nabla u\in L^{p}(D_{2r})$, so $u'\in W^{1,p}(D_2)$. Then
\[
\|\nabla u'\|_{L^{p}(D_2)} = r^{1 - \frac{4}{p}} \|\nabla u\|_{L^{p}(D_{2r})}.
\]
We now apply Lemma A.3 in \cite{Chen-Li} to $u'$, with $p\in(3,4)$ and $s\in(4-p,1)$: for any
$\epsilon_1 > 0$, there exists $\lambda = \lambda(\epsilon_1,s,p) > 0$ such that
\[
\mathcal{H}^{s}_{\infty}\Big( \Big\{ y \in D_1 : |u'(y) - u_{0,1}'| > \lambda \|\nabla u'\|_{L^{p}(D_2)} \Big\} \Big) \leq \epsilon_1 .
\]
Since $\|\nabla u'\|_{L^{p}(D_2)} = r^{1-\frac4p}\|\nabla u\|_{L^{p}(D_{2r})}$,
this set coincides with $r^{-1}T_\lambda$, where
\[
S_{\lambda} = \Big\{ z \in D_r : |u(z) - u_{0,r}| \leq
\lambda r^{1 - \frac{4}{p}} \|\nabla u\|_{L^{p}(D_{2r})} \Big\},\quad
T_{\lambda} = D_r \setminus S_{\lambda},
\]
so that
\[
\mathcal{H}^{s}_{\infty}(T_{\lambda})
=r^{s}\,\mathcal{H}^{s}_{\infty}(r^{-1}T_{\lambda})\leq r^{s} \epsilon_1.
\]
We have
\[
\int_{\gamma_1} e^{u} \, ds = e^{u_{0,r}} \int_{\gamma_1} e^{u - u_{0,r}} \, ds \geq e^{u_{0,r}} \int_{\gamma_1} e^{-|u - u_{0,r}|} \, ds.
\]
In the set $S_{\lambda}$, $|u - u_{0,r}| \leq \lambda r^{1 - \frac{4}{p}} \|\nabla u\|_{L^{p}(D_{2r})}$, it follows that
\[
\int_{\gamma_1 \cap S_{\lambda}} e^{-|u - u_{0,r}|} \, ds \geq e^{- \lambda r^{1 - \frac{4}{p}} \|\nabla u\|_{L^{p}(D_{2r})}} \mathcal{H}^1(\gamma_1 \cap S_{\lambda}).
\]

The projection argument in \cite[proof of Lemma 3.4]{Chen-Li} gives
\[
\mathcal H^1(\gamma_1\cap S_\lambda)
\geq r-C_s r^{1-s}\mathcal H^s_\infty(T_\lambda)
\geq r(1-C_s\epsilon_1).
\]
Now we obtain
\[
\int_{\gamma_1} e^{u} \, ds \geq e^{u_{0,r}} e^{- \lambda r^{1 - \frac{4}{p}} \|\nabla u\|_{L^{p}(D_{2r})}} r\big(1 - C_s \epsilon_1\big).
\]
Choosing $\epsilon_1=(1-e^{-\epsilon})/C_s$, $C=\lambda(\epsilon_1,s,p)$.
\end{proof}

\begin{proof}[Proof of Corollary \ref{cor1.5}]
It suffices to prove that
$d_{g,M}(p,x)\to0$ as $x\to p$.

We choose coordinates centered at $p=0$ and a Euclidean
model $h=e^{2v}g_{\mathrm{euc}}$ on $D$ whose
curve lengths are uniformly comparable to
those of $g$. Write $\mu=\mathbb Q_h$ and set
\[
A_r=D_{4r}\setminus\overline D_{r/2},
\quad
l_1(r)=d_{h,D_{8r}}(\partial D_r,\partial D_{2r}),
\quad
l_2(r)=\operatorname{diam}_{d_{h,A_r}}\partial D_r.
\]

Since $d_{g,M}$ is finite, choose a curve
$\gamma$ from $0$ to $\partial D_{1/2}$
with finite $g$-length.
Let $t_r$ be its first intersection time
with $\partial D_r$. Then we have $\ell_h(\gamma|_{[0,t_r]})\to0$.
By cutting this curve between $\partial D_r$
and $\partial D_{2r}$, we obtain $l_1(r)\to0$.

Let $r_k\to0$ and define
\[
v_k(x)=v(r_kx)+\log r_k-c_k,
\quad
h_k=e^{2v_k}g_{\mathrm{euc}},
\]
where $c_k$ is chosen so that the mean value
of $v_k$ on $A=D_4\setminus\overline D_{1/2}$ vanishes.
Lemma \ref{lem1.5} and the
Poincar\'e inequality give, after passing
to a subsequence,
\[
v_k\to v_\infty
\quad\text{in }L^1(D_8).
\]
Moreover, $|\mathbb Q_{h_k}|
\rightharpoonup|\mu(\{0\})|\delta_0$.
Thus $v_\infty$ is smooth away from $0$.
Set $h_\infty=e^{2v_\infty}g_{\mathrm{euc}}$.
By Corollary \ref{cor1.3}(2),
\[
e^{-c_k}l_1(r_k)
=d_{h_k,D_8}(\partial D_1,\partial D_2)\to d_{h_\infty,D_8}(\partial D_1,\partial D_2)>0.
\]
Since $l_1(r_k)\to0$, we obtain $c_k\to-\infty$.

Applying Proposition \ref{pro1.3} on a finite
cover of $\partial D_1$ by balls compactly
contained in $A$, we have
\[
\operatorname{diam}_{d_{h_k,A}}\partial D_1
\le C.
\]
Consequently,
\[
l_2(r_k)=e^{c_k}\operatorname{diam}_{d_{h_k,A}}\partial D_1
\le Ce^{c_k}\to0.
\]
Since $r_k\to0$ was arbitrary, $l_2(r)\to0$.

For $x\to0$, join $\gamma(t_{|x|})$ to $x$
inside $A_{|x|}$, we have
\[
d_{g,M}(0,x)\le\ell_g(\gamma|_{[0,t_{|x|}]})
+Cl_2(|x|)\to 0,
\]
which gives the continuity of $d_{g,M}$ on $M\times M$.

Finally, let $S\subset M$ be finite.
For $x,y\in M\setminus S$ and $\epsilon>0$,
choose a curve $\gamma$ joining them with
\[
\ell_g(\gamma)\le d_{g,M}(x,y)+\epsilon.
\]
Choose disjoint small coordinate balls
centered at the points of $S$.
For each ball, replace the part of $\gamma$
from its first entry to its last exit by a curve
in the annulus. The added length tends to zero
by $l_2(r)\to0$.
Hence
\[
d_{g,M\setminus S}(x,y)\le d_{g,M}(x,y)+\epsilon.
\]
Letting $\epsilon\to0$ gives one inequality,
the reverse inequality follows from
$M\setminus S\subset M$.
\end{proof}

\section{Applications in local coordinates}
\label{localization}

We use the notation of Theorem \ref{thm:main}. Set
\[
\beta=1+\sup_k|\mu_k|(M),\quad
\nu=\mu^1+\mu^2,\quad
c_k=\frac{1}{V_{g_0}(M)}\int_Mu_k\,dV_{g_0}.
\]
Passing to a subsequence, there exist $u'\in L^1(M)$
and finite nonnegative Radon measures $\eta^\pm$ on $M$ such that
\[
u_k-c_k\to u'\quad\text{in }L^1(M),\quad
\mu_k^\pm\rightharpoonup\eta^\pm,
\]
where $\eta^+\le\mu^1$, $\eta^-\le\mu^2$ and $\eta^-(M)<\beta$.

Fix $p\in M$ and $\epsilon>0$.
In normal coordinates, take
\[
0\le\chi\le1,\quad
\chi\in C_c^\infty(B_{2R}(p)),\quad
\chi|_{B_R(p)}=1,
\]
and set
\[
w_k(x)=\frac1{8\pi^2}
\int\chi(y)\log\frac1{|x-y|}\,d\mu_k(y).
\]
By the Green expansion
\cite[Lemma 2.2]{LiNdiaye2007} and normal coordinate estimates,
\[
\operatorname{osc}_{B_\rho(p)}(u_k-c_k-w_k)
\le \beta\omega_R(2\rho)+C\beta R^2,
\quad \omega_R(t)\to0.
\]
Choose first $R$ and then $\rho<R/2$
small, we obtain $|u_k-v_k|<\frac{\varepsilon}{2}$.
Define
\[
U=B_\rho(p),\quad
a_k=\frac{1}{|U|}\int_U(u_k-c_k-w_k)\,dx,\quad
v_k=c_k+w_k+a_k,\quad
h_k=e^{2v_k}g_{\mathrm{euc}}.
\]
Then
\begin{equation}\label{eqA.1}
e^{-\varepsilon}\ell_{h_k}(\gamma)
\le\ell_{g_k}(\gamma)
\le e^\varepsilon\ell_{h_k}(\gamma),
\quad \gamma\subset U.
\end{equation}
Moreover,
\[
w_k\to w\quad\text{in }L^1(U),\quad
a_k\to a,
\]
Let $v'=w+a$, define $g'=e^{2u'}g_0$ and
$h'=e^{2v'}g_{\mathrm{euc}}$, we also have
\begin{equation}\label{eqA.2}
e^{-\varepsilon}\ell_{h'}(\gamma)
\le\ell_{g'}(\gamma)
\le e^\varepsilon\ell_{h'}(\gamma).
\end{equation}

\emph{Application of Proposition \ref{pro1.3}.}
Write $\overline g_k=e^{-2c_k}g_k$. First we take $\epsilon=1$ in the preceding construction.
If $\nu(\{p\})<c_0$, choose a ball $D_r\subset U$ centered at $p$ such that $\nu(\overline {D_r})<c_0$.
For all sufficiently large $k$,
\[
|\mathbb Q_{h_k}|(D_r)
\le(\mu_k^1+\mu_k^2)(D_r)<c_0.
\]
By Proposition \ref{pro1.3}, there is a ball
$D_0\subset D_r$ such that
\[
d_{e^{-2c_k}h_k,D_r}\to d_{ h',D_r}
\quad\text{uniformly on }\overline{D_0}\times \overline{D_0}.
\]

Choose $D_0$ sufficiently small so that almost minimizing
curves for $\bar g_k$ and $g'$ joining points of $D_0$
are contained in a fixed compact set $K\subset\subset D_r$
for all sufficiently large $k$.

For any $\epsilon>0$, we apply the preceding construction
and Proposition \ref{pro1.3} on a finite cover of $K$.
Summing \eqref{eqA.1} and \eqref{eqA.2} over
a bounded number of pieces gives, uniformly for
$x,y\in D_0$,
\[
e^{-2\epsilon}d_{g',D_r}(x,y)
\le \liminf_{k\to\infty}d_{\bar g_k,D_r}(x,y)
\le \limsup_{k\to\infty}d_{\bar g_k,D_r}(x,y)
\le e^{2\epsilon}d_{g',D_r}(x,y).
\]
Letting $\epsilon\to0$, we obtain
\[
d_{\bar g_k,D_r}\to d_{g',D_r}
\quad\text{uniformly on }D_0\times D_0.
\]
After rescaling $D_r$ to the unit ball, this gives
the local convergence conclusion of Proposition \ref{pro1.3} for $e^{-2c_k}g_k$.

\emph{Application of Proposition \ref{pro1.5}.}
Fix $p\in\mathcal S$ and $\tau_0$ as in Proposition \ref{pro1.5}, choose $s$ small such that
\[
\eta^+(\{p\})<8\pi^2,\quad \eta^-(\{p\})<\beta,
\]
\[
(\eta^++\eta^-)(B_s(p)\setminus\{p\})
\le\nu(\overline{B_s(p)}\setminus\{p\})<\tau_0/4,
\]
\[
d_{h_k,B_s(p)}(z,\partial B_{s/2}(z))\le e^\epsilon d_{g_k,B_s(p)}(z,\partial B_{s/2}(z))\le e^\epsilon l_0.
\]
Since $D^jv_k=D^jw_k$, the logarithmic kernel estimates give
\[
\begin{aligned}
\|D^jv_k\|_{L^1(B_s(z))}
&\le C\int_M\chi(y)
\left(\int_{B_s(z)}|x-y|^{-j}\,dx\right)
d|\mu_k|(y)\\
&\le Cs^{4-j}|\mu_k|(M)
\le C\beta s^{4-j},\quad j=1,2.
\end{aligned}
\]
Thus condition (4) holds uniformly after rescaling.
Using Proposition \ref{pro1.5},
\[
\lim_{r\to0}\limsup_k
\operatorname{diam}_{d_{g_k,M}}B_r(p)\le
e^\epsilon\lim_{r\to0}\limsup_k
\operatorname{diam}_{d_{h_k,B_s(p)}}B_r(p)=0.
\]

\emph{Application to Theorem \ref{thm3}(2).}
Fix $p\in M$ with $\mathbb Q_g(\{p\})>8\pi^2$.
Applying the preceding localization construction to the
single metric $g=e^{2u}g_0$, with $\mu=\mathbb Q_g$, gives
a normal coordinate ball $U=B_\rho(p)$ and
\[
v(x)=\frac{1}{8\pi^2}
\int \chi(y)\log\frac{1}{|x-y|}\,d\mu(y)+a,
\quad h=e^{2v}g_{\mathrm{euc}},
\]
where $a$ is a constant and $u-v$ is bounded on $U$.
Thus, for some $C\ge1$,
\[
C^{-1}\ell_h(\gamma)\le \ell_g(\gamma)
\le C\ell_h(\gamma),\quad \gamma\subset U.
\]
Since $\chi=1$ on $U$,
\[
\mathbb Q_h|_U=\mu|_U,
\quad
\mathbb Q_h(\{p\})=\mathbb Q_g(\{p\})>8\pi^2.
\]
The Euclidean argument in the proof of Theorem \ref{thm3}(2)
therefore yields, for each fixed $0<s<\rho$,
\[
\lim_{r\to0}d_{h,U}(\partial D_s,\partial D_r)=+\infty,
\]
where $D_t$ denotes the Euclidean coordinate ball
centered at $p$.

For any fixed $\delta>0$, choose
$0<s<\min\{\delta,\rho\}$.
Every curve joining $\partial B_\delta(p,g_0)$ to
$\partial B_r(p,g_0)$, with $r<s$, contains a subcurve
in $U$ joining $\partial D_s$ to $\partial D_r$.
Consequently,
\[
d_{g,M}\bigl(\partial B_\delta(p,g_0),\partial B_r(p,g_0)\bigr)\ge C^{-1}d_{h,U}(\partial D_s,\partial D_r)
\to+\infty.
\]

\emph{Application to Proposition \ref{pro1}.}
We prove \eqref{eq6.5} with $p=2$.
Under (3) or (4), we argue by contradiction.
By smoothness and compactness away from $E$, the centres
of a sequence of balls violating the estimate approach $E$.
After passing to a subsequence, a covering argument in a
fixed normal chart centred at a point of $E$ gives balls
$D_{2r_k}(x_k)\subset U\cap M$ such that
\[
x_k\to0,\quad r_k\to0,\quad
r_k^{-1}\|Du\|_{L^2(D_{r_k/2}(x_k))}\to\infty.
\]

Let $\mu_k$ be $Q_ge^{4u}-Q_{g_0}$ on $D_{r_k}(x_k)$ and zero
elsewhere. By the finite total curvature,
\[
\|\mu_k\|_{L^1(g_0)}
\le \int_{D_{r_k}(x_k)}|Q_g|\,dV_g+Cr_k^4
\to0.
\]
On a fixed small ball $\Omega$ centred at $0$, $v_k$ solves
\[
P_{g_0}v_k=\mu_k,\quad
v_k=\partial_\nu v_k=0\quad\text{on }\partial\Omega.
\]
Let
\[
w_k(x)=\frac1{8\pi^2}\int_\Omega
       \log\frac1{|x-y|}\,\mu_k(y)\,dV_{g_0}(y),
\]
By the local Green expansion and Minkowski's inequality, we obtain
\[
\|v_k-w_k\|_{L^\infty(D_{r_k}(x_k))}
\le C\|\mu_k\|_{L^1(g_0)},
\]
\[
s^{-1}\bigl(\|Dv_k\|_{L^2(D_s(a))}+\|Dw_k\|_{L^2(D_s(a))}\bigr)\le C\|\mu_k\|_{L^1(g_0)}
\]
for every $D_s(a)\subset D_{r_k}(x_k)$. Consequently,
\[
P_{g_0}(u-v_k)=0\quad\text{on }D_{r_k}(x_k),
\quad
r_k^{-1}\|D(u-v_k)\|_{L^2(D_{r_k/2}(x_k))}\to\infty.
\]

Since the rescaled backgrounds converge smoothly to
$g_{\mathrm{euc}}$, the argument in the proof of Lemma \ref{lem2.2} gives normalised rescalings of $u-v_k$ converging to $b\cdot z$, with $|b|=1$.

After rescaling and subtracting their averages on $D_1$,
we denote the functions by $u_k$ and $w_k$.
By the estimates above, for any fixed $R>0$, we have
\[
\|u_k-b\cdot z-w_k\|_{L^\infty(D_R)}\to0
\]
\[
\|w_k\|_{L^1(D_R)}+|\Delta^2w_k|(\mathbb R^4)
\le C_R\|\mu_k\|_{L^1(g_0)}\to0.
\]
Since $h_k\to g_{\mathrm{euc}}$ smoothly, we get
\[
(1-o(1))e^{2(b\cdot z+w_k)}g_{\mathrm{euc}}
\le e^{2u_k}h_k
\le(1+o(1))e^{2(b\cdot z+w_k)}g_{\mathrm{euc}}
\]
on $D_R$.

We write $g_k=e^{2u_k}h_k$ and
$g_\infty=e^{2b\cdot z}g_{\mathrm{euc}}$.
By Corollary \ref{A2}, Proposition \ref{pro1.3} and the comparison above, the volume densities of
$g_k$ converge locally in $L^1$, and $d_{g_k,D}$ converge uniformly to $d_{g_\infty,D}$ on $D'\times D'$, where $D'\subset\subset D$.

In (3), every compact subset of $B_R^{g_\infty}(0)$ lies
in $B_R^{g_k}(0)$ for large $k$. Hence
\[
\operatorname{Vol}_{g_\infty}(B_R^{g_\infty}(0))
\le CR^4,\quad R>0,
\]
contrary to Lemma~6.3.

In (4), the background balls converge to Euclidean balls,
so volume convergence gives
\[
\operatorname{Vol}_{g_\infty}(D_R)
\le C\operatorname{Vol}_{g_\infty}(D_{R/2}),\quad R>0.
\]
This implies polynomial volume growth, contrary to the
exponential lower bound in the proof of Corollary~6.4.
Thus the estimate holds with $p=2$.

\section*{Acknowledgements}
The author is grateful to her supervisor, Professor Yuxiang Li, for his guidance and support.

\section*{Statements and Declarations}

\subsection*{Funding}
The author received no specific funding for this work.

\subsection*{Competing interests}
The author declares no competing interests relevant to this work.

\subsection*{Author contributions}
Leqi Tang carried out the research and wrote the manuscript.

\subsection*{Data availability}
No datasets were generated or analysed in this study.

\subsection*{Use of artificial intelligence.}
AI tools are not used to develop mathematical ideas. They are only used to edit language, check for typos and modify proofs. The author takes full responsibility for the final manuscript.

\nocite{*}
\bibliographystyle{plain}
\bibliography{LT}

\end{document}